\documentclass[11pt]{amsart}
\usepackage[letterpaper,margin=1.07in,headheight=14pt,headsep=18pt]{geometry}
\usepackage{amsmath,amssymb,amsthm,framed,microtype,mathrsfs}
\usepackage[dvipsnames]{xcolor}
\usepackage[colorlinks=true,linktocpage=true,bookmarksnumbered=true,hypertexnames=false]{hyperref}
\definecolor{paper}{HTML}{FFFFFF}
\definecolor{ink}{HTML}{000000}
\definecolor{accent}{HTML}{005662}
\definecolor{citation}{HTML}{854100}
\hypersetup{linkcolor=accent,citecolor=citation,urlcolor=accent,
 pdftitle={Global Solutions of the Multidimensional Kuramoto--Sivashinsky--Burgers Equation Beyond the Energy-Critical Dimension},
 pdfsubject={The Brownian-Time Approach in Dimensions One through Fifteen},
 pdfauthor={Hassan Allouba}}
\pagecolor{paper}\color{ink}
\newenvironment{mainframe}{\par\medskip\noindent\begin{minipage}{\linewidth}\begin{framed}}{\end{framed}\end{minipage}\par\medskip}
\numberwithin{equation}{section}
\newtheorem{thm}{Theorem}[section]
\newtheorem{lem}[thm]{Lemma}
\newtheorem{prop}[thm]{Proposition}
\newtheoremstyle{axremark}{6pt}{6pt}{\normalfont}{}{\bfseries}{.}{.55em}{}
\theoremstyle{axremark}
\newtheorem{remark}{Remark}[section]
\newcommand{\R}{\mathbb R}
\newcommand{\Rd}{\R^d}
\newcommand{\Rp}{\R_+}
\newcommand{\C}{\mathrm C}
\newcommand{\BUC}{\mathrm{BUC}}
\newcommand{\pa}{\partial}
\newcommand{\dd}{\,d}
\newcommand{\e}{\mathrm e}
\newcommand{\ii}{\mathrm i}

\newcommand{\B}{\mathcal B}
\newcommand{\E}{\mathcal E}
\newcommand{\Q}{\mathcal Q}
\newcommand{\M}{\mathcal M}
\newcommand{\X}{\mathcal X}

\newcommand{\ip}[2]{\left\langle #1,#2\right\rangle}
\newcommand{\re}{\operatorname{Re}}
\DeclareRobustCommand{\KSBsubtitle}{\normalfont\itshape The Brownian-Time Approach in Dimensions One through Fifteen}
\begin{document}\begingroup\scriptsize\setbox0=\hbox{$x$}\endgroup 
\title[Global KSB solutions beyond the energy-critical dimension]{Global Solutions of the Multidimensional\\
 Kuramoto--Sivashinsky--Burgers Equation\\
 Beyond the Energy-Critical Dimension\\[.55em]
 \KSBsubtitle}
\author{Hassan Allouba}
\address{Department of Mathematical Sciences, Kent State University, Kent, Ohio 44242}
\email{allouba@math.kent.edu}
\date{}
\begin{abstract}
We use our Brownian-time approach in two different ways to study the scalar Kuramoto--Sivashinsky--Burgers PDE on the whole of $\Rd$, $1\le d\le15$. We impose no smallness condition on the initial function and assume neither spatial compactness nor any special geometric relation among the spatial coordinates. Using the L-KS kernel, which we obtained via our imaginary-Brownian-time-Brownian-angle process, we prove global existence and uniqueness in $\C([0,\infty);L^{2p})$ for every $L^{2p}$ initial function, $1\le p<\infty$, $d\le6p$, including equality, with the Burgers integral taken in the Bochner sense. For arbitrary bounded initial functions we prove global existence and uniqueness with a bound polynomial in the initial norm and at most exponential in time. The solutions are smooth at positive times. A transverse weight preserves the Burgers cancellation. Our weighted biharmonic estimate and L-KS kernel give an integrable time power in the Burgers integral. For $2\le d\le15$ we prove exponential $L^2$ growth along a sequence of times for initial functions in either class with finite nonzero integral. To illustrate the versatility of our Brownian-time approach, we represent the reciprocal linear multiplier at low frequencies by $\mathbb E[\e^{-\ii\xi\cdot(\mathsf Z^x(\mathfrak T_s)-x)}]=\mathbb E[\e^{-\mathfrak T_s|\xi|^2/2}]$. Here $\mathfrak T_s=s+B_1(s)$ is the inner signed Brownian time with drift. Our $\mathbb C^d$-valued outer process $\mathsf Z^x(t)$ equals $x+\mathsf X^0(t)$ for $t\ge0$ and $x+\ii\mathsf X^0(-t)$ for $t<0$, with independent standard Brownian motions $B_1$ in $\R$ and $\mathsf X^0$ in $\Rd$. For $2\le d\le15$ we combine this representation with axial moment estimates to prove $L^2$ unboundedness for nonzero data in either class having all absolute exponential moments in the Burgers direction. This includes compactly supported data whose Fourier transform vanishes on the perpendicular hyperplane. In these dimensions we also give arbitrarily small Schwartz initial functions with all moments zero for which the $L^2$ norm grows at least exponentially.
\end{abstract}
\maketitle
\vspace{-1.65\baselineskip}
{\linespread{0.89}\selectfont\tableofcontents}
\vspace{-1.93\baselineskip}

\section{Introduction and statement of results}\label{intro}
The Kuramoto--Sivashinsky (KS) PDE goes back to the work of Kuramoto and Tsuzuki \cite{KT76}, Sivashinsky \cite{S77} and Kuramoto \cite{K78} in the seventies. Global existence for the Hamilton--Jacobi incarnation is a longstanding problem even in two spatial dimensions \cite{LRY22,AMM26}. In one dimension differentiation gives the Burgers KS PDE. In higher dimensions these are different PDEs. We obtain global solutions for the scalar Burgers incarnation on $\Rd$ through dimension fifteen, beyond the $L^2$-critical dimension six.

Let $\Rp=[0,\infty)$, $d\in\{1,2,\ldots\}$, $x=(x_1,\ldots,x_d)$,
$\Delta_d=\sum_{j=1}^d\pa_{x_j}^2$ and $D=\sum_{j=1}^d\pa_{x_j}$. We consider the real scalar Kuramoto--Sivashinsky--Burgers (KSB) PDE
\begin{equation}\label{ks}
 \pa_t U=-\tfrac18(\Delta_d^2+4\Delta_d)U-\tfrac12D(U^2),
 \qquad U(0,\cdot)=f,\qquad x\in\Rd .
\end{equation}
We impose no restriction on the spatial coordinates on which $f$ depends. The quadratic flux in \eqref{ks} is differentiated in a single direction. Taking the gradient in the Hamilton--Jacobi KS PDE for $\psi$ gives a system for the curl-free vector field $\nabla\psi$ (see \cite[p.~354, (2.27)--(2.29)]{K78}). To see the distinction, let $d>1$. In coordinates $(\sigma,\eta_1,\ldots)$ with $D=\sqrt d\,\pa_\sigma$, take a smooth compactly supported function $\psi$ equal to $\sigma\eta_1$ on a ball. There $D((D\psi)^2)=0$ while $D(|\nabla\psi|^2)=2\sqrt d\,\sigma$. Differentiation of the Hamilton--Jacobi form of KS therefore does not in general give \eqref{ks}.

\subsection{Brownian-time Brownian motion, the imaginary-Brownian-time-Brownian-angle construction of the L-KS kernel and signed Brownian time with drift}\label{ibt}
Let us first recall how we arrived at our L-KS kernel. On a probability space $(\Omega,\mathscr F,\mathbb P)$ let $B_1$ be a standard one-dimensional Brownian motion (BM) starting at zero and let $\mathsf X^x$ be an independent standard $d$-dimensional BM starting at $x$. We write $\mathbb E$ for expectation under $\mathbb P$. In our work with Zheng \cite{AZ01} and in \cite{A02,A06,A13a} the Brownian-time Brownian motion (BTBM) is given, for $\omega\in\Omega$, by
\[
 \mathbb X^x_{B_1}(t,\omega)=\mathsf X^x\big(|B_1(t,\omega)|,\omega\big),\qquad t\ge0 .
\]
We suppress the outcome $\omega$ when there is no danger of confusion. Write
\[
 K^{\mathrm{BM}}_{t;s}=\frac{\e^{-s^2/(2t)}}{\sqrt{2\pi t}},\qquad
 K^{\mathrm{BM}^d}_{w;x,y}=\frac{\e^{-|x-y|^2/(2w)}}{(2\pi w)^{d/2}},
 \qquad t,w>0 .
\]
Conditioning on $B_1(t)$ gives the BTBM density
\begin{equation}\label{btbmdensity}
\begin{split}
 K^{\mathrm{BTBM}^d}_{t;x,y}
 &=\int_{\R}K^{\mathrm{BM}^d}_{|s|;x,y}K^{\mathrm{BM}}_{t;s}\dd s\\
 &=2\int_0^\infty K^{\mathrm{BM}^d}_{s;x,y}K^{\mathrm{BM}}_{t;s}\dd s\\
 &=\frac{2}{(2\pi)^{d/2}\sqrt{2\pi t}}\int_0^\infty
    \frac{\e^{-s^2/(2t)}}{s^{d/2}}\exp\left(-\frac{|x-y|^2}{2s}\right)\dd s .
\end{split}
\end{equation}
This is an equality of probability densities in $L^1(\dd y)$. It holds pointwise off the diagonal. At $y=x$ the integrand at zero has order $s^{-d/2}$, so the integral there is infinite for $d\ge2$.

In \cite[pp.~311--312]{A03} we made two closely related changes in this Brownian-time construction. We introduced imaginary Brownian time and gave the outer process a Brownian angle. It is important that the \emph{same} BM $B_1$ gives us both. Let $g$ be a Schwartz function on $\Rd$. In the complex Gaussian notation of \cite{A03,A06,A15}, our imaginary-Brownian-time-Brownian-angle process (IBTBAP), starting at $g$, is written formally as
\begin{equation}\label{ibtbap}
\begin{split}
 \mathbb A^{g,\mathsf X}_{B_1}(t,x)
 &=\e^{\ii B_1(t)}g\big(\mathsf X^x(\ii B_1(t))\big),
                         \qquad B_1(t)\ge0,\\
 \mathbb A^{g,\mathsf X}_{B_1}(t,x)
 &=\e^{\ii B_1(t)}g\big(\ii\widetilde{\mathsf X}^{-\ii x}(-\ii B_1(t))\big),
                         \qquad B_1(t)<0 .
\end{split}
\end{equation}
Here $\ii^2=-1$. The tilde in the second branch recalls the independent outer BM on $\ii\Rd$ starting at $-\ii x$ in \cite[(1)]{A03}. The factor $\ii$ takes the starting point back to $x$. We specify both imaginary-time expressions by their action on $g$ as in \cite[(2)]{A03}. We use no analytic continuation of a BM path and no evaluation of $g$ at a nonreal argument.

Let us give the precise meaning of \eqref{ibtbap}. Continue $K^{\mathrm{BM}^d}_{w;x,y}$ into $\re w>0$, using the branch of $w^{d/2}$ positive for $w>0$. For $s\ne0$ the free Schr\"odinger propagator and our $\R$-time-angled Schr\"odinger propagator \cite{A15} are
\begin{equation}\label{angled}
\begin{split}
 K^{\mathrm{SP}^d}_{\ii s;x,y}
 &=\lim_{\epsilon\downarrow0}K^{\mathrm{BM}^d}_{\epsilon+\ii s;x,y}
   =\frac{1}{(2\pi\ii s)^{d/2}}\exp\left(\frac{\ii|x-y|^2}{2s}\right),\\
 K^{\mathrm{ASP}^d}_{\ii s;x,y}
 &=\e^{\ii s}K^{\mathrm{SP}^d}_{\ii s;x,y}\\
 &=(2\pi|s|)^{-d/2}\exp\left\{\ii\left(s+\frac{|x-y|^2}{2s}
                         -\frac{\pi d}{4}\operatorname{sgn}(s)\right)\right\} .
\end{split}
\end{equation}
Indeed $\arg(\epsilon+\ii s)\to\operatorname{sgn}(s)\pi/2$ as $\epsilon\downarrow0$. In particular, for $s>0$,
\[
 K^{\mathrm{ASP}^d}_{-\ii s;x,y}
 =\overline{K^{\mathrm{ASP}^d}_{\ii s;x,y}}
 =\frac{\exp\!\left\{-\ii\left(s+|x-y|^2/(2s)-\pi d/4\right)\right\}}
             {(2\pi s)^{d/2}} .
\]
This boundary value fixes the negative-time branch in \eqref{ibtbap}. At $s=0$ both propagators act as the identity, with the Dirac delta function at $x$ as kernel in $y$. Write $\mathsf V_g(0,x)=g(x)$. For $s\ne0$ put
\[
 \mathsf V_g(s,x)=\int_{\Rd} K^{\mathrm{ASP}^d}_{\ii s;x,y}g(y)\dd y .
\]
This is the action of the outer kernel in \eqref{ibtbap}, including the angle, when we hold $B_1(t)$ fixed at $s$. Since $|K^{\mathrm{SP}^d}_{\ii s;x,y}|=(2\pi|s|)^{-d/2}$, neither propagator gives a finite complex measure in $y$ for $s\ne0$.

With the unitary Fourier transform
\[
 \widehat g(\xi)=(2\pi)^{-d/2}\int_{\Rd}\e^{-\ii x\cdot\xi}g(x)\dd x
\]
we have, for $\re w>0$,
\[
 (2\pi)^{-d/2}\int_{\Rd}\e^{-\ii(x-y)\cdot\xi}
 K^{\mathrm{BM}^d}_{w;x,y}\dd x=(2\pi)^{-d/2}\e^{-w|\xi|^2/2}.
\]
Indeed both sides are analytic in this half-plane and agree for $w>0$. With $w=\epsilon+\ii s$ we get
\begin{equation*}
\begin{split}
 &\e^{\ii s}\int_{\Rd}K^{\mathrm{BM}^d}_{\epsilon+\ii s;x,y}g(y)\dd y\\
 &\qquad=(2\pi)^{-d/2}\int_{\Rd}\e^{\ii x\cdot\xi}
       \e^{-\epsilon|\xi|^2/2}\e^{\ii s(1-|\xi|^2/2)}\widehat g(\xi)\dd\xi .
\end{split}
\end{equation*}
For fixed $s\ne0$ we can now let $\epsilon\downarrow0$ using $(2\pi|s|)^{-d/2}|g(y)|$ and $(2\pi)^{-d/2}|\widehat g(\xi)|$ as dominators in the respective integrals. Consequently
\begin{equation*}
\begin{split}
 \mathsf V_g(s,x)&=\e^{\ii s}\big(\e^{\ii s\Delta_d/2}g\big)(x),\\
 \sup_{s\in\R}|\mathsf V_g(s,\cdot)|_\infty&\le(2\pi)^{-d/2}|\widehat g|_1 .
\end{split}
\end{equation*}

Dominated convergence in the inversion integral gives continuity in $s$ on $\R$, including at zero.

\par\penalty-150
For $t>0$ in \eqref{btbmdensity} replace the heat kernel at $|s|$ by our angled propagator at $s$, keeping the same BM density. We get the L-KS kernel as the Brownian average of our $\R$-time-angled Schr\"odinger propagator. In tempered distributions in $x-y$ we have
\begin{equation}\label{lksbt}
\begin{split}
 K^{(d)}_{t;x,y}
 &=\mathbb E\big[K^{\mathrm{ASP}^d}_{\ii B_1(t);x,y}\big]
   =\mathbb E\big[\e^{\ii B_1(t)}K^{\mathrm{SP}^d}_{\ii B_1(t);x,y}\big]\\
 &=\int_{\R}\e^{\ii s}K^{\mathrm{SP}^d}_{\ii s;x,y}K^{\mathrm{BM}}_{t;s}\dd s\\
 &=\int_{-\infty}^0 K^{\mathrm{ASP}^d}_{\ii s;x,y}K^{\mathrm{BM}}_{t;s}\dd s
   +\int_0^\infty K^{\mathrm{ASP}^d}_{\ii s;x,y}K^{\mathrm{BM}}_{t;s}\dd s\\
 &=2\re\int_0^\infty
    \frac{\exp\big(\ii s+\ii|x-y|^2/(2s)\big)}{(2\pi\ii s)^{d/2}}\,
          K^{\mathrm{BM}}_{t;s}\dd s\\
 &=\frac{2}{(2\pi)^{d/2}\sqrt{2\pi t}}\int_0^\infty
     \frac{\e^{-s^2/(2t)}}{s^{d/2}}
     \cos\left(s+\frac{|x-y|^2}{2s}-\frac{\pi d}{4}\right)\dd s .
\end{split}
\end{equation}
Let us make precise the order of integration in \eqref{lksbt}. For each Schwartz $g$ we first integrate in $y$ against $g(y)$ and then average in $s$. Indeed, the part with $|s|\le\delta$ satisfies
\begin{equation*}
\begin{split}
 \sup_{x\in\Rd}\left|\int_{-\delta}^{\delta}
       \mathsf V_g(s,x)K^{\mathrm{BM}}_{t;s}\dd s\right|
 &\le (2\pi)^{-d/2}|\widehat g|_1\,\mathbb P\{|B_1(t)|\le\delta\}\\
 &\le (2\pi)^{-d/2}|\widehat g|_1\,\frac{2\delta}{\sqrt{2\pi t}} .
\end{split}
\end{equation*}
On $|s|>\delta>0$ the absolute value of the spatial integrand is bounded by $(2\pi\delta)^{-d/2}|g(y)|$, so we can interchange the two integrations. Pairing $s$ and $-s$ there and then letting $\delta\downarrow0$ proves the last two equalities. We take the real part of the \emph{kernel} before applying it to a complex $g$. We give the pointwise formula for all $d$ in \eqref{abelks} below.

Put $K^{(d)}_t(x-y)=K^{(d)}_{t;x,y}$, $S_d(t)g=K^{(d)}_t*g$ and $S_d(0)g=g$. By $\mathbb E^{\mathbb C}$ in the sense of \cite{A03} we mean that we first apply the angled kernel in \eqref{angled} to $g$ as above and then take the ordinary expectation over $B_1$.\footnote{For fixed $t>0$ and $x\in\Rd$ we integrate the real and imaginary parts of the bounded random variable $\mathsf V_g(B_1(t,\omega),x)$ over $(\Omega,\mathscr F,\mathbb P)$. Equivalently, we average $\mathsf V_g(s,x)$ over the whole real line against the $N(0,t)$ law $K^{\mathrm{BM}}_{t;s}\dd s$ of $B_1(t)$. The same $B_1(t)$ gives us both the time and the angle.}

\noindent Thus, for $t>0$ and $x\in\Rd$,
\begin{equation}\label{brownianaverage}
\begin{split}
 \mathbb E^{\mathbb C}\big[\mathbb A^{g,\mathsf X}_{B_1}(t,x)\big]
 &=\mathbb E\big[\mathsf V_g(B_1(t),x)\big]=(S_d(t)g)(x)\\
 &=\int_{\R}\e^{\ii s}\big(\e^{\ii s\Delta_d/2}g\big)(x)
                                    K^{\mathrm{BM}}_{t;s}\dd s\\
 &=\mathbb E\big[\e^{\ii B_1(t)}
                \big(\e^{\ii B_1(t)\Delta_d/2}g\big)(x)\big].
\end{split}
\end{equation}
Put $\mathsf V_g(s)=\mathsf V_g(s,\cdot)$ and $\mathsf H_d=-\Delta_d/2-1$ with domain $H^2(\Rd;\mathbb C)$ in $L^2(\Rd;\mathbb C)$. The free Schr\"odinger group is $\e^{\ii s\Delta_d/2}$. Our Brownian angle gives precisely the constant potential $-1$. In fact, for $g$ in the domain of $\mathsf H_d$,
\begin{equation*}
\begin{split}
 \mathsf V_g(s)&=\e^{\ii s}\e^{\ii s\Delta_d/2}g=\e^{-\ii s\mathsf H_d}g,\\
 \ii\pa_s\mathsf V_g(s)&=-\tfrac12\Delta_d\mathsf V_g(s)-\mathsf V_g(s)
      =\mathsf H_d\mathsf V_g(s),\qquad \mathsf V_g(0)=g .
\end{split}
\end{equation*}
By density we extend $\mathsf V_g(s)=\e^{-\ii s\mathsf H_d}g$ to all of $L^2(\Rd;\mathbb C)$. The group is strongly continuous and $\mathbb E[|\mathsf V_g(B_1(t))|_2]=|g|_2$. Hence the expectation below is a Bochner integral in $L^2$. By the Gaussian characteristic function and the spectral theorem,
\begin{equation}\label{hamiltonian}
\begin{split}
 S_d(t)g
 &=\mathbb E\big[\mathsf V_g(B_1(t))\big]
   =\mathbb E\big[\e^{-\ii B_1(t)\mathsf H_d}g\big]\\
 &=\e^{-t\mathsf H_d^2/2}g=\e^{-t(\Delta_d+2)^2/8}g .
\end{split}
\end{equation}
Let us now see how our Brownian-time approach connects the Schr\"odinger and KS PDEs via our linearized Kuramoto--Sivashinsky (L-KS) PDE \cite{A03,A06,A15}. We compare the two fourth order PDEs directly. For Schwartz $g$ put $b_g(t,x)=\mathbb E[g(\mathbb X^x_{B_1}(t))]$ and $\mathsf P_sg=\e^{s\Delta_d/2}g$ for $s\ge0$. In \eqref{btbmdensity} use $\pa_t K^{\mathrm{BM}}_{t;s}=\tfrac12\pa_s^2 K^{\mathrm{BM}}_{t;s}$ and integrate by parts twice on the positive half-line. We obtain
\begin{equation*}
\begin{split}
 \pa_t b_g(t,\cdot)
 &=\left.\pa_s(\mathsf P_sg)\right|_{s=0}K^{\mathrm{BM}}_{t;0}
    +\int_0^\infty\tfrac14\Delta_d^2\mathsf P_sg\,K^{\mathrm{BM}}_{t;s}\dd s\\
 &=\frac{\Delta_d g}{\sqrt{8\pi t}}+\tfrac18\Delta_d^2 b_g(t,\cdot).
\end{split}
\end{equation*}
Indeed $\left.\pa_s K^{\mathrm{BM}}_{t;s}\right|_{s=0}=0$ and $\left.\pa_s(\mathsf P_sg)\right|_{s=0}=\Delta_d g/2$ \cite{AZ01,A02}. In \eqref{brownianaverage} the two boundary terms from either side of zero cancel since both $\mathsf V_g$ and $\pa_s\mathsf V_g$ are continuous across zero. By the Schr\"odinger equation $\pa_s^2\mathsf V_g=-\mathsf H_d^2\mathsf V_g$. Thus the Brownian average $u_g(t,x)=\mathbb E[\mathsf V_g(B_1(t),x)]$ solves our \emph{L-KS PDE}
\begin{equation*}
\begin{split}
 \pa_t u_g(t,x)
 &=\tfrac12\int_\R\pa_s^2\mathsf V_g(s,x)K^{\mathrm{BM}}_{t;s}\dd s\\
 &=-\tfrac12\mathsf H_d^2u_g(t,x)=-\tfrac18(\Delta_d+2)^2u_g(t,x)\\
 &=-\tfrac18\Delta_d^2u_g(t,x)-\tfrac12\Delta_d u_g(t,x)-\tfrac12 u_g(t,x),
                          \qquad t>0,\ x\in\Rd,\\
 u_g(0,x)&=g(x),\qquad x\in\Rd .
\end{split}
\end{equation*}
In both calculations, on compact time intervals in $(0,\infty)$, $|\pa_t K^{\mathrm{BM}}_{t;s}|$ is bounded by $C(1+s^2)\e^{-c s^2}$ for some $c,C>0$. Fourier inversion bounds the first two $s$ derivatives by a constant times $|(1+|\xi|^2)^2\widehat g|_1$. Gaussian decay takes care of the boundary terms at infinity. Imaginary Brownian time changes the sign of the biharmonic term. The Brownian angle produces the cross term $-\Delta_d/2$ and the constant $-1/2$.

Equivalently, inverting the Fourier transform of $\mathsf V_g(s)$, we can take the expectation inside the inversion integral since $|\widehat g|_1<\infty$. The characteristic function of $B_1(t)$ at $1-|\xi|^2/2$ gives
\begin{equation}\label{lksfourier}
\begin{split}
 \widehat{S_d(t)g}(\xi)
 &=\e^{-t(|\xi|^2-2)^2/8}\widehat g(\xi),\\
 \widehat{K_t^{(d)}}(\xi)
 &=(2\pi)^{-d/2}\e^{-t(|\xi|^2-2)^2/8}.
\end{split}
\end{equation}
In particular, the pointwise Fourier representation of our kernel is
\[
 K^{(d)}_{t;x,y}
 =\frac1{(2\pi)^d}\int_{\Rd}\e^{\ii(x-y)\cdot\xi}
          \exp\left\{-\frac t8\big(|\xi|^2-2\big)^2\right\}\dd\xi ,
 \qquad t>0 .
\]
Here one factor $(2\pi)^{-d/2}$ comes from \eqref{lksfourier} and the other from Fourier inversion. This is the member $(\varepsilon,\vartheta)=(1,1)$ of our two-parameter family \cite[Lemma~2.1(ii) and Theorem~2.1]{A15}. See also \cite{AX17}. The L-KS kernel in \eqref{lksbt} is the \emph{fundamental solution of our L-KS PDE}. Indeed, by \eqref{lksfourier}, $K^{(d)}_{t;x,y}$ solves this PDE in $(t,x)$ for each $y\in\Rd$ and $t>0$. The multiplier is bounded by one and tends to one as $t\downarrow0$. Hence by Fourier inversion and dominated convergence, for every Schwartz function $g$,
\[
 \lim_{t\downarrow0}\int_{\Rd} K^{(d)}_{t;x,y}g(x)\dd x=g(y).
\]
Thus $K^{(d)}_{t;\cdot,y}$ tends to the Dirac delta function at $y$ in tempered distributions as $t\downarrow0$.

The BTBM kernel in \eqref{btbmdensity} is a probability density function. \emph{Our L-KS kernel is not a probability density function.} Indeed, for every $d\ge1$ and $t>0$, $K_t^{(d)}$ is a real even Schwartz function and changes sign. By \eqref{lksfourier} its integral is $\e^{-t/2}$ whereas its convolution multiplier equals one on $|\xi|^2=2$. This is impossible for a nonnegative kernel since the absolute value of its multiplier cannot exceed its integral.

There is a point in \eqref{lksbt} worth emphasizing. For each $t>0$ and fixed $x,y$,
\[
 \mathbb E\left|K^{\mathrm{ASP}^d}_{\ii B_1(t);x,y}\right|
 =\frac{2}{(2\pi)^{d/2}}\int_0^\infty s^{-d/2}K^{\mathrm{BM}}_{t;s}\dd s .
\]
This is finite precisely for $d=1$. Thus for $d\ge2$ we take the ordinary expectation in \eqref{brownianaverage} \emph{after} applying the propagator to $g$.

Even off the diagonal, the last integral in \eqref{lksbt} need not exist as an improper integral. Indeed let $\rho_{x,y}=|x-y|^2/2>0$. The substitution $u=\rho_{x,y}/s$ gives, up to a positive constant, the following integrand at infinity
\[
 u^{d/2-2}\e^{-\rho_{x,y}^2/(2tu^2)}
 \cos\left(u+\frac{\rho_{x,y}}{u}-\frac{\pi d}{4}\right).
\]
For $d\ge4$ the Cauchy criterion fails on the intervals $|u-2n\pi-\pi d/4|\le\pi/6$ since the cosine is at least $1/2$ there for all large $n$. For $d=2,3$, subtracting $u^{d/2-2}\cos(u-\pi d/4)$ leaves an $O(u^{d/2-3})$ remainder. Dirichlet's test gives convergence locally uniformly off the diagonal since these bounds are uniform on compact subsets of $0<\rho_{x,y}<\infty$. Thus the improper integral there agrees with \eqref{lksbt} by spatial testing.

For every $d$ and all $x,y$, including $x=y$, our pointwise formula is
\begin{equation}\label{abelks}
\begin{split}
 K^{(d)}_{t;x,y}
 &=\lim_{\epsilon\downarrow0}\int_{\R}\e^{\ii s}
       K^{\mathrm{BM}^d}_{\epsilon+\ii s;x,y}K^{\mathrm{BM}}_{t;s}\dd s\\
 &=\lim_{\epsilon\downarrow0}\frac1{(2\pi)^{d/2}\sqrt{2\pi t}}
      \int_\R\frac{\exp\!\left\{\ii s-\dfrac{|x-y|^2}{2(\epsilon+\ii s)}
                  -\dfrac{s^2}{2t}\right\}}{(\epsilon+\ii s)^{d/2}}\dd s .
\end{split}
\end{equation}
Indeed $\int_{\Rd}|K^{\mathrm{BM}^d}_{\epsilon+\ii s;x,y}|\dd y=(1+s^2/\epsilon^2)^{d/4}$. For $\epsilon>0$ this is integrable against $K^{\mathrm{BM}}_{t;s}\dd s$. Fubini's theorem gives the transform $\e^{-\epsilon|\xi|^2/2}\widehat K_t^{(d)}$. For fixed $t>0$, each derivative in $\xi$ of this product is bounded uniformly in $0<\epsilon\le1$ by a polynomial in $|\xi|$ times $\e^{-t(|\xi|^2-2)^2/8}$. Local uniform convergence of every derivative and this common bound give convergence in the Schwartz space. In particular \eqref{abelks} holds after any number of spatial differentiations.

For example, take $d=2$ and $y=x$. By polar coordinates in \eqref{lksfourier}, with $u=|\xi|^2/2-1$, and by $\sin s/s=\int_0^1\cos(us)\dd u$, respectively,
\begin{equation*}
\begin{split}
 K^{(2)}_{t;x,x}&=\frac1{2\pi}\int_{-1}^\infty \e^{-tu^2/2}\dd u,\\
 2\int_0^\infty\re\left(\frac{\e^{\ii s}}{2\pi\ii s}\right)K^{\mathrm{BM}}_{t;s}\dd s
 &=\frac1{2\pi}\int_0^1\e^{-tu^2/2}\dd u .
\end{split}
\end{equation*}
Although the second integral exists, putting $y=x$ before integrating the real part in \eqref{lksbt} loses exactly $1/(2\sqrt{2\pi t})$. To see directly where this term enters \eqref{abelks}, observe that
\[
 \re\left(\frac{\e^{\ii s}}{2\pi(\epsilon+\ii s)}\right)
 =\frac{\epsilon\cos s}{2\pi(\epsilon^2+s^2)}
      +\frac{s\sin s}{2\pi(\epsilon^2+s^2)} .
\]
On integrating against $K^{\mathrm{BM}}_{t;s}\dd s$ on $\R$, the first term tends to $K^{\mathrm{BM}}_{t;0}/2$ by the substitution $s=\epsilon r$ and dominated convergence. The second tends to the integral involving $\sin s/s$ above since $|s\sin s|\le s^2$.

Multiplying our Brownian average of the angled Schr\"odinger propagator in \eqref{brownianaverage} by $\e^{t/2}$ gives us precisely the solution operator for the linear part of the KS PDE \eqref{ks}. Indeed, by \eqref{hamiltonian},
\begin{equation*}
\begin{split}
 \e^{t/2}\mathbb E\big[\e^{\ii B_1(t)}\e^{\ii B_1(t)\Delta_d/2}g\big]
 &=\e^{t/2}S_d(t)g\\
 &=\e^{-t(\Delta_d^2+4\Delta_d)/8}g .
\end{split}
\end{equation*}
It is important here that we use the \emph{same} $B_1(t)$ in the angle and in the time. With an independent standard BM in the angle, the two expectations would factor. Before multiplication by $\e^{t/2}$ we would get $\e^{-t/2}\e^{-t|\xi|^4/8}$, losing the factor $\e^{t|\xi|^2/2}$ responsible for the second order term in \eqref{ks}.

Writing $K^{\mathrm{KS}^d}$ for the kernel of the linear part of \eqref{ks}, we have explicitly, for $t>0$,
\begin{equation*}
\begin{split}
 K^{\mathrm{KS}^d}_{t;x,y}
 &=\e^{t/2}K^{(d)}_{t;x,y}\\
 &=\frac1{(2\pi)^d}\int_{\Rd}\e^{\ii(x-y)\cdot\xi}
       \exp\left\{\frac t8|\xi|^2(4-|\xi|^2)\right\}\dd\xi .
\end{split}
\end{equation*}
In \eqref{ks} the change of unknown $z(t,x)=\e^{-t/2}U(t,x)$ gives
\begin{equation}\label{zpde}
 \pa_t z=-\tfrac18(\Delta_d+2)^2 z-\tfrac12\e^{t/2}D(z^2),
 \qquad z(0,\cdot)=f .
\end{equation}
Our integral equation (IE) for $z$, in the solution spaces specified below, is
\begin{equation}\label{ie}
\begin{split}
 z(t,x)&=(S_d(t)f)(x)\\
 &\quad+\tfrac12\int_0^t\e^{s/2}\sum_{j=1}^d
 \int_{\Rd}\frac{\pa K^{(d)}_{t-s;x,y}}{\pa y_j}z(s,y)^2\dd y\dd s .
\end{split}
\end{equation}
Indeed for $h>0$ the differentiated kernel in the Burgers integral is
\begin{equation*}
\begin{split}
 \frac{\pa K^{(d)}_{h;x,y}}{\pa y_j}
 &=-\frac{\pa K^{(d)}_{h;x,y}}{\pa x_j}\\
 &=\frac1{(2\pi)^d}\int_{\Rd}(-\ii\xi_j)\e^{\ii(x-y)\cdot\xi}
            \e^{-h(|\xi|^2-2)^2/8}\dd\xi .
\end{split}
\end{equation*}
The spatial integral, summed in $j$, is $-D S_d(t-s)[z(s)^2]$. Multiplying by $\e^{t/2}$ and using $z(s)^2=\e^{-s}U(s)^2$ gives
\[
 U(t)=\e^{t/2}S_d(t)f-\tfrac12\int_0^t \e^{(t-s)/2}D S_d(t-s)[U(s)^2]\dd s .
\]
The kernel $K^{\mathrm{KS}^d}_{h;x,y}$ has integral one in $y$ and still changes sign. We give the estimates justifying the IEs in Section~\ref{local}.

The same BM $B_1$ enters our Brownian-time approach in yet a third way. In \eqref{btbmdensity} we used $|B_1(t)|$ and in our imaginary-Brownian-time-Brownian-angle construction \eqref{ibtbap} we used $\ii B_1(t)$ together with $\e^{\ii B_1(t)}$. In the proof of Theorem~\ref{growth}\textup{(ii)} we use the \emph{signed Brownian time with drift} $\mathfrak T_s=s+B_1(s)$. For $s>0$ and $\xi\in\Rd$, completing the square gives
\begin{equation*}
\begin{split}
 \mathbb E\left[\e^{-\mathfrak T_s|\xi|^2/2}\right]
 &=\int_{\R}\e^{-r|\xi|^2/2}K^{\mathrm{BM}}_{s;r-s}\dd r\\
 &=\e^{-s|\xi|^2/2+s|\xi|^4/8}
   =\left(\e^{s/2}\e^{-s(|\xi|^2-2)^2/8}\right)^{-1}.
\end{split}
\end{equation*}
In \eqref{lksfourier} the characteristic function of $B_1(s)$ gave us the convolution multiplier of our L-KS kernel. Here the drift gives us $\e^{-s|\xi|^2/2}$ and the moment generating function of the same $B_1(s)$ gives us $\e^{s|\xi|^4/8}$. Their product is precisely the reciprocal of the linear multiplier for $U$. This identity holds at each frequency. For $s>0$ the reciprocal is unbounded as $|\xi|\to\infty$ and gives no bounded inverse on $L^2$. In \eqref{realclock} we use this identity near $\xi=0$. For $\mathfrak T_s\ge0$ we can use the heat semigroup $\mathsf P_{\mathfrak T_s}$, and for $\mathfrak T_s<0$ we keep the integral in Fourier space.

Let us now exhibit the outer process corresponding to our inner signed Brownian time with drift $\mathfrak T_s$. Write $\mathsf X^x(t)=x+\mathsf X^0(t)$ for $t\ge0$, where the standard $d$-dimensional BM $\mathsf X^0$ is independent of $B_1$. Our $\mathbb C^d$-valued outer process $\mathsf Z^x$, with time parameter $t\in\R$, is given by
\begin{equation*}
\begin{split}
 \mathsf Z^x(t)&=x+\mathsf X^0(t),\qquad t\ge0,\\
 \mathsf Z^x(t)&=x+\ii\mathsf X^0(-t),\qquad t<0 .
\end{split}
\end{equation*}
Thus the Brownian-time process here is $\mathsf Z^x(\mathfrak T_s)$, $s\ge0$. Both branches use the same $\mathsf X^0$ at nonnegative times and meet continuously at $x$. On the negative half-line we multiply the BM displacement by $\ii$. This gives us the sign we need in the exponent.

Let us write the two kernels in this last Brownian-time average explicitly. For $s>0$ and bounded Borel $\varphi:\mathbb C^d\to\mathbb C$, conditioning on $\mathfrak T_s$ gives
\begin{equation*}
\begin{split}
 \mathbb E\big[\varphi(\mathsf Z^x(\mathfrak T_s))\big]
 &=\int_0^\infty\!\!\int_{\Rd}\varphi(x+y)
      K^{\mathrm{BM}^d}_{r;0,y}K^{\mathrm{BM}}_{s;r-s}\dd y\dd r\\
 &\quad+\int_0^\infty\!\!\int_{\Rd}\varphi(x+\ii y)
      K^{\mathrm{BM}^d}_{r;0,y}K^{\mathrm{BM}}_{s;r+s}\dd y\dd r .
\end{split}
\end{equation*}
In the second integral $\mathfrak T_s=-r$ and $K^{\mathrm{BM}}_{s;-r-s}=K^{\mathrm{BM}}_{s;r+s}$. In particular the outer BM in both integrals runs for the positive time $r$.

Write $\mathbb E_{\mathsf X}$ for expectation over $\mathsf X^0$ alone,\footnote{We hold $B_1$ and hence $\mathfrak T_s$ fixed and integrate with respect to the law of the independent BM $\mathsf X^0$.} put $t_-=\max\{-t,0\}$ and use $\xi\cdot y=\sum_{j=1}^d\xi_j y_j$ for $\xi\in\Rd$, $y\in\mathbb C^d$. For every $t\in\R$ we have
\begin{equation*}
\begin{split}
 \mathbb E_{\mathsf X}\left[\e^{-\ii\xi\cdot(\mathsf Z^x(t)-x)}\right]
     &=\e^{-t|\xi|^2/2},\\
 \mathbb E_{\mathsf X}\left|\e^{-\ii\xi\cdot(\mathsf Z^x(t)-x)}\right|
     &=\e^{t_-|\xi|^2/2}.
\end{split}
\end{equation*}
For $t\ge0$ we used the characteristic function of $\mathsf X^0(t)$. For $t<0$ the exponential inside the expectation is $\e^{\xi\cdot\mathsf X^0(-t)}$ and we used the moment generating function of $\mathsf X^0(-t)$. At $t=\mathfrak T_s$ the second identity gives integrability since
\[
 \mathbb E\big[\e^{(\mathfrak T_s)_-|\xi|^2/2}\big]
 \le 1+\mathbb E\big[\e^{-\mathfrak T_s|\xi|^2/2}\big]
 =1+\e^{-s|\xi|^2/2+s|\xi|^4/8}.
\]
Conditioning on $\mathfrak T_s$ gives
\begin{equation*}
\begin{split}
 \mathbb E\left[\e^{-\ii\xi\cdot(\mathsf Z^x(\mathfrak T_s)-x)}\right]
 &=\mathbb E\left[\e^{-\mathfrak T_s|\xi|^2/2}\right]
   =\e^{-s|\xi|^2/2+s|\xi|^4/8}.
\end{split}
\end{equation*}
An ordinary two-sided BM would give $\e^{-|t||\xi|^2/2}$ in the first identity. In Section~\ref{growthproof} we give the action of our process on the entire functions used in the proof of Theorem~\ref{growth}\textup{(ii)}.

\subsection{Solution classes and main results}
Write $L^r=L^r(\Rd;\R)$ with norm $|\cdot|_r$ and $\C(I;\mathsf B)$ for norm-continuous functions on $I$ with values in a Banach space $\mathsf B$. We call $U$ a mild solution if $z=\e^{-t/2}U$ satisfies \eqref{ie} at each positive time in the initial space, with prescribed initial value $f$. For finite $r$ we take the sum over the spatial coordinates in \eqref{ie} before taking the Bochner integral in $L^r$. Thus we require \eqref{ie} with this convention and
\[
 \int_0^t\e^{s/2}|D S_d(t-s)[z(s)^2]|_r\dd s<\infty
 \qquad\hbox{for each }t>0
\]
in the interval of existence. We assume no uniform bound on these integrals. Let $r=2p$, $1\le p<\infty$, and $d\le3r$. For $b>0$ put $\theta=d/(8r)$ and
\begin{equation}\label{class}
 \X_b^r=\left\{v\in\C([0,b];L^r)\cap\C((0,b];L^{2r}):
                    \lim_{t\downarrow0}t^\theta |v(t)|_{2r}=0\right\}.
\end{equation}
Use the norm $\sup_{0\le t\le b}|v(t)|_r+M_b(v)$, where
$M_b(v)=\sup_{0<t\le b}t^\theta |v(t)|_{2r}$. The weight makes it possible to treat equality in $d\le3r$ without a smallness condition on $|f|_r$.

\begin{mainframe}
\begin{thm}[Global $L^{2p}$ solutions]\label{main}
Let $1\le p<\infty$, $1\le d\le15$ and $d\le6p$. For every $f\in L^{2p}$ there exists a global mild solution $U$ of \eqref{ks} in $\C([0,\infty);L^{2p})$. For every $0<b<\infty$ this solution is unique in $\C([0,b];L^{2p})$.

Moreover, $U\in\X_b^{2p}$, the map $f\mapsto U|_{[0,b]}$ from $L^{2p}$ into $\X_b^{2p}$ is locally Lipschitz, and $U$ is smooth for $t>0$ with
\[
 \lim_{t\downarrow0}t^{d/(8p)}|U(t)|_\infty=0 .
\]
\end{thm}
\end{mainframe}

\begin{remark}
We emphasize that we assume neither smallness of the initial function $f\in L^{2p}(\Rd;\R)$ nor spatial compactness. We prove our results on the whole of $\Rd$. The initial function may depend on all $d$ spatial coordinates, and we require no special geometric relation among them.

In particular we have both existence and uniqueness in $\C([0,b];L^{2p})$ at $d=6p\le15$. In this critical dimension every mild solution in $\C([0,b];L^{2p})$ satisfies $U\in\C((0,b];L^{4p})$ and $t^{3/8}|U(t)|_{4p}\to0$ as $t\downarrow0$. We prove this additional regularity in Proposition~\ref{automatic} from the Bochner integral at each time. We also recover uniform smallness of the terminal integrals of the norms, even with the spatial derivatives taken separately. We make no assertion here for an IE defined only by an improper time integral.

For $15<d\le6p$ we obtain local existence in $\C([0,b];L^{2p})$ for some $b=b(f)>0$ and uniqueness in this class on every common interval of existence, by Lemma~\ref{loc} and Proposition~\ref{automatic}.
\end{remark}

For $f\in L^\infty$ we consider jointly measurable solutions bounded in the spatial $L^\infty$ norm on finite time intervals. We interpret the displayed iterated integral in \eqref{ie} using measurable representatives and require equality in $L^\infty$ for each $t>0$. We identify two solutions if they agree in $L^\infty$ at each time. For $t>0$ we take the spatially continuous representative given by the right side of \eqref{ie} for $z$, and multiply it by $\e^{t/2}$ for $U$. Write $\BUC$ for the bounded uniformly continuous functions on $\Rd$, with the uniform norm.
\begin{mainframe}
\begin{thm}[Bounded initial functions]\label{bounded}
For $1\le d\le15$ and $f\in L^\infty$ there is a unique global mild solution of \eqref{ks} bounded on each finite time interval. Its continuous representative is smooth for $t>0$ and converges weak-star in $L^\infty$ to $f$ at zero. It belongs to $\C(\Rp;\BUC)$ precisely when $f$ has a $\BUC$ representative. There are positive constants $C_d,c_d$ depending only on $d$ such that for every $0<T<\infty$,
\[
 \sup_{0<t\le T}|U(t)|_\infty
 \le C_d\e^{c_dT}|f|_\infty(1+|f|_\infty)^{149}.
\]
\end{thm}
\end{mainframe}

There is an interesting long time consequence of the form of our L-KS kernel and of the Burgers nonlinearity in \eqref{ks}. Put $\mathbf e_d=(1,\ldots,1)\in\Rd$, $\sigma=\mathbf e_d\cdot x/\sqrt d$ and
\[
 \Psi_d(\xi)=\tfrac12-\tfrac18(|\xi|^2-2)^2
            =\tfrac18|\xi|^2(4-|\xi|^2).
\]
The linear multiplier for $U$ is $\e^{t\Psi_d(\xi)}$. It grows exponentially for $0<|\xi|<2$, and the multiplier of $D$ vanishes on $\mathbf e_d^\perp$. For $d\ge2$ this hyperplane meets the sphere of maximal growth. Since the hyperplane has Lebesgue measure zero, the vanishing of the Fourier transform of the Burgers term there alone gives no $L^2$ estimate. In Theorem~\ref{growth}\textup{(i)} we use a neighborhood of this hyperplane whose width in the Burgers direction depends on the past $L^2$ norms of the solution. The loss in this width reappears as a time integral which we can estimate from below.

In Theorem~\ref{growth}\textup{(ii)} we allow $\widehat f$ to vanish identically on $\mathbf e_d^\perp$. Here the versatility of our Brownian-time approach is particularly apparent. Let us write the linear multiplier for $U$ and its reciprocal in terms of the same one-dimensional BM $B_1$ of Section~\ref{ibt}. With $\mathfrak T_s=s+B_1(s)$ we have
\begin{equation*}
\begin{split}
 \e^{s\Psi_d(\xi)}
 &=\e^{s/2}\mathbb E\left[\e^{\ii B_1(s)}\e^{-\ii B_1(s)|\xi|^2/2}\right],\\
 \e^{-s\Psi_d(\xi)}
 &=\mathbb E\left[\e^{-\mathfrak T_s|\xi|^2/2}\right]
   =\e^{-s|\xi|^2/2+s|\xi|^4/8}.
\end{split}
\end{equation*}
In the first identity the Brownian average of our angled Schr\"odinger propagator gives the convolution multiplier of the L-KS kernel in \eqref{lksfourier}. The factor $\e^{s/2}$ takes us from $z$ to $U$. In the second identity we use \emph{signed Brownian time with drift}. We apply it only after localization near $\xi=0$. For $\mathfrak T_s\ge0$ we obtain a nonnegative heat average by our choice of test function. For $\mathfrak T_s<0$ we stay in Fourier space. On $|\xi|\le1/2$ the contribution of these negative times to the expectation is bounded by $\mathbb E[\e^{-\mathfrak T_s}]=\e^{-s/2}$ (see \eqref{realclock}--\eqref{clockupper}).

To see what we gain, let $f$ and $U$ be as in Theorem~\ref{growth}. Suppose that $\sigma f\in L^1$ and that $\int_0^T|U(t)|_2^2\dd t=O(T^{d/2})$ as $T\to\infty$. Using signed Brownian time and the estimates in \eqref{nearpositive}--\eqref{heatcomparison}, we first show that $\int_0^\infty|U(t)|_2^2\dd t<\infty$.

In the cancellation identity \eqref{cancellow} we can now put $\xi=\varpi\mathbf e_d/\sqrt d$, divide by $\varpi$ and let $\varpi\downarrow0$ to obtain
\[
 \int_{\Rd}\sigma f(x)\dd x=-\frac{\sqrt d}{2}\int_0^\infty |U(t)|_2^2\dd t .
\]
For $f\ne0$ this forces the first moment in the Burgers direction to be strictly negative. If, in addition, $f$ vanishes outside a strip $|\sigma|\le R_0$, we obtain successively the identities for all the odd moments in $\sigma$ and arrive at a contradiction even when the first moment is negative. For the solutions of Theorems~\ref{main} and~\ref{bounded} we go further. The moment identities, the uniform bound in Theorem~\ref{bounded} and a differential inequality for an energy quotient allow us to replace the strip by a condition on exponential moments in the Burgers direction. See also Remarks~\ref{axialtail} and~\ref{onetail}.
\begin{mainframe}
\begin{thm}[$L^2$ nondecay and growth]\label{growth}
Let $d\ge2$, $f\in L^1\cap L^2$ and let $U\in\C(\Rp;L^2)$ be a real global distributional solution of \eqref{ks} with $U(0)=f$. Then $U\in\C(\Rp;L^1)$ and
\[
 \widehat U(t,\xi)=\e^{t\Psi_d(\xi)}\widehat f(\xi),
       \qquad \xi\in\mathbf e_d^\perp,\quad t\ge0 .
\]

\smallskip\noindent\textup{(i)}
Suppose $\xi_*\in\mathbf e_d^\perp$, $0<|\xi_*|<2$ and $\widehat f(\xi_*)\ne0$. Put $\Psi_*=\Psi_d(\xi_*)$. For some $c>0$,
\[
 \int_0^T \e^{-3\Psi_*t/2}|U(t)|_2^2\dd t\ge cT^{3/4},\qquad T\ge1 .
\]
Thus for $0<\upsilon\le3\Psi_*/2$,
\[
 \int_0^\infty \e^{-\upsilon t}|U(t)|_2^2\dd t=\infty,\qquad
 \limsup_{t\to\infty}\frac{\log |U(t)|_2}{t}\ge\frac34\Psi_* .
\]
The last inequality is strict if $|\xi_*|\ne\sqrt2$.

\smallskip\noindent\textup{(ii)}
Suppose $f\ne0$. If either $f$ vanishes outside some strip $|\sigma|\le R_0<\infty$, or $\sigma f\in L^1$ and $\int_{\Rd}\sigma f(x)\dd x\ge0$, then
\[
 \limsup_{T\to\infty} T^{-d/2}\int_0^T |U(t)|_2^2\dd t=\infty,\qquad
 \limsup_{t\to\infty} t^{-(d-2)/4}|U(t)|_2=\infty .
\]

\smallskip
For $2\le d\le15$ these assertions apply to the solutions of Theorems~\ref{main} and~\ref{bounded} for integrable initial functions under the respective hypotheses. For these solutions with $f\ne0$, both conclusions of \textup{(ii)} also hold if $\e^{\lambda_{\rm ax}|\sigma|}f\in L^1$ for every $\lambda_{\rm ax}>0$. In \textup{(i)}, if $|\xi_*|=\sqrt2$, these solutions satisfy, for some $c_f>0$,
\[
 c_f\,\frac{\e^{t/4}}{(1+t)^{1/4}}\le |U(t)|_2\le\e^{t/2}|f|_2,
 \qquad t\ge0 .
\]
\end{thm}
\end{mainframe}

\begin{remark}\label{growthrem}
If $\int_{\Rd}f(x)\dd x\ne0$, continuity of $\widehat f$ at zero gives the hypothesis of Theorem~\ref{growth}\textup{(i)} at all sufficiently small nonzero frequencies perpendicular to $\mathbf e_d$. Thus even a polynomial upper bound in time for $|U(t)|_2$ is impossible. For $f(x)=\varepsilon\e^{-|x|^2}$, $\varepsilon>0$, we can take $|\xi_*|=\sqrt2$.

We can even take initial functions with all moments zero in the last assertion of Theorem~\ref{growth}. Take $\widehat f$ real, even, smooth and supported in two small balls about $\pm\xi_*$, with $\widehat f(\xi_*)\ne0$, $|\xi_*|=\sqrt2$ and $\xi_*\perp\mathbf e_d$. Then $f$ is a real Schwartz function and all its moments vanish since $\widehat f$ vanishes near zero. In both examples we can take the initial function arbitrarily small.

To see the role of the strip alternative in \textup{(ii)}, take $0\le\psi\in\C_c^\infty(\Rd;\R)$, $\psi\ne0$, and $f=D\psi$. Then $f\ne0$ since $\psi$ has compact support, $\widehat f$ vanishes identically on $\mathbf e_d^\perp$ and $\int_{\Rd}\sigma f(x)\dd x=-\sqrt d\int_{\Rd}\psi(x)\dd x<0$. Also, \textup{(ii)} applies to every nonzero Schwartz initial function with all moments zero. We require no support restriction in the second alternative of \textup{(ii)}.
\end{remark}

\subsection{Our Brownian-time approach to the three global existence problems}\label{bt}
At first sight the fourth order KSB PDE \eqref{ks}, the time-fractional Burgers partial integro-differential equation (PIDE) in \cite{A26b} and the incompressible time-fractional Navier--Stokes PIDE in \cite{A26c} have very little in common. To see how our Brownian-time approach unifies our treatment of the three, let us write down the other two PIDEs and their IEs. We initiated this approach in our joint work with Zheng \cite{AZ01} and developed it further in \cite{A02,A03,A06,A11,A13a,A13b,A15,AX17}.

For $0<\beta<1$ we use the Riemann--Liouville fractional integral and the Caputo derivative
\[
 I_t^\alpha g(t)=\frac1{\Gamma(\alpha)}
       \int_0^t(t-s)^{\alpha-1}g(s)\dd s,\quad \alpha>0,\qquad
 {}^{\mathrm C}\pa_t^\beta g=\pa_t I_t^{1-\beta}(g-g(0)).
\]
After spatial testing we take all time identities in causal distributions on $(-\infty,T)$, $0<T<\infty$. We extend the difference $g-g(0)$ by zero for $t<0$ and interpret an initial term $g(0)$ as $\mathbf 1_{\{t>0\}}g(0)$. For absolutely continuous $g$ this derivative is $I_t^{1-\beta}g'$. Applying the Riemann--Liouville integral of order $\beta$ to the Caputo derivative of the same order gives
\begin{equation*}
\begin{split}
 I_t^\beta\!\left[{}^{\mathrm C}\pa_t^\beta g\right]
 &=I_t^\beta\!\left[\pa_t I_t^{1-\beta}(g-g(0))\right]\\
 &=\pa_t I_t^\beta I_t^{1-\beta}(g-g(0))
  =\pa_t I_t^1(g-g(0))=g-g(0).
\end{split}
\end{equation*}
Indeed, differentiation commutes with causal convolution and the two fractional integral kernels convolve to $\mathbf 1_{\{t>0\}}$.
The scalar time-fractional Burgers PIDE of \cite{A26b} on $(0,\infty)\times\Rd$ is
\begin{equation}\label{tfburgers}
\begin{split}
 {}^{\mathrm C}\pa_t^\beta u_\beta
 &=\tfrac12\Delta_d u_\beta-\tfrac12 I_t^{1-\beta}D(u_\beta^2),\\
 u_\beta(0,\cdot)&=f .
\end{split}
\end{equation}
Here $D=\sum_{j=1}^d\pa_{x_j}$ is precisely the Burgers derivative in \eqref{ks}. For $d\ge3$ and viscosity $\nu_{\rm NS}>0$ the incompressible time-fractional Navier--Stokes PIDE of \cite{A26c} on $(0,\infty)\times\Rd$ is
\begin{equation}\label{tfns}
\begin{split}
 {}^{\mathrm C}\pa_t^\beta\mathbf u_\beta
 &=\nu_{\rm NS}\Delta_d\mathbf u_\beta-I_t^{1-\beta}
 \big[\operatorname{div}(\mathbf u_\beta\otimes\mathbf u_\beta)
                  +\nabla\mathfrak p_\beta-\mathbf F\big],\\
 \operatorname{div}\mathbf u_\beta&=0,\qquad
 \mathbf u_\beta(0,\cdot)=\mathbf u_0,\qquad \operatorname{div}\mathbf u_0=0 .
\end{split}
\end{equation}
Here $\mathbf u_\beta$ is the velocity, $\mathfrak p_\beta$ is the pressure and $\mathbf F$ is the prescribed force. For a tensor $\mathsf T$, $(\operatorname{div}\mathsf T)_i=\sum_{j=1}^d\pa_{x_j}\mathsf T_{ij}$. For a smooth solenoidal velocity, $\operatorname{div}(\mathbf u_\beta\otimes\mathbf u_\beta)=(\mathbf u_\beta\cdot\nabla)\mathbf u_\beta$. Taking $I_t^0$ to be the identity and using the ordinary derivative at $\beta=1$ gives the usual Burgers and incompressible Navier--Stokes PDEs.

The placement of $I_t^{1-\beta}$ in \eqref{tfburgers} and \eqref{tfns} is essential. See also our joint work with Xiao \cite{AX17} and our two works in preparation on time-fractional Burgers PIDEs \cite{A26a,A26b}. To make the comparison precise, in \eqref{tfburgers} take $f\in L^r$ and $u_\beta\in L^\infty(0,T;L^r)$ for $2\le r<\infty$. In \eqref{tfns} take $\mathbf u_0\in L^2$, $\mathbf u_\beta\in L^\infty(0,T;L^2)$, $\mathbf F\in L^1(0,T;L^2)$ and a pressure which is a causal distribution in time with values in the tempered distributions in space. We use Euclidean norms for vectors and tensors. These hypotheses are for the following comparison of IEs. For the existence and uniqueness classes see \cite{A26b,A26c}.

Let $\Pi_{\mathrm{sol}}$ denote the Helmholtz--Leray projection with multiplier $\mathrm{Id}-\xi\otimes\xi/|\xi|^2$ for $\xi\ne0$. Applying $I_t^\beta$ and, in \eqref{tfns}, projecting onto solenoidal fields, gives in both cases
\begin{equation}\label{bothintegrated}
 v(t)=v_0+\nu_0 I_t^\beta\Delta_d v(t)+\int_0^t\mathsf G(v)(s)\dd s .
\end{equation}
Indeed, $I_t^\beta I_t^{1-\beta}=I_t^1$ gives ordinary time integration of the flux. For \eqref{tfburgers} take $v=u_\beta$, $v_0=f$, $\nu_0=1/2$ and $\mathsf G(v)=-D(v^2)/2$. For \eqref{tfns} take $v=\mathbf u_\beta$, $v_0=\mathbf u_0$, $\nu_0=\nu_{\rm NS}$ and $\mathsf G(v)=\Pi_{\mathrm{sol}}[\mathbf F-\operatorname{div}(v\otimes v)]$.

We justify the projection at low frequencies. First test in Fourier space on annuli, where the projection annihilates the pressure gradient. For an integer $m>d/2+2$ use the space $H^{-m}$ with norm $|(1+|\xi|^2)^{-m/2}\widehat g|_2$. Since
\[
 \big|\widehat{\Pi_{\mathrm{sol}}\operatorname{div}(v\otimes v)}(s,\xi)\big|
 \le (2\pi)^{-d/2}|\xi|\,|v(s)|_2^2 ,
\]
this term belongs to $L^\infty(0,T;H^{-m})$. The value of the multiplier at zero is immaterial. After testing in time the difference of the two sides of \eqref{bothintegrated} belongs to $H^{-m}$ and its Fourier transform is supported at zero. Hence it vanishes.

The restriction on the velocity is important. With zero force and zero initial velocity, $\mathbf u_\beta(t,x)=t\mathbf c$ and $\mathfrak p_\beta(t,x)=-\mathbf c\cdot x$ solve \eqref{tfns} for each constant vector $\mathbf c$. If $\mathbf c\ne0$, this velocity is outside $L^2$ and fails to satisfy \eqref{bothintegrated}.

Conversely, in the indicated class take the pressure of \cite{A26c}, given for $\xi\ne0$ by
\[
 \widehat{\mathfrak p_\beta}(s,\xi)
 =-\frac{\ii\xi\cdot\widehat{\mathbf F}(s,\xi)}{|\xi|^2}
   -\sum_{j,k=1}^d\frac{\xi_j\xi_k}{|\xi|^2}
                          \widehat{v_jv_k}(s,\xi).
\]
The first term is locally integrable in $\xi$ since $|\xi|^{-1}$ is locally square integrable for $d\ge3$. The second is bounded in $\xi$ by $C_d|v(s)|_2^2$. This defines a tempered distribution with $\nabla\mathfrak p_\beta=(\mathrm{Id}-\Pi_{\mathrm{sol}})[\mathbf F-\operatorname{div}(v\otimes v)]$. Subtract $v_0$ from \eqref{bothintegrated} and apply $\pa_t I_t^{1-\beta}$. This gives \eqref{tfns} with this pressure, and the same operation in the scalar case gives \eqref{tfburgers}. For the same velocity and force, two pressures can differ only by a distribution in time constant in space. Indeed, applying $\pa_t I_t^\beta$ to $I_t^{1-\beta}\nabla(\mathfrak p_\beta-\widetilde{\mathfrak p}_\beta)=0$ gives equality of their spatial gradients.

Write $K_\beta^{\nu_0}(t;x,y)$ for the fundamental solution of the linear part of \eqref{bothintegrated}, $S_\beta^{\nu_0}(t)$ for its operator and $S_\beta^{\nu_0}(0)g=g$. For $g\in L^2$, componentwise for vectors,
\begin{equation}\label{tfmult}
\begin{split}
 \widehat{S_\beta^{\nu_0}(t)g}(\xi)
 &=E_\beta(-\nu_0|\xi|^2t^\beta)\widehat g(\xi),\\
 E_\beta(w)&=\sum_{j=0}^\infty\frac{w^j}{\Gamma(1+\beta j)} .
\end{split}
\end{equation}
Here $E_\beta$ is the Mittag--Leffler function.

Let us see how Brownian time enters \emph{both} IEs. Let $\mathfrak S_\beta$ be a stable subordinator with $\mathbb E[\e^{-\lambda_0\mathfrak S_\beta(s)}]=\e^{-s\lambda_0^\beta}$, $\lambda_0>0$, and put $\mathfrak L_\beta(t)=\inf\{s>0:\mathfrak S_\beta(s)>t\}$. As in \cite{A13b,AX17,A26b}, for $t>0$ we have
\begin{equation}\label{inverseclock}
\begin{split}
 S_\beta^{\nu_0}(t)g
 &=\mathbb E\big[\e^{\nu_0\mathfrak L_\beta(t)\Delta_d}g\big],\\
 K_\beta^{\nu_0}(t;x,y)
 &=\mathbb E\big[K^{\mathrm{BM}^d}_{2\nu_0\mathfrak L_\beta(t);x,y}\big].
\end{split}
\end{equation}
Indeed, for $s>0$ the law of $\mathfrak S_\beta(s)$ has no atoms since, by continuation, its characteristic function has integrable modulus $\exp[-s|u|^\beta\cos(\pi\beta/2)]$. Hence $\mathbb P\{\mathfrak L_\beta(t)>s\}=\mathbb P\{\mathfrak S_\beta(s)\le t\}$.
The Laplace transform in $t$ of either side is $\lambda_0^{-1}\e^{-s\lambda_0^\beta}$. There is no mass at zero by right continuity of $\mathfrak S_\beta$ at zero. Taking the negative $s$ derivative and then integrating against $\e^{-a_0s}$, $a_0=\nu_0|\xi|^2$, gives
\begin{equation*}
\begin{split}
 \int_0^\infty\e^{-\lambda_0 t}\mathbb P\{\mathfrak L_\beta(t)\in\dd s\}\dd t
    &=\lambda_0^{\beta-1}\e^{-s\lambda_0^\beta}\dd s,\\
 \int_0^\infty\e^{-\lambda_0 t}\mathbb E\big[\e^{-a_0\mathfrak L_\beta(t)}\big]\dd t
    &=\frac{\lambda_0^{\beta-1}}{\lambda_0^\beta+a_0}.
\end{split}
\end{equation*}
For $\lambda_0^\beta>a_0$ the series in \eqref{tfmult} can be integrated term by term since the sum of the absolute integrals is $\lambda_0^{-1}\sum_{j\ge0}(a_0/\lambda_0^\beta)^j<\infty$. Its transform is the same fraction. By scaling of $\mathfrak S_\beta$, $\mathfrak L_\beta(t)$ has the law of $t^\beta\mathfrak L_\beta(1)$. Thus both functions of $t$ are continuous, and uniqueness of the Laplace transform gives equality for every $t>0$. This proves \eqref{inverseclock} since BM at time $2\nu_0s$ has multiplier $\e^{-\nu_0s|\xi|^2}$. In particular $0\le E_\beta(-a_0t^\beta)\le1$. By \eqref{inverseclock} the operators are contractions on $L^j$, $1\le j<\infty$.

At the half derivative we get back the BTBM of Section~\ref{ibt}. With our normalization,
\begin{equation}\label{halfbt}
\begin{split}
 S_{1/2}^{\nu_0}(t)g
 &=\mathbb E\big[\e^{\nu_0|B_1(2t)|\Delta_d}g\big]
   =2\int_0^\infty \e^{\nu_0s\Delta_d}g\,K^{\mathrm{BM}}_{2t;s}\dd s,\\
 K_{1/2}^{\nu_0}(t;x,y)
 &=2\int_0^\infty K^{\mathrm{BM}^d}_{2\nu_0 s;x,y}K^{\mathrm{BM}}_{2t;s}\dd s,\\
 K_{1/2}^{1/2}(t;x,y)&=K^{\mathrm{BTBM}^d}_{2t;x,y}.
\end{split}
\end{equation}
The kernel equalities in \eqref{inverseclock} and \eqref{halfbt} are equalities of densities. Indeed, for $s>0$, $2K^{\mathrm{BM}}_{2t;s}=(\pi t)^{-1/2}\e^{-s^2/(4t)}$ has Laplace transform $\lambda_0^{-1/2}\e^{-s\sqrt{\lambda_0}}$ in $t$. This proves $\mathfrak L_{1/2}(t)\stackrel{\rm law}=|B_1(2t)|$. In particular $S_{1/2}^{1/2}(t)g=b_g(2t,\cdot)$ for Schwartz $g$.

More generally, take independent standard one-dimensional BMs $B_1,B_2,\ldots$ starting at zero. Put $T_0(t)=t$ and $T_j(t)=|B_j(2T_{j-1}(t))|$. For $k\ge1$, $T_k(t)$ has the law of $\mathfrak L_{2^{-k}}(t)$ \cite{A13b}. In fact, if the preceding order is $\beta$, conditioning on the preceding time gives the transformed density
\[
 \lambda_0^{\beta-1}\int_0^\infty \e^{-w\lambda_0^\beta}2K^{\mathrm{BM}}_{2w;s}\dd w
  =\lambda_0^{\beta/2-1}\e^{-s\lambda_0^{\beta/2}},\qquad s>0 .
\]
By scaling, these one-time distributional identities hold at each $t>0$. Already $|B_1(2t)|$ can decrease, whereas $\mathfrak L_{1/2}$ is nondecreasing.

For the scalar flux we integrate $s^{-1/2}$ against $\lambda_0^{\beta-1}\e^{-s\lambda_0^\beta}\dd s$, the Laplace transform in $t$ of the law of $\mathfrak L_\beta(t)$. The result is $\sqrt{\pi}\lambda_0^{\beta/2-1}$. Thus by scaling and Laplace inversion
\begin{equation*}
\begin{split}
 \mathbb E[\mathfrak L_\beta(h)^{-1/2}]
 &=\frac{\sqrt\pi\,h^{-\beta/2}}{\Gamma(1-\beta/2)},\\
 \int_{\Rd}|\pa_{y_j}K_\beta^{\nu_0}(h;x,y)|\dd y
 &=\frac{h^{-\beta/2}}{\sqrt{\nu_0}\,\Gamma(1-\beta/2)},\qquad h>0 .
\end{split}
\end{equation*}
Indeed, $\pa_{y_j}K^{\mathrm{BM}^d}_{2\nu_0s;x,y}$ has $L^1(\dd y)$ norm $(\pi\nu_0s)^{-1/2}$ and sign independent of $s$ at each $y$. Thus we may differentiate \eqref{inverseclock} weakly in $y_j$ and integrate the absolute derivatives. By scaling of $\mathfrak L_\beta$, $K_\beta^{\nu_0}(h;x,y)=h^{-\beta d/2}K_\beta^{\nu_0}(1;h^{-\beta/2}(x-y),0)$ as densities. Thus it and its first spatial derivatives are continuous in $L^1$ for $h>0$. It follows by Young's inequality that the Burgers integral below exists in $L^{r/2}$, since $|u_\beta(s)^2|_{r/2}=|u_\beta(s)|_r^2$ and $\beta/2<1$.

Our two IEs now read
\begin{equation}\label{tfbies}
\begin{split}
 u_\beta(t,x)
 &=\big(S_\beta^{1/2}(t)f\big)(x)\\
 &\quad+\tfrac12\int_0^t\sum_{j=1}^d\int_{\Rd}
 \frac{\pa K_\beta^{1/2}(t-s;x,y)}{\pa y_j}\,u_\beta(s,y)^2\dd y\dd s,\\
 \mathbf u_\beta(t)
 &=S_\beta^{\nu_{\rm NS}}(t)\mathbf u_0+\int_0^t S_\beta^{\nu_{\rm NS}}(t-s)\Pi_{\mathrm{sol}}\mathbf F(s)\dd s\\
 &\quad-\int_0^t S_\beta^{\nu_{\rm NS}}(t-s)\Pi_{\mathrm{sol}}\operatorname{div}
        (\mathbf u_\beta\otimes\mathbf u_\beta)(s)\dd s .
\end{split}
\end{equation}
To verify both implications, fix the source $\mathsf G(v)$ in \eqref{bothintegrated}. We use $L^r+L^{r/2}$ in the scalar case, with the infimum of the sum of the two norms over all decompositions, and $H^{-m}$ in the vector case. In the latter case $\mathsf G(v)\in L^1(0,T;H^{-m})$ and $S_\beta^{\nu_0}$ is contractive there by \eqref{tfmult} and \eqref{inverseclock}. In the scalar case the derivative acting on the flux has been transferred to the kernel. Thus the displayed IEs are spatial distributional identities in these spaces. The stronger interpretations in the initial spaces are given in \cite{A26b,A26c} under the hypotheses there.

Apply a smooth Fourier cutoff equal to one on $|\xi|\le R$ and zero for $|\xi|\ge2R$. On this frequency support $\Delta_d$ is bounded in either space, with norm at most $C R^2$, by inserting a second smooth cutoff equal to one on the support and scaling its differentiated kernel. Let $g$ be the result of the first cutoff. We justify the use of \eqref{tfmult} also when $g$ need not belong to $L^2$. In the scalar case approximate the two summands before the cutoff by Schwartz functions in $L^r$ and $L^{r/2}$, respectively, and then apply the same cutoff. For the scalar source we approximate $v(s)^2$ in $L^{r/2}$ before applying the differentiated cutoff, whose kernel is in $L^1$. In the vector case use Schwartz approximation in $H^{-m}$. In each case the cutoff is bounded and \eqref{inverseclock} gives contractions in the indicated norms. On the fixed frequency band the operator series in \eqref{tfmult} converges in norm, uniformly on $[0,T]$, since
\[
 \sum_{j=0}^\infty\frac{(C\nu_0R^2T^\beta)^j}{\Gamma(1+j\beta)}<\infty .
\]
Thus the identity of the series with the heat average in \eqref{inverseclock} passes to $g$. Integrating the series term by term gives
\[
 S_\beta^{\nu_0}(t)g=g+\nu_0 I_t^\beta\Delta_d S_\beta^{\nu_0}(t)g .
\]
Apply this identity first to the cutoff initial function. Next, for each source time $s$, apply it to the cutoff source at $s$ with elapsed time $t-s$ and integrate in $s$ from zero to $t$. Adding gives the cutoff version of \eqref{bothintegrated} for the right side of \eqref{tfbies}, by associativity. All convolutions here are absolutely integrable on compact time intervals in the indicated norms. Conversely, the difference $w$ of two cutoff solutions with the \emph{same prescribed source} satisfies $w=\nu_0 I_t^\beta\Delta_d w$. Iterating $n$ times bounds its essential supremum norm in time by itself times
\[
 \frac{(C\nu_0 R^2 T^\beta)^n}{\Gamma(1+n\beta)}\longrightarrow0.
\]
Hence $w=0$. Letting $R\to\infty$ in spatial distributions proves the equivalence with \eqref{bothintegrated}. The right sides of \eqref{tfbies} are continuous in these spaces. Use strong continuity of the linear operators, and in the scalar integral use $L^1$ continuity of the derivative kernel away from zero and the integrable bound near zero. They specify the representatives at each time. In the vector IE the initial velocity is solenoidal, the source is projected and the multiplier in \eqref{tfmult} is scalar. Thus the velocity given by the IE is solenoidal in spatial distributions. The uniqueness just used concerns the linear equation for a prescribed source.

In the first IE replace $K_\beta^{1/2}(h;x,y)$, both in the initial term and under the $y_j$ derivative, by $\e^{h/2}K^{(d)}_{h;x,y}$ at elapsed time $h$. Writing $U$ for the new unknown, we obtain exactly the IE following \eqref{ie}. In the second IE the same integration in ordinary time accommodates the projected tensor flux of an incompressible fluid.

At $\beta=1/2$ the passage is particularly transparent. In \eqref{halfbt} the time of the outer standard BM in the scalar case is $|B_1(2h)|$. In \eqref{brownianaverage} the imaginary Brownian time and the Brownian angle are $\ii B_1(h)$ and $B_1(h)$. For $U$ we also multiply the resulting L-KS kernel by $\e^{h/2}$. The Burgers nonlinearity is unchanged.

By \eqref{lksfourier}, $S_d$ is a semigroup, so we can restart \eqref{ie} at each positive time, keeping $\e^{s/2}$ at the original time $s$. For $0<\beta<1$ and $a_0>0$ we have instead, as $h\downarrow0$,
\[
 E_\beta(-a_0(2h)^\beta)-E_\beta(-a_0h^\beta)^2
   =\frac{(2-2^\beta)a_0h^\beta}{\Gamma(1+\beta)}+O(h^{2\beta}).
\]
Thus a restart using just the value of the solution and the same fractional kernel fails already for the linear equation. We retain the earlier history in \eqref{tfbies}. It is this passage from Brownian time to the kernels and then to the nonlinear IEs that illustrates the versatility of our approach to the three global existence problems.
Our work in \cite{A06} and our joint work with Xiao \cite{AX17} are also foundational here. In \cite{A06} we brought together our work on the fourth order PDEs associated with Brownian-time processes (BTPs) and our work on the linearized KS process. In the second part of \cite{A06} we introduced BTP stochastic PDEs (BTP-SPDEs) and proved existence and uniqueness for the additive space-time white noise equation in dimensions $d=1,2,3$. There the stochastic integral equation (SIE) uses the Brownian-time Brownian motion density.

In our joint work with Xiao \cite{AX17} we used Allouba's L-KS kernel to formulate the SIE for L-KS SPDEs and its Fourier transform to study the solutions. Under the hypotheses of \cite[Theorem~1.1]{AX17} we obtained exact temporal moduli in dimensions $d=1,2,3$. In space we obtained exact uniform and local moduli for the spatial derivative in dimension one and for the solution in dimension three, and upper bounds for the corresponding moduli of the solution in dimension two (see \cite[Theorem~1.2 and Remark~1.2]{AX17}). We also obtained the identification in law, up to a multiplicative constant, with bifractional Brownian motion at a fixed spatial point for $\vartheta=0$ and zero initial function, and showed the critical role of the half derivative in the spatial moduli of the time-fractional stochastic partial integro-differential equations (SPIDEs).

The way the same kernel enters the two problems is particularly transparent in the additive case. For $d=1,2,3$, parameters $(1,1)$, zero initial function and space-time white noise $\mathscr W$ with Lebesgue control measure, the L-KS stochastic convolution in \cite{AX17} is
\[
 \mathcal U_{\rm add}(t,x)=\int_0^t\!\int_{\Rd} K^{(d)}_{t-s;x,y}\,\mathscr W(\dd s,\dd y).
\]
The white noise isometry and Plancherel give, for a spatial increment $\mathbf h\in\Rd$,
\begin{equation*}
\begin{split}
 &\mathbb E\big|\mathcal U_{\rm add}(t,x+\mathbf h)-\mathcal U_{\rm add}(t,x)\big|^2\\
 &\qquad=\frac1{(2\pi)^d}\int_{\Rd}|\e^{\ii \mathbf h\cdot\xi}-1|^2
                 \int_0^t\e^{-s(|\xi|^2-2)^2/4}\dd s\dd\xi .
\end{split}
\end{equation*}
For $q_0=|\xi|^2-2\ne0$ the inner integral equals $4(1-\e^{-tq_0^2/4})/q_0^2$. Its value at $q_0=0$ is $t$. Its decay of order $|\xi|^{-4}$ at infinity gives integrability for $d<4$. Here we differentiate the same kernel in the Burgers direction and integrate it against the square of the solution. It is the local $L^2$ mass of the solution that we shall need to estimate. Lemmas~\ref{coercive} and~\ref{cont} give the two estimates that allow us to do this and continue the solution.

\subsection{Local and global KSB solutions}
Theorem~\ref{main} gives global solutions for arbitrary $L^2$ initial functions through dimension six, $L^4$ initial functions through dimension twelve and $L^5$ initial functions through dimension fifteen. We impose no additional $L^2$ hypothesis when $p>1$. At $d=6p$ interpolation gives
$\sqrt t\,|U(t)|_{6p}\le |U(t)|_{2p}^{1/3}(t^{3/4}|U(t)|_\infty)^{2/3}\to0$, the KSB trace used in \cite{A26a}.

To compare \eqref{ks} with earlier work, put $U_{\rm BG}(t,x)=U(t/2,x/2)$. Then
\[
 \pa_tU_{\rm BG}+\Delta_d^2U_{\rm BG}+\Delta_dU_{\rm BG}+\tfrac12D(U_{\rm BG}^2)=0 .
\]
This is (1.1) of Biagioni and Gramchev \cite{BG98} with lower order operator $\Delta_d$ and $F_j(U_{\rm BG})=U_{\rm BG}^2/2$. Their critical Lebesgue exponent is then $d/3$. See \cite[Proposition~2.1 and Theorem~3.1]{BG98} for local solutions and their Theorem~6.3 for global solutions for arbitrary $L^2$ initial functions when $d<6$. Biagioni and Gramchev \cite[p.~23]{BG98} discuss Guo's earlier result \cite{G91} for initial functions in $H^{s_1}$, $s_1>d/2$. We used our L-KS kernel in \cite{A23} to obtain local existence and uniqueness on common intervals for $d<6p$. We treat the critical dimension $d=6p$ for both KSB and the time-fractional Burgers equation in \cite{A26a}. Here we give a self-contained proof of the critical KSB uniqueness assertion for the Bochner integral in \eqref{ie}.

Galaktionov, Mitidieri and Pohozaev \cite[Theorems~4.1 and~5.3 in the preprint]{GMP} stated global classical solvability through dimension six for $L^\infty\cap H^4$ initial functions. In their (4.1)--(4.4) take $\ell=1$, $d_j=-1$ and power two, the critical power being $1+6/d$. The quadratic flux is admissible for $d\le6$ in the KS SPDE on bounded $C^2$ domains considered by Bechtel, Germ and Veraar \cite[Assumption~8.10 and Theorem~8.11 in the preprint]{BGV26}. Larkin \cite[Theorem~3.1]{L22} treats the gradient system through dimension seven on smooth bounded domains with restrictions on the domain and the size of the initial functions.

In dimension one Li, Ke, Qiu and Zhang \cite[Theorem~A]{LKQZ26} obtain global existence and uniqueness for arbitrary real $L^2$ initial functions. In the above normalization they obtain, for $|U_{\rm BG}(0)|_2\le S$,
\[
 |U_{\rm BG}(t)|_\infty\le C_S(1+\log t)^{13},\qquad t>2 .
\]
Our Theorem~\ref{bounded} allows bounded initial functions of infinite energy, and the $L^2$ growth in Theorem~\ref{growth} concerns $d\ge2$.

For decay and pointwise estimates for generalized KS systems see Zhang \cite{Z93}, Zhao and Tang \cite{ZT00} and Zhang, Li and Fang \cite{ZLF19}. Zhao and Tang \cite[Theorem~1 and Remark~2]{ZT00} allow arbitrary spatial dimension under a linear stability condition and a smallness assumption on the initial function. See also their discussion of \cite{Z93} on pp.~424--425.

Zhang, Li and Fang \cite[(1.1), Theorems~1.1 and~3.2]{ZLF19} considered a generalized KS system for an $n$-component function on $\R^n$, $n\ge3$, with linear part $\pa_t+a_{\rm Z}\Delta_n+b_{\rm Z}\Delta_n^2+c_{\rm Z}$, where $a_{\rm Z},b_{\rm Z},c_{\rm Z}>0$, $a_{\rm Z}^2<4b_{\rm Z}c_{\rm Z}$ and $c_{\rm Z}>1/2$.
They assumed smallness of the initial function in $H^\ell\cap L^1$, $\ell\ge5+\lfloor n/2\rfloor$.
In particular, their linear Fourier growth rate has maximum $a_{\rm Z}^2/(4b_{\rm Z})-c_{\rm Z}<0$. In our KSB PDE \eqref{ks} the maximal linear Fourier growth rate is $1/2$.
For our $z$ PDE \eqref{zpde} the corresponding coefficients are $(a_{\rm Z},b_{\rm Z},c_{\rm Z})=(1/2,1/8,1/2)$. Thus $a_{\rm Z}^2=4b_{\rm Z}c_{\rm Z}$ and the maximum is zero. Moreover the Burgers term carries the factor $\e^{t/2}$. We impose no smallness condition on the initial function.

For $7\le d\le15$ Theorems~\ref{main} and~\ref{bounded} give global solutions of \eqref{ks} on $\Rd$ for every $f\in L^{d/3}$ and for every $f\in L^\infty$, respectively. In particular, we need no additional boundedness or finite energy assumption on the critical initial function.

For a smooth solution with sufficient spatial decay, multiplication of \eqref{zpde} by $2z$ gives
\begin{equation}\label{ordinary}
 |z(t)|_2^2+\tfrac14\int_0^t|(\Delta_d+2)z(s)|_2^2\dd s=|f|_2^2 .
\end{equation}
Omitting the lower order term $-\Delta_d U/2$ in \eqref{ks}, we have the scaling
\[
 U_\iota(t,x)=\iota^3 U(\iota^4t,\iota x),\qquad
 |U_\iota(t)|_{2p}=\iota^{3-d/(2p)}|U(\iota^4t)|_{2p},\qquad \iota>0 .
\]
Thus $L^{2p}$ is critical at $d=6p$ and, in particular, $L^2$ is critical at $d=6$. In higher dimensions we need information about how the energy is distributed in space.

The form of the IE suggests where to look for this information. We shall integrate along the entire Burgers direction. Indeed, if $DW=0$ and the boundary term vanishes, then
\[
 \int_{\Rd}WzD(z^2)\dd x=\tfrac23\int_{\Rd}D(Wz^3)\dd x=0 .
\]
We can thus localize in the transverse variables without losing the cancellation. The weighted biharmonic estimate of Lemma~\ref{coercive} gives the needed control of the local $L^2$ mass. In Lemma~\ref{cont} we use the derivative of our L-KS kernel to turn this control into a continuation estimate. We need no positivity of the kernel.

\section{The L-KS kernel and local solutions}\label{local}
For each multi-index $\alpha$, integer $J\ge0$ and $0<t\le T<\infty$,
\begin{equation}\label{kernel}
 |\pa^\alpha K_t^{(d)}(x)|\le C_{\alpha,J,T,d}\,
 t^{-(d+|\alpha|)/4}(1+|x|t^{-1/4})^{-J}.
\end{equation}
Indeed, substituting $\xi'=t^{1/4}\xi$ in the inversion formula reduces the assertion to uniform Schwartz bounds for
$(\ii\xi')^\alpha\exp[-(|\xi'|^2-2\sqrt t)^2/8]$. Differentiation and quartic decay give those bounds. The multipliers give the semigroup identity and $\int K_t^{(d)}=\e^{-t/2}$. For $t>0$ the kernel and its spatial derivatives are continuous in $t$ in each $L^j$, $1\le j\le\infty$, by the same Schwartz bounds on compact positive-time intervals. At zero use
\[
 S_d(t)g-g=\int_{\Rd} K_t^{(d)}(y)\big[g(\cdot-y)-g\big]\dd y
                    +(\e^{-t/2}-1)g .
\]
For every $\epsilon>0$, \eqref{kernel} gives $\int_{|y|>\epsilon}|K_t^{(d)}(y)|\dd y\to0$ and the $L^1$ norms are uniformly bounded for $0<t\le T$. Translation continuity gives strong continuity on $L^j$, $1\le j<\infty$, on $\C_0$ (continuous functions vanishing at infinity) and on $\BUC$. For $1\le j\le k\le\infty$, Young's inequality gives
\begin{equation}\label{young}
 |\pa^\alpha S_d(t)g|_k\le C t^{-|\alpha|/4-(d/4)(1/j-1/k)}|g|_j .
\end{equation}
Constants below may depend on the fixed dimension, exponents and finite time horizon. We specify other dependencies when they arise.

\begin{lem}[Local solutions and continuation]\label{loc}
Let $2\le r<\infty$ and $d\le3r$. For each $f\in L^r$ there exists, for some $b>0$, a mild solution in $\X_b^r\subset\C([0,b];L^r)$. The regularity and local Lipschitz dependence assertions of Theorem~\ref{main} hold locally, with $p=r/2$. On every common interval $[0,b]$ uniqueness holds in $\C([0,b];L^r)$ if $d<3r$ and in $\X_b^r$ if $d=3r$. For bounded data we have local existence, uniqueness, positive-time smoothness and the initial convergence of Theorem~\ref{bounded} in every dimension. For the solutions just constructed, if the maximal time $T_*$ is finite, then $\sup_{s_0\le t<T_*}|z(t)|_\infty=\infty$ for each $0<s_0<T_*$.
\end{lem}
\begin{proof}
\emph{The endpoint at zero.}
For a Cauchy sequence in \eqref{class} we have uniform limits of $v_n$ in $L^r$ and of $t^\theta v_n$ in $L^{2r}$, extending the latter by zero at zero. Spatial testing identifies the second limit at every $t>0$ with $t^\theta$ times the first. Thus $\X_b^r$ is complete. Set
\[
 \B(v,w)(t)=-\tfrac12\int_0^t\e^{s/2}D S_d(t-s)(vw)(s)\dd s,
 \qquad \delta_r=\tfrac34-2\theta\ge0.
\]
We put $\B(v,w)(0)=0$. For $v,w\in\X_b^r$ and $b\le1$,
\begin{equation}\label{bil}
 \|\B(v,w)\|_{\X_b^r}\le C b^{\delta_r} M_b(v)M_b(w).
\end{equation}
In fact $|(vw)(s)|_r\le s^{-2\theta}M_t(v)M_t(w)$ for $0<s<t$. The integrals bounding $|\B(v,w)(t)|_r$ and $t^\theta|\B(v,w)(t)|_{2r}$, apart from these two suprema and a constant, are
\[
 t^j\int_0^t(t-s)^{-1/4-j}s^{-2\theta}\dd s
 =t^{\delta_r}\operatorname{Beta}(1-2\theta,3/4-j),
 \qquad j=0,\theta .
\]
Both beta integrals are finite even at $\theta=3/8$. The two suprema tend to zero. This proves the required traces, including when $\delta_r=0$. Continuity at positive times follows by cutting off a short interval at the upper limit and applying dominated convergence on the remainder.

For $f_1\in\C_c^\infty(\Rd)$, \eqref{young} gives
\[
 M_b(S_d(\cdot)f)\le C'|f-f_1|_r+C'b^\theta|f_1|_{2r}.
\]
Approximation first and then decreasing $b$ gives $M_b(S_d(\cdot)f)\to0$. At $d=3r$ we have $\delta_r=0$ in \eqref{bil}. It is this vanishing linear trace that allows arbitrary $f\in L^r$.

Choose $\epsilon>0$ with $4C\epsilon\le1/2$ in \eqref{bil}, and then $b\le1$ with $M_b(S_d(\cdot)f)\le\epsilon/2$. For each $g$ with $C'|g-f|_r\le\epsilon/2$ take the closed ball in $\X_b^r$ of radius $\epsilon$ about $S_d(\cdot)g$. For $v,w$ in this ball, $M_b(v),M_b(w)\le2\epsilon$, and
\begin{equation*}
\begin{split}
 \|\B(v,v)\|_{\X_b^r}&\le4C\epsilon^2\le\epsilon/2,\\
 \|\B(v,v)-\B(w,w)\|_{\X_b^r}
 &\le4C\epsilon\|v-w\|_{\X_b^r}\le\tfrac12\|v-w\|_{\X_b^r}.
\end{split}
\end{equation*}
Thus $v\mapsto S_d(\cdot)g+\B(v,v)$ has a unique fixed point there. For two such data the same difference estimate applies to their fixed points, since it only uses the bound on $M_b$. Their distance in $\X_b^r$ is at most twice that of the two linear terms, which is bounded by a constant times the $L^r$ distance of the data. For two solutions in $\X_b^r$ with the same initial function, decrease the interval until both weighted traces are small and use \eqref{bil} on the difference. This proves agreement near zero.

\emph{Restart and smoothing.}
We record the restart formula also for the solutions to be compared in Proposition~\ref{automatic}. For $s\ge0$ and $h>0$ with $s+h$ in the interval of existence,
\[
 z(s+h)=S_d(h)z(s)
 -\tfrac12\int_0^h\e^{(s+\nu)/2}D S_d(h-\nu)z(s+\nu)^2\dd\nu .
\]
Indeed, for $0<\nu<s$, convolution of the differentiated kernels and Young's inequality give
\[
 S_d(h)D S_d(s-\nu)g=D S_d(s+h-\nu)g,\qquad g\in L^{r/2}.
\]
For a solution merely continuous into $L^r$, apply the bounded operator $S_d(h)$ to the $L^r$ Bochner integral at $s$, using $g=z(\nu)^2$ in this identity. The derivatives may already have been summed. Splitting the integral at $s$ now gives the formula. For $s=0$ the earlier integral is empty. For bounded data use Fubini's theorem with the $L^1$ kernel bounds $C_T$ and $C_T(s-\nu)^{-1/4}$. The same calculation in reverse joins a restarted solution to the original one.

For $0<s\le b$ and a solution $z\in\X_b^r$ the restarted IE also holds in $L^{2r}$ on $[s,b]$. Indeed, $z^2\in\C([s,b];L^r)$ and the derivative power from $L^r$ to $L^{2r}$ is $1/4+\theta<1$. Thus the integral converges in $L^{2r}$, and testing in space identifies it with the integral in $L^r$.

On $[s,s+\ell]\subset[0,T]$ the difference estimate in $\C([s,s+\ell];L^{2r})$ uses $L^r$ to $L^{2r}$ with derivative power $1/4+\theta<1$. Its coefficient is at most $C_T\ell^{3/4-\theta}$ times the sum of the two supremum $L^{2r}$ norms. Subdivision therefore gives uniqueness on positive-time intervals for our constructed solutions. For $d<3r$, using $L^{r/2}$ to $L^r$ gives power $1/4+d/(4r)<1$, hence the factor $\ell^{\delta_r}$ and uniqueness in $\C([0,b];L^r)$ from zero. At $d=3r$ the latter power is one, so this last argument no longer applies.

Starting with $g=z(s)\in L^{2r}$, use the sum of
\[
 \sup_{0\le h\le \ell}|z(s+h)|_{2r},\qquad
 \sup_{0<h\le \ell} h^\theta |z(s+h)|_\infty .
\]
Take continuity in $L^{2r}$ up to the initial time and in $\BUC$ for $h>0$. This space with the sum norm is complete by the same spatial testing argument. Put one factor of the product in $L^{2r}$ and the other in $L^\infty$. For $j=0,\theta$, \eqref{young} gives the time integrals
\[
 h^j\int_0^h(h-\nu)^{-1/4-j}\nu^{-\theta}\dd\nu
  =h^{3/4-\theta}\operatorname{Beta}(1-\theta,3/4-j).
\]
Thus the bilinear bound is $C_T\ell^{3/4-\theta}$ and the linear bound is $C_T|g|_{2r}$. If $4C_T^2\ell^{3/4-\theta}|g|_{2r}\le1/2$, contraction on the ball about zero of radius $2C_T|g|_{2r}$ gives this bound for the solution. The $L^{2r}$ uniqueness just proved identifies it on the overlap. For $s=\ell=t/2$ and $g=z(t/2)$ we have
\begin{equation*}
\begin{split}
 \ell^{3/4-\theta}|g|_{2r}
 &\le(t/2)^{\delta_r}M_t(z)\longrightarrow0,\\
 t^{2\theta}|z(t)|_\infty
 &\le 2^{1+2\theta} C_T M_t(z)\longrightarrow0 .
\end{split}
\end{equation*}
Here $2\theta=d/(8p)$. On any compact interval $I=[a_I,b_I]$ of positive times we may restart strictly to the left of each point with a common length, using the bound of $|z|_{2r}$ on $[a_I/2,b_I]$. This gives continuity into $\BUC$ throughout $[a_I,b_I]$.

\emph{Bounded initial functions.}
For the contraction take bounded continuous maps from $(0,\ell]$ into $\BUC$, with the supremum norm, and attach $f$ at zero. In the uniform norm the bilinear constant on an interval of length $\ell$ in $[0,T]$ is at most $C_T \ell^{3/4}$. This gives a time and a uniform bound depending only on $d,T,|f|_\infty$. For two bounded measurable solutions let $M$ bound the sum of their spatial $L^\infty$ norms on the interval. After agreement up to its left endpoint, the supremum of the $L^\infty$ norm of the difference is at most $C_T\ell^{3/4}M$ times itself. Use intervals on which this factor is less than one. These bounds use the iterated scalar integrals with measurable representatives, so no strong measurability into $L^\infty$ is needed. For a bounded integrand the last $\epsilon$ units of the convolution have norm at most $C_T\epsilon^{3/4}$ times its bound. On the earlier interval use continuity of the derivative kernel in $L^1$ under both translation and change of positive time. Thus the IE gives a $\BUC$-valued solution continuous for $t>0$. At zero the integral tends to zero in norm. The linear term tends weak-star to $f$ by duality with $L^1$, and tends in norm for $f\in\BUC$.

\emph{Regularity, continuation and dependence.}
For each compact positive-time interval restart strictly to its left. Differentiate the nonlinear term once in space in distributions. Two derivatives on the kernel have $L^1$ bound $C_T h^{-1/2}$. At the next step keep those two derivatives on the kernel and put the derivatives already obtained on $z^2$. At each finite order we can take all the successive restarts before the left endpoint of the given interval. The kernel estimates and dominated convergence give continuity of each spatial derivative into $\BUC$ there. Indeed, the part with elapsed time at most $\epsilon$ is bounded in the uniform norm by $C\sqrt\epsilon$, and away from zero elapsed time the differentiated kernel is continuous in $L^1$. For the finite-$r$ solutions the same induction in $L^r$ uses the product rule with one factor in $L^r$ and the other bounded. Spatial testing of the restarted IE gives \eqref{zpde} distributionally, since $\pa_t S_d(t)=-(\Delta_d+2)^2S_d(t)/8$ on Schwartz functions. The right side is now continuous, as are all its spatial derivatives. Integrating the right side in time in $\BUC$ gives the same increments as those of $z$ by spatial testing. Applying this to the spatial derivatives and iterating gives smoothness. In particular $z(t)\in\C_0$ in the finite-$r$ case, by uniform continuity and integrability.

Join the local solutions on their common intervals by uniqueness in the classes just constructed. Suppose their maximal time $T_*$ is finite, take $T>T_*$ and assume a uniform $L^\infty$ bound on $[s_0,T_*)$, $s_0>0$. The bounded construction gives a common restart length. For finite $r$, $|z^2|_r\le|z|_\infty|z|_r$ and the $h^{-1/4}$ derivative bound propagate the $L^r$ norm there by subdivision. Indeed, for $|z|_\infty\le M_\infty$ and $s\le t\le s+\ell$ before $T_*$,
\[
 |z(t)|_r\le C_T|z(s)|_r+
 C_T M_\infty \ell^{3/4}\sup_{s\le\nu\le t}|z(\nu)|_r .
\]
Choose $\ell$ to make the last coefficient at most $1/2$ and take suprema first on compact subintervals. This bounds each such supremum by $2C_T|z(s)|_r$. Finitely many subdivisions give a uniform $L^r$ bound up to $T_*$. In $L^r\cap\BUC$ with the sum norm, the bilinear bound is $C_T\ell^{3/4}$ by the product estimate above and its uniform norm counterpart. We thus have a common positive restart length also in this space. Restarting sufficiently close to $T_*$ continues the solution beyond $T_*$, since $|g|_{2r}\le |g|_r^{1/2}|g|_\infty^{1/2}$ preserves the required continuity. In the bounded case the bounded restart alone gives the contradiction.

For the dependence on the initial function, let $I$ be a compact positive-time interval of existence starting within the first contraction interval. Put $\mathcal L_r=L^r\cap L^{2r}$ with the sum norm and let $\Lambda_I=\sup_{s\in I}\|z(s)\|_{\mathcal L_r}$. On $[s,s+\ell]\subset I$, $\ell\le1$, the bilinear constant in $\C([s,s+\ell];\mathcal L_r)$ is at most $C_T \ell^{3/4-\theta}$ by \eqref{young}. Increase $C_T$ to bound the linear operators there. Choose $\ell$ so that
\[
 C_T \ell^{3/4-\theta}(2\Lambda_I+2)\le1/2.
\]
On the closed ball of radius one about the reference trajectory $z$, the restart map for an initial function $g$ has Lipschitz constant at most $1/2$. Its value at $z$ differs from $z$ by at most $C_T\|g-z(s)\|_{\mathcal L_r}$. Thus for this last quantity at most $1/2$ the ball is invariant and the solution map has Lipschitz constant at most $2C_T$. Subdivide $I$ into finitely many such intervals and reduce the initial neighborhood accordingly. If $a_I>0$ is the left endpoint of $I$, evaluation there from the initial contraction interval into $\mathcal L_r$ has norm at most $1+a_I^{-\theta}$. This proves local Lipschitz dependence in \eqref{class}.
\end{proof}

\subsection{Uniqueness in the critical dimension}\label{critical}
At $d=3r$ the estimate from $L^{r/2}$ to $L^r$ for the derivative of our L-KS kernel gives the nonintegrable time power $-1$. We show how to use the Bochner integral in the IE itself to get around this difficulty. We adapt the argument for dimension six in our work \cite{A26a} to all $r=2p\ge2$. The estimate below uses the power $r-1$ of an integral of absolute values and applies also to nonintegral $r$.

\begin{prop}\label{automatic}
Let $2\le r<\infty$, $d=3r$ and $0<b<\infty$. Every solution $z$ of \eqref{ie} in $\C([0,b];L^r)$, with the Burgers integral taken in the Bochner sense at each $t\in(0,b]$ after summation in the spatial directions, belongs to $\X_b^r$. Moreover,
\[
 \lim_{\delta\downarrow0}\sup_{0<t\le b}
 \sum_{j=1}^d\int_{\max(0,t-\delta)}^t
 \e^{s/2}\big|\pa_{x_j}S_d(t-s)[z(s)^2]\big|_r\dd s=0 .
\]
In particular we have uniqueness in $\C([0,b];L^r)$.
\end{prop}
\begin{proof}
\emph{An estimate for the Burgers integral.}
Let $I=[u,v]\subset[0,b]$, $u<v$. For $g_1,g_2,w\in\C(I;L^r)$ and $u\le s<t\le v$ put
\[
 \mathcal G_{g_1,g_2}(t,s)=\e^{s/2}D S_d(t-s)[g_1(s)g_2(s)],\qquad
 \mathcal G_w=\mathcal G_{w,w}.
\]
Off the time diagonal these functions are jointly continuous in $(t,s)$ into $L^r$ and into $\BUC$. Indeed $g_1g_2$ is continuous into $L^{r/2}$. Use continuity of the derivative kernel at positive times in $L^{r/(r-1)}$ and in the conjugate space of $L^{r/2}$, including $L^\infty$ when $r=2$. Put, with the first integral taken whenever it exists,
\begin{equation*}
\begin{split}
 \mathcal P_I(g_1,g_2)(t)&=\int_u^t\mathcal G_{g_1,g_2}(t,s)\dd s,\qquad
 \mathfrak n_I(w)=\sup_{t\in I}\int_u^t|\mathcal G_w(t,s)|_r\dd s,\\
 [w]_I&=\left(\int_I |w(s)|_r^{8r}\dd s\right)^{1/(8r)},\qquad
 \Lambda_w=1+\sup_{s\in I}|w(s)|_r .
\end{split}
\end{equation*}
We use $[\,\cdot\,]_I$ also for strongly measurable $L^r$-valued functions, allowing the value $+\infty$. When $\mathfrak n_I(w)<\infty$, $\mathcal P_I(w,w)$ is strongly measurable. Indeed, cutting the integral off at $\max(u,t-\epsilon)$ gives continuous functions of $t$ converging in $L^r$ at each $t$ as $\epsilon\downarrow0$. For $w\in\C(I;L^r)$ with $\mathfrak n_I(w)<\infty$ we claim that
\begin{equation}\label{powercrit}
 [\mathcal P_I(w,w)]_I^r
   \le C_b\,\mathfrak n_I(w)\Lambda_w^{r-2}[w]_I^r .
\end{equation}
The constant is independent of $I$ and $w$. We do not yet know that $\mathfrak n_I(z)$ is finite for our given solution.

Fix $t\in(u,v]$. Let $Y_w(s)=|w(s)|_r$ and
\[
 H_w(t,s,x)=\int_s^t|\mathcal G_w(t,\nu)(x)|\dd\nu .
\]
Take the continuous spatial representatives for $\nu<t$. By Minkowski's inequality $|H_w(t,u,\cdot)|_r\le\mathfrak n_I(w)$. On each finite ball the time integral of the spatial $L^1$ norms is finite by H\"older's inequality. Fubini's theorem there and exhaustion of $\Rd$ identify the Bochner integral with the pointwise integral almost everywhere. Hence $|\mathcal P_I(w,w)(t,x)|\le H_w(t,u,x)$ for almost every $x$, where we write $\mathcal P_I(w,w)(t,x)$ for the representative so obtained.

For such $x$ the function $s\mapsto H_w(t,s,x)$ is absolutely continuous with value zero at $t$. The ordinary chain rule, valid also for nonintegral $r$, gives
\[
 H_w(t,u,x)^r
 =r\int_u^t |\mathcal G_w(t,s)(x)|H_w(t,s,x)^{r-1}\dd s .
\]
Integrating in $x$ and using Tonelli's theorem gives
\begin{equation}\label{tailcrit}
 |\mathcal P_I(w,w)(t)|_r^r
 \le r\int_u^t|\mathcal G_w(t,s)|_\infty
            |H_w(t,s,\cdot)|_{r-1}^{r-1}\dd s .
\end{equation}
Put $h=t-s$ and take $s+h/4\le q\le s+h/2$. By the semigroup identity and \eqref{young},
\[
 |\mathcal G_w(t,s)|_\infty
 =|S_d(t-q)\mathcal G_w(q,s)|_\infty
 \le C_b h^{-3/4}|\mathcal G_w(q,s)|_r .
\]
Here $h/2\le t-q\le3h/4$ and $d/(4r)=3/4$. Let $\mathfrak M$ be the uncentered Hardy--Littlewood maximal operator on the time line, extending functions on $I$ by zero. We estimate $H_w$ directly in $L^{r-1}$. Since $r/2\le r-1$ and $d=3r$, the derivative exponent in \eqref{young} from $L^{r/2}$ to $L^{r-1}$ is
\[
 \tfrac14+\tfrac{3r}4\left(\tfrac2r-\tfrac1{r-1}\right)
 =1-\gamma_r,\qquad \gamma_r=\tfrac3{4(r-1)}>\tfrac1{2r}.
\]
At $r=2$ this is the $L^1$ to $L^1$ derivative estimate. For every $r\ge2$, $\gamma_r-1/(2r)=(r+2)/(4r(r-1))>0$, so the power $-1+\gamma_r$ is integrable to the power $2r/(2r-1)$ at zero. By Minkowski's inequality and then H\"older's inequality with exponents $2r/(2r-1)$ and $2r$,
\begin{equation*}
\begin{split}
 |H_w(t,s,\cdot)|_{r-1}
 &\le C_b\int_s^t(t-\nu)^{-1+\gamma_r}Y_w(\nu)^2\dd\nu\\
 &\le C_b h^{\gamma_r-1/(2r)}
                 \left(\int_s^tY_w(\nu)^{4r}\dd\nu\right)^{1/(2r)}
 \le C_b h^{\gamma_r}\big[\mathfrak M(Y_w^{4r})(q)\big]^{1/(2r)} .
\end{split}
\end{equation*}
The last inequality uses $q\in[s,t]$. Since $(r-1)\gamma_r=3/4$, the power $h^{3/4}$ cancels $h^{-3/4}$ in \eqref{tailcrit}. Also $(r-1)/(2r)=1/4+(r-2)/(4r)$ and $\mathfrak M(Y_w^{4r})\le\Lambda_w^{4r}$. Averaging in $q$ over an interval of length $h/4$ yields
\[
 |\mathcal P_I(w,w)(t)|_r^r
 \le C_b\Lambda_w^{r-2}\int_u^t\frac1h
  \int_{s+h/4}^{s+h/2}|\mathcal G_w(q,s)|_r
          \big[\mathfrak M(Y_w^{4r})(q)\big]^{1/4}\dd q\dd s .
\]
Multiply by a nonnegative $\psi\in L^{8/7}(I)$, extended by zero, and integrate in $t$. Tonelli's theorem applies to the nonnegative majorant. For fixed $s<q$ the condition $h/4\le q-s\le h/2$ is equivalent to $2(q-s)\le h\le4(q-s)$. Thus the integral in $h=t-s$ is bounded by
\[
 \int_{2(q-s)}^{4(q-s)}\frac{\psi(s+h)}h\dd h
 \le\frac1{2(q-s)}\int_s^{s+4(q-s)}\psi(t)\dd t
 \le 2\mathfrak M\psi(q).
\]
By Tonelli's theorem the remaining integral in $s$ of $|\mathcal G_w(q,s)|_r$ from $u$ to $q$ is at most $\mathfrak n_I(w)$. Thus
\begin{equation*}
\begin{split}
 \int_I|\mathcal P_I(w,w)(t)|_r^r\psi(t)\dd t
 &\le C_b\Lambda_w^{r-2}\mathfrak n_I(w)
 \int_I\big[\mathfrak M(Y_w^{4r})\big]^{1/4}\mathfrak M\psi\dd q\\
 &\le C_b\Lambda_w^{r-2}\mathfrak n_I(w)[w]_I^r
                    \|\psi\|_{L^{8/7}(I)} .
\end{split}
\end{equation*}
Indeed, by the maximal inequality \cite{Stein} in $L^2$ and $L^{8/7}$,
\begin{equation*}
\begin{split}
 \big\|[\mathfrak M(Y_w^{4r})]^{1/4}\big\|_{L^8(I)}
 &\le C\|Y_w^{4r}\|_{L^2(I)}^{1/4}=C[w]_I^r,\\
 \|\mathfrak M\psi\|_{L^{8/7}(I)}
 &\le C\|\psi\|_{L^{8/7}(I)} .
\end{split}
\end{equation*}
Now $\||\mathcal P_I(w,w)(\cdot)|_r^r\|_{L^8(I)}=[\mathcal P_I(w,w)]_I^r$. Duality proves \eqref{powercrit}.

\emph{Comparison with the solution restarted at $u$.}
For $0\le u<b$ denote by $z^{[u]}$ the solution constructed in Lemma~\ref{loc} from the initial function $z(u)$ at time $u$. In its IE the coefficient is $\e^{s/2}$ at the original time $s$, while the weight in \eqref{class} is $(s-u)^{3/8}$. We still have to prove that $z^{[u]}$ agrees with $z$ to the right of $u$.

We can take a common length $0<\delta_0\le1$, stopping at $b$. The $L^r$ norms of the $z^{[u]}$ are uniformly bounded on these intervals and, for $0<\delta\le\delta_0$,
\begin{equation}\label{uniformcrit}
 m(\delta)=\sup_{\substack{0\le u<b,\ 0<h\le\delta\\ u+h\le b}}
        h^{3/8}|z^{[u]}(u+h)|_{2r}\longrightarrow0
        \quad\hbox{as }\delta\downarrow0 .
\end{equation}
Indeed, let $m_0(\delta)$ be the same supremum with $S_d(h)z(u)$ in place of $z^{[u]}(u+h)$. For each $\epsilon>0$ choose a finite $\epsilon$-net $f_1,\ldots,f_N$ of the compact set $z([0,b])$ in $L^r$. By \eqref{young},
\[
 m_0(\delta)\le C_b\epsilon+\max_{1\le j\le N}M_\delta(S_d(\cdot)f_j).
\]
Let $\delta\downarrow0$ and then $\epsilon\downarrow0$. This proves $m_0(\delta)\to0$.

In \eqref{bil} use elapsed time from $u$ and bound $\e^{s/2}$ by $\e^{b/2}$. Denote the resulting constant by $C_b$. Fix $\epsilon_0>0$ with $4C_b\epsilon_0\le1/2$ and then choose $\delta_0$ with $m_0(\delta_0)\le\epsilon_0$. The balls of radius $\epsilon_0$ about the respective linear solutions give the common length, the uniform $L^r$ bound and $m(\delta_0)\le2\epsilon_0$. Hence
\[
 m(\delta)\le m_0(\delta)+C_b m(\delta)^2
 \le m_0(\delta)+\tfrac12m(\delta),
\]
which proves \eqref{uniformcrit}.

Let $v-u\le\delta\le\delta_0$. For $g\in\C(I;L^r)$ and $u<s<t\le v$, $z^{[u]}(s)g(s)\in L^{2r/3}$ since $1/(2r)+1/r=3/(2r)$. The power in \eqref{young} from $L^{2r/3}$ to $L^r$ is $1/4+3/8=5/8$. Hence
\[
 |\mathcal G_{z^{[u]},g}(t,s)|_r
 \le C_b m(\delta)(t-s)^{-5/8}(s-u)^{-3/8}|g(s)|_r .
\]
The time integral on the right, apart from $C_b m(\delta)$, defines a bounded operator on both $L^\infty(I)$ and $L^{8r}(I)$ applied to $|g(\cdot)|_r$. In fact, putting $s=u+y(t-u)$ and using Minkowski's inequality gives the bound
\[
 \int_0^1(1-y)^{-5/8}y^{-3/8-1/j}\dd y<\infty,\qquad j=\infty,8r .
\]
Indeed $\|g(u+y(\cdot-u))\|_{L^j(I;L^r)}\le y^{-1/j}\|g\|_{L^j(I;L^r)}$, with $1/\infty=0$. The integral is $\operatorname{Beta}(5/8-1/j,3/8)$.

Put $w=z-z^{[u]}$ on $I$. Apply the restart identity of Lemma~\ref{loc} to $z$ at $u$. This uses only the Bochner integral at $u$ for the earlier part, which is empty for $u=0$. The difference of the two IEs gives
\[
 w=-\mathcal P_I(z^{[u]},w)-\tfrac12\mathcal P_I(w,w).
\]
All the integrals exist at each terminal time. Indeed the mixed estimate applies to $g=w$ and $g=z^{[u]}$. Since $w^2=z^2-2z^{[u]}w-(z^{[u]})^2$, it gives
\[
 \mathfrak n_I(w)\le\mathfrak n_I(z)+C_{z,b}m(\delta).
\]
Here the constant is uniform in $u$ by the uniform $L^r$ bounds on both paths. Only when $\mathfrak n_I(z)<\infty$ do we apply \eqref{powercrit} to $w$. Taking its $r$-th root, using the uniform bound on $\Lambda_w$ and estimating the mixed term in $L^{8r}(I;L^r)$, we obtain a constant $C_*\ge1$, independent of $I$ and $\delta$, such that
\begin{equation}\label{comparecrit}
 [w]_I\le C_*\left\{m(\delta)+
      \big(\mathfrak n_I(z)+C_*m(\delta)\big)^{1/r}\right\}[w]_I .
\end{equation}
Fix $\epsilon_{\rm c}>0$ with $2\epsilon_{\rm c}\le(4C_*)^{-r}$ and $0<\delta_{\rm c}\le\delta_0$ with $C_*m(\delta_{\rm c})\le\min(1/4,\epsilon_{\rm c})$. Whenever $v-u\le\delta_{\rm c}$ and $\mathfrak n_I(z)\le\epsilon_{\rm c}$, take $\delta=v-u$ in \eqref{comparecrit}. Since $m(\delta)\le m(\delta_{\rm c})$, the coefficient of $[w]_I$ on the right is at most $1/2$. We have $[w]_I=0$ and hence $z=z^{[u]}$ throughout $I$ by $L^r$ continuity.

\emph{Passage from each terminal time to an interval.}
We have not assumed that the integrals defining $\mathfrak n_I(z)$ tend to zero uniformly in the terminal time. Put
\[
 \Upsilon_\delta(t)=\int_{\max(0,t-\delta)}^t|\mathcal G_z(t,s)|_r\dd s,\qquad 0\le t\le b.
\]
The hypothesis of the proposition gives
\[
 \lim_{\delta\downarrow0}\Upsilon_\delta(t)=0\qquad\hbox{for each }t\in[0,b].
\]
For fixed $\delta>0$, $\Upsilon_\delta$ is lower semicontinuous on $[0,b]$. Indeed extend the integrand by zero outside $t-\delta<s<t$. If $t_n\to t$ and $t-\delta<s<t$, then $t_n-\delta<s<t_n$ eventually and $\mathcal G_z(t_n,s)\to\mathcal G_z(t,s)$ in $L^r$. At the other points the extended integrand at $t$ is zero. Fatou's lemma proves the assertion, also at $t=0,b$.

Let $\mathfrak E$ be the set of $u\in[0,b)$ for which $z$ and $z^{[u]}$ agree on no interval $[u,u+h]$ of positive length. We first observe that
\[
 [u,t)\cap\mathfrak E=\varnothing,\quad 0<t-u\le\delta_0
 \quad\Longrightarrow\quad z=z^{[u]}\quad\hbox{on }[u,t].
\]
In fact, put
\[
 a_*=\sup\{a\in[u,t]: z(s)=z^{[u]}(s)\ \hbox{for every }s\in[u,a]\}.
\]
Since $u\notin\mathfrak E$, $a_*>u$, and by continuity we have agreement through $a_*$. If $a_*<t$, then $a_*\notin\mathfrak E$, so $z$ agrees to the right of $a_*$ with $z^{[a_*]}$ on some interval of positive length. Now $z^{[u]}$ is continuous into $L^{2r}$ near $a_*$ since $a_*>u$. In particular
\[
 \lim_{h\downarrow0}h^{3/8}|z^{[u]}(a_*+h)|_{2r}=0 .
\]
By the restart identity, $z^{[u]}$ from $a_*$ and $z^{[a_*]}$ solve the same IE in the class \eqref{class} with time measured from $a_*$. Lemma~\ref{loc} gives their agreement, contradicting the definition of $a_*$. We have used uniqueness only for the two solutions already in that class.

Suppose now that $\mathfrak E\ne\varnothing$. Put $\mathfrak K=\overline{\mathfrak E}$ in $[0,b]$. For every $\epsilon>0$ the relatively closed sets
\[
 \mathfrak K_n=\mathfrak K\cap\{t:\Upsilon_{1/n}(t)\le\epsilon\},
 \qquad n=1,2,\ldots,
\]
cover the compact set $\mathfrak K$. By the Baire category theorem there are an $n$ and an open set $O$ in $[0,b]$ with
$\varnothing\ne O\cap\mathfrak K\subset\mathfrak K_n$.
Since $\mathfrak E$ is dense in $\mathfrak K$, take $u\in O\cap\mathfrak E$. In particular $u<b$, even if $b\in\mathfrak K$. Choose $0<\delta\le\min(\delta_{\rm c},1/n)$ with $[u,u+\delta]\subset O$. At this point we have the bound $\Upsilon_{1/n}\le\epsilon$ only on $\mathfrak K\cap[u,u+\delta]$.

For $u<t\le u+\delta$, let $c=\max(\mathfrak K\cap[u,t])$. The maximum exists since the intersection is compact and contains $u$. For $u<s<c$ the semigroup identity gives
\[
 \mathcal G_z(t,s)=S_d(t-c)\mathcal G_z(c,s).
\]
As $c-u\le1/n$, it follows that
\[
 \int_u^c|\mathcal G_z(t,s)|_r\dd s
 \le C_b\Upsilon_{1/n}(c)\le C_b\epsilon .
\]
This includes $c=t$ with $S_d(0)$ the identity, and the integral is zero for $c=u$.

If $c<t$, take $c<u'<t$. Then $[u',t)\cap\mathfrak E=\varnothing$, so the observation above gives $z=z^{[u']}$ on $[u',t]$. By \eqref{young} and \eqref{uniformcrit},
\begin{equation*}
\begin{split}
 \int_{u'}^t|\mathcal G_z(t,s)|_r\dd s
 &\le C_b m(\delta)^2\int_{u'}^t(t-s)^{-1/4}(s-u')^{-3/4}\dd s\\
 &=C_b m(\delta)^2\operatorname{Beta}(1/4,3/4).
\end{split}
\end{equation*}
As $u'\downarrow c$ the functions $\mathbf 1_{\{u'<s<t\}}|\mathcal G_z(t,s)|_r$ increase to $\mathbf 1_{\{c<s<t\}}|\mathcal G_z(t,s)|_r$. The integrand uses the same $z$ for every $u'$. Monotone convergence gives the estimate from $c$ to $t$, including when $u$ is isolated on the right in $\mathfrak K$. Taking the supremum only now, we obtain
\[
 \mathfrak n_{[u,u+\delta]}(z)\le C_b\big(\epsilon+m(\delta)^2\big).
\]
The constant depends only on $b,d,r$. Thus we may start the Baire argument with $C_b\epsilon\le\epsilon_{\rm c}/2$ and, after finding $n,O,u$, decrease $\delta$ further until $C_b m(\delta)^2\le\epsilon_{\rm c}/2$. By \eqref{comparecrit} we have $z=z^{[u]}$ on $[u,u+\delta]$, contradicting $u\in\mathfrak E$.

It follows that $\mathfrak E=\varnothing$. The observation above gives agreement on every $[u,\min(u+\delta_0,b)]$, including the one from zero. The latter gives the trace in \eqref{class}. For $0<t\le b$ take $u=t-\min(t/2,\delta_0/2)$. Agreement with $z^{[u]}$ gives continuity into $L^{2r}$ at $t$, from the left at $b$. Thus $z\in\X_b^r$.

Finally fix $0<\delta\le\delta_0$, $0<t\le b$ and take $u=\max(0,t-\delta)$. Using $z=z^{[u]}$ on $[u,t]$ and estimating each derivative by \eqref{young} gives
\[
 \sum_{j=1}^d\int_u^t\e^{s/2}
 \big|\pa_{x_j}S_d(t-s)[z(s)^2]\big|_r\dd s
 \le C_b m(\delta)^2\operatorname{Beta}(1/4,3/4).
\]
By \eqref{uniformcrit} this tends to zero uniformly in $t$. Lemma~\ref{loc} gives uniqueness.

\end{proof}

\begin{remark}\label{critpath}
It is important here that we have the IE. Even the existence of its Bochner integral at each time does not follow from continuity into $L^r$ alone. To see this take $d=3r$, $0\ne\varphi\in\C_c^\infty(\Rd;\R)$ and put
\[
 g(1-h,x)=\frac{h^{-3/4}}{\sqrt{\log(\e/h)}}\,\varphi(x/h^{1/4}),
 \qquad 0<h\le1,\qquad g(1,\cdot)=0 .
\]
Then $g\in\C([0,1];L^r)$ since $|g(1-h)|_r=|\varphi|_r/\sqrt{\log(\e/h)}$. Let $\mathsf S_{d,h}$ have multiplier $\exp[-(|\xi|^2-2\sqrt h)^2/8]$. Scaling gives
\[
 |D S_d(h)[g(1-h)^2]|_r
 =\frac{|D \mathsf S_{d,h}(\varphi^2)|_r}{h\log(\e/h)} .
\]
The numerator tends to $|D \mathsf S_{d,0}(\varphi^2)|_r>0$ by convergence in the Schwartz space. Indeed $\widehat{\varphi^2}(0)>0$ and every neighborhood of zero contains frequencies off the hyperplane $\mathbf e_d\cdot\xi=0$. Thus the time integral of the norm diverges at $t=1$.
\end{remark}

\begin{remark}\label{nonuniform}
There is a further distinction in Proposition~\ref{automatic}. For every $d=3r$, $r\ge2$, we give a $g\in\C([0,1];L^r)$ for which the Burgers integral exists in the Bochner sense at \emph{every} time and is continuous into $L^r$, while the integrals of the norms are unbounded in the terminal time.

Take $\varphi$ as in Remark~\ref{critpath}. For $n\ge2$ put
\[
 t_n=1-2^{-n},\qquad \ell_n=2^{-2n-3},\qquad a_n=\ell_n\e^{-n^3},
 \qquad b_n=t_n-\ell_n .
\]
Let $0\le\chi_n\le1$ be smooth with compact support in $(a_n,\ell_n)$ and equal to one on $[2a_n,\ell_n/2]$. On the disjoint intervals $(b_n,t_n)$ set
\[
 g(t_n-h,x)=\frac{\chi_n(h)}n\,h^{-3/4}\varphi(x/h^{1/4}),
 \qquad 0<h<\ell_n ,
\]
and set $g=0$ elsewhere. The norm on the $n$-th interval is at most $|\varphi|_r/n$, giving continuity at one. For $t<1$ only finitely many intervals contribute and $g$ is bounded into $L^{2r}$ on $[0,t]$. At $t=1$ use \eqref{young} from $L^{r/2}$ to $L^r$ to get
\[
 \int_0^1|\mathcal G_g(1,s)|_r\dd s
 \le C\sum_{n\ge2} n^{-2}2^n\ell_n<\infty .
\]
On the other hand, the scaling in Remark~\ref{critpath} gives for all sufficiently large $n$
\[
 \int_{b_n}^{t_n}|\mathcal G_g(t_n,s)|_r\dd s
 \ge\frac{c}{n^2}\int_{2a_n}^{\ell_n/2}\frac{\dd h}{h}
 =\frac{c}{n^2}(n^3-\log4)\longrightarrow\infty .
\]

We verify continuity of the Burgers integral. Denote the contribution of $(b_n,t_n)$ to $\mathcal P_{[0,1]}(g,g)(t)$ by $J_n(t)$. Each $J_n$ is continuous into $L^r$ by the $L^r$ to $L^r$ derivative bound for this single interval. When $b_n<t\le t_n$ and $s=t_n-h<t$, we have $0<t-s\le h$. In the scaled variables the multiplier acting on $\widehat{\varphi^2}$ before differentiation is
\[
 \exp\left[-\frac{t-s}{8h}(|\xi|^2-2\sqrt h)^2\right].
\]
The product with $\widehat{\varphi^2}$ is uniformly Schwartz since each derivative of the multiplier has a uniform polynomial bound. Scaling back gives, for any integer $J>3$,
\[
 |J_n(t,x)|\le\frac{C_J}{n^2}\int_{a_n}^{\ell_n}
            h^{-7/4}(1+|x|h^{-1/4})^{-J}\dd h .
\]
For $|x|\le a_n^{1/4}$ the integral is at most $C a_n^{-3/4}$. For $a_n^{1/4}<|x|\le\ell_n^{1/4}$ split at $h=|x|^4$ to get $C_J|x|^{-3}$. For $|x|>\ell_n^{1/4}$ use $C_J\ell_n^{(J-3)/4}|x|^{-J}$. Since $d=3r$, the middle region gives a logarithm on integrating the $r$-th power, and the other two give bounded integrals. For $t\ge t_n$ we have $J_n(t)=S_d(t-t_n)J_n(t_n)$. Thus
\[
 \sup_{0\le t\le1}|J_n(t)|_r
 \le C n^{-2}\big(1+\log(\ell_n/a_n)\big)^{1/r}
 \longrightarrow0 .
\]
For $t\ge b_{n+1}$ we have $t-t_n\ge2^{-n-2}$, giving the summable bound $C n^{-2}2^n\ell_n$ as at $t=1$. At each $t$ at most one nonzero term has $b_n\le t<b_{n+1}$. Consequently, for all $M\ge N\ge2$,
\[
 \sup_{0\le t\le1}\left|\sum_{n=N}^M J_n(t)\right|_r
 \le C\sum_{n\ge N}n^{-2}2^n\ell_n+
       \sup_{n\ge N}\sup_{0\le t\le1}|J_n(t)|_r\longrightarrow0
\]
as $N\to\infty$. Thus the sum is continuous, although $\mathfrak n_{[u,1]}(g)=\infty$ for every $0\le u<1$. This path cannot solve the IE by Proposition~\ref{automatic}.
\end{remark}

\section{A transverse weight for the biharmonic operator}\label{weights}
In Sections~\ref{weights}--\ref{nondecay} we take $1\le d\le15$. Rotate the original coordinates so that $\sigma$ is signed distance along $(1,\ldots,1)/\sqrt d$. Denote the remaining coordinates by $\eta'\in\R^{d-1}$, omitting $\eta'$ when $d=1$. When $d<15$, extend functions constantly in $\eta''\in\R^{15-d}$ and put $\eta=(\eta',\eta'')$. For $d=15$ put $\eta=\eta'$. We use
\[
 X=(\sigma,\eta)\in\R\times\R^{14},\qquad
 \Delta=\Delta_{15}=\pa_\sigma^2+\Delta_\eta,\qquad D=\sqrt d\,\pa_\sigma .
\]
The factor is $\sqrt d$ even after extension. For $d<15$ and a function $g$ on the original space write $\widetilde g(\sigma,\eta',\eta'')=g(\sigma,\eta')$ in these coordinates. For $d=15$ let $\widetilde g=g$ in the rotated coordinates. When the variables are $X$ we suppress the tilde. Norms on the original space are always taken before extension. The Laplacian of the extension is the extension of $\Delta_d$ applied to the function. By rotation invariance and the Fourier multiplier,
\[
 \int_{\R^{15-d}} K_t^{(15)}(\sigma,\eta',\eta'')\dd\eta''
 =K_t^{(d)}(\sigma,\eta') .
\]
For $d=15$ this means the identity with no integration. Differentiation in $\sigma$ gives the corresponding identity for $D K_t^{(15)}$. We give the Fourier constants in Lemma~\ref{cont}.

Let us justify the use of this identity in \eqref{ie}. For $t>0$ fixed, $t/2\le h\le t$, and $j=0,1$, \eqref{kernel} gives, for every integer $J\ge0$,
\[
 \int_{\R^{15-d}}\big|\pa_\sigma^j K_h^{(15)}(x,y'')\big|\dd y''
 \le C_{t,J}(1+|x|)^{-J},\qquad x=(\sigma,\eta').
\]
Indeed, in \eqref{kernel} take the decay exponent larger than $J+15-d$. This justifies the marginalization of the linear term by H\"older's inequality for $f\in L^r$. For our finite-$r$ solution on $[0,t]$, Lemma~\ref{loc} and Proposition~\ref{automatic} give $z\in\X_t^r$. On $0<s<t/2$, use the last estimate with $h=t-s$, $j=1$ and $J>15$, together with
\[
 |z(s)^2|_r\le s^{-2\theta}M_t(z)^2,\qquad 2\theta\le3/4 .
\]
For $t/2\le s<t$ use boundedness of $z$ and $|D K_{t-s}^{(15)}|_1\le C_t(t-s)^{-1/4}$. For bounded solutions and after each positive-time restart the $L^1$ kernel bounds suffice throughout. Thus Fubini's theorem gives the IE for the constant extension. We use no unweighted $L^r(\R^{15})$ bound on that extension.

Suppose now that $\int_{B_R^{15}(X)}|z(Y)|^2\dd Y\le C R^a$ for all centers $X\in\R^{15}$ and $0<R\le1$ at a given time. The average of $|z|$ is at most $C R^{-(15-a)/2}$. At elapsed time $h=R^4$ the spatial derivative of our L-KS kernel contributes another $R^{-1}$. The resulting upper bound has time power $-(17-a)/8$, integrable at zero precisely when $a>9$. We give the full convolution estimate in Lemma~\ref{cont}. This leads us to a transverse weight bounded below on the ball by a positive multiple of $R^{-a}$ at scale $R^4$. The power $4/3$ in its exponential makes the calculation below polynomial in $\chi$.

Fix $\eta_0\in\R^{14}$ and $\tau>0$. Write
\begin{equation}\label{weight}
\begin{split}
 &a=\frac{901}{100},\qquad \rho=|\eta-\eta_0|,\qquad
 \varrho=\rho\,\tau^{-1/4},\qquad \chi=(\varrho^4/14)^{1/3},\\
 &W_\tau(\eta)=\tau^{-a/4}\varrho^{-2}\exp(-3\chi/2),\qquad
 m_\tau(\eta)=\frac{1+\chi}{\rho}.
\end{split}
\end{equation}
Both functions are defined off the null set $\rho=0$. We suppress the center. Along $\tau=t_\sharp-t$ for fixed $t_\sharp>t$, put $\dot W_\tau=-\pa_\tau W_\tau$. Since $\pa_\tau\chi=-\chi/(3\tau)$,
\begin{equation}\label{wdot}
 4\dot W_\tau=\frac{a-2-2\chi}{\tau}W_\tau .
\end{equation}
For fixed center and scale, write $W=W_\tau$ and $\dot W=\dot W_\tau$. Define
\begin{equation}\label{eqdef}
 \E(V)=\int W V^2\dd X,\qquad
 \Q(V)=\int W V\Delta^2 V\dd X-4\int\dot W V^2\dd X .
\end{equation}
Here and below an unmarked spatial integral in the extended variables is over $\R^{15}$. The factor four and the sign of $\dot W$ in \eqref{eqdef} are important. In fact, the contribution of $V_t=-\Delta^2 V/8$ and of the moving scale to the derivative of $\E(V)$ is
\[
 \int\dot W V^2\dd X-\tfrac14\int W V\Delta^2 V\dd X=-\tfrac14\Q(V).
\]

\begin{lem}[Weighted biharmonic estimate]\label{coercive}
For real $V\in\C_c^\infty(\R^{15})$, uniformly in $\eta_0$ and $\tau>0$,
\begin{equation}\label{coerc}
 \int W\big(|\Delta V|^2+m_\tau^4 V^2\big)\dd X\le466\,\Q(V).
\end{equation}
More precisely,
\[
 \int W|\Delta V|^2\dd X\le441\,\Q(V),\qquad
 \int Wm_\tau^4 V^2\dd X\le25\,\Q(V).
\]
Moreover,
\begin{equation}\label{grad}
 \int W|\nabla V|^2\dd X\le31\,\E(V)^{1/2}\Q(V)^{1/2}.
\end{equation}
\end{lem}
\begin{proof}
\emph{The variables perpendicular to $D$.}
Put $X_\tau=(\tau^{-1/4}\sigma,\tau^{-1/4}(\eta-\eta_0))$ and write $V(X)=V^{[\tau]}(X_\tau)$. The measure contributes $\tau^{15/4}$, the weight $\tau^{-a/4}$, and $m_\tau$ and each spatial derivative contribute $\tau^{-1/4}$. By \eqref{wdot}, $\dot W_\tau$ contributes $\tau^{-a/4-1}$. Thus both sides of \eqref{coerc} acquire the factor $\tau^{(15-a-4)/4}$, and those of \eqref{grad} acquire $\tau^{(15-a-2)/4}$. We may take $\eta_0=0$ and $\tau=1$, writing $(\sigma,\eta)$ for the scaled coordinates.

First let $V$ vanish near the axis $\rho=0$. Take the unitary Fourier transform in $\sigma$ and expand in orthonormal spherical harmonics on $\mathbb S^{13}$. For one Fourier variable $\kappa$ and one spherical harmonic with eigenvalue $\lambda\ge0$ of $-\Delta_{\mathbb S^{13}}$, denote the radial coefficient by $u=u(\varrho)$. It may be complex. Suppress the multiplicity index and write
\[
 \ell_{\varrho}=\log\varrho,\quad h_*=\ell_{\varrho}+3\chi/4,\quad q_*=h_*'=1+\chi,\quad
 Z=\kappa^2\varrho^2,\quad L=\lambda+Z,\quad \zeta=\varrho^5\e^{-h_*}u .
\]
Primes in this proof denote derivatives in $\ell_{\varrho}$. Thus $\chi'=4\chi/3$, $L'=2Z$ and $L''=4Z$. In this mode the Laplacian is
$\mathcal D_{\lambda,\kappa}=\varrho^{-2}(\pa_{\ell_{\varrho}}^2+12\pa_{\ell_{\varrho}}-L)$.
Since $W=\e^{-2h_*}$, conjugation gives
\begin{equation*}
\begin{split}
 \mathcal D_{\lambda,\kappa}u&=\varrho^{-7}\e^{h_*}(F_0+F_1),\\
 \mathcal D_{\lambda,\kappa}(Wu)&=\varrho^{-7}\e^{-h_*}(F_0-F_1),\\
 F_0&=\zeta''+2\zeta'+(q_*^2-35-L)\zeta,\\
 F_1&=2q_*\zeta'+(2q_*+q_*')\zeta .
\end{split}
\end{equation*}
Indeed the two shifts of $\pa_{\ell_{\varrho}}$ are $-5+q_*$ and $-5-q_*$, and $5(12-5)=35$. Integrating twice by parts gives
\[
 \int W V\Delta^2 V\dd X=\int\Delta(WV)\Delta V\dd X .
\]
The radial volume element is $\varrho^{13}\dd\varrho=\varrho^{14}\dd\ell_{\varrho}$. Thus the powers of $\varrho$ cancel in the product. Using
\[
 \re\big[(F_0-F_1)\overline{(F_0+F_1)}\big]=|F_0|^2-|F_1|^2
\]
and $\varrho^4=14\chi^3$, we see that this mode contributes to $\Q(V)$ the quantity
\[
 \mathfrak q_{\lambda,\kappa}
 =\int_\R\big\{|F_0|^2-|F_1|^2+14\chi^3(2q_*-a)|\zeta|^2\big\}\dd\ell_{\varrho} .
\]
Here we used \eqref{wdot} at $\tau=1$ and $\varrho^{14}W|u|^2=\varrho^4|\zeta|^2$.

\emph{The square completion.}
For smooth real coefficients $\mathsf b_1,\mathsf b_0$ and $\zeta\in\C_c^\infty(\R;\mathbb C)$, integration by parts gives
\begin{equation*}
\begin{split}
 \int|\zeta''+\mathsf b_1\zeta'+\mathsf b_0\zeta|^2
  ={}&\int |\zeta''|^2+\int (\mathsf b_1^2-\mathsf b_1'-2\mathsf b_0)|\zeta'|^2\\
    &+\int (\mathsf b_0^2+\mathsf b_0''-(\mathsf b_1\mathsf b_0)')|\zeta|^2 .
\end{split}
\end{equation*}
Here and throughout the mode calculation we integrate with respect to $d\ell_{\varrho}$. In particular the mixed term involving $\zeta''$ and $\mathsf b_0\zeta$ gives
\[
 2\re\int \mathsf b_0\overline\zeta\zeta''=-2\int \mathsf b_0|\zeta'|^2+\int \mathsf b_0''|\zeta|^2 .
\]
For $|F_1|^2$ the coefficients of $|\zeta'|^2$ and $|\zeta|^2$ after integration are $4q_*^2$ and $(2q_*+q_*')^2-[2q_*(2q_*+q_*')]'$, respectively. Applying the preceding identity to $F_0$ and subtracting gives
\begin{equation}\label{form1}
 \mathfrak q_{\lambda,\kappa}=\int_\R\big\{|\zeta''|^2+(74+2L-6q_*^2)|\zeta'|^2+\mathcal J|\zeta|^2\big\}\dd\ell_{\varrho} ,
\end{equation}
where
\[
 \mathcal J=(35+L-q_*^2)^2+3(q_*')^2+4q_* q_*''-4q_*^2+14\chi^3(2q_*-a).
\]
In fact $-L''+2L'=0$ since $L=\lambda+Z$ and $Z'=2Z$. The coefficient of $|\zeta'|^2$ can be negative. We choose $B$ and then determine $H$ by matching the derivative coefficient in the integrated square,
\begin{equation}\label{completion}
\begin{split}
 B&=2\chi-3,\qquad H=3q_*^2-37+(B^2-B')/2
                 =5\chi^2-\tfrac43\chi-\tfrac{59}2,\\
 F&=\zeta''+B\zeta'+(H-L)\zeta .
\end{split}
\end{equation}
Indeed $B^2-B'-2(H-L)=74+2L-6q_*^2$. The potential from this square is $(H-L)^2+(H-L)''-[B(H-L)]'$. Subtracting it from $\mathcal J$ leaves $P+A_1 L+L''-BL'$ with $P=\mathcal J|_{L=0}-H^2-H''+(BH)'$ and $A_1=2(35-q_*^2+H)-B'$. Since $L''-BL'=(4-2B)Z$, we obtain
\begin{equation}\label{positive}
 \mathfrak q_{\lambda,\kappa}=\int_\R\big\{|F|^2+[P(\chi)+A_1(\chi)\lambda+A_2(\chi)Z]|\zeta|^2\big\}\dd\ell_{\varrho} ,
\end{equation}
where $A_2=A_1+4-2B$. In particular the axial frequency has a different coefficient from the spherical eigenvalue. Direct expansion gives
\begin{equation}\label{polys}
\begin{split}
 A_1(\chi)&=8\chi^2-\tfrac{28}{3}\chi+9,\qquad
 A_2(\chi)=8\chi^2-\tfrac{40}{3}\chi+19,\\
 P(\chi)&=4\chi^4-\tfrac{6121}{150}\chi^3+155\chi^2-\tfrac{7736}{27}\chi+\tfrac{1127}{4}.
\end{split}
\end{equation}
The discriminants of $A_1$ and $A_2$ are $-1808/9$ and $-3872/9$. For a quantitative bound on the quartic put $\chi_0=\chi-4$. We have
\begin{equation}\label{polycheck}
\begin{split}
 P(\chi)-\tfrac1{25}(1+\chi)^4
   ={}&\chi_0^2\left(\tfrac{99}{25}\chi_0^2+\tfrac{3359}{150}\chi_0+32\right)\\
      &+\tfrac{283}{25}\chi_0^2-\tfrac{836}{675}\chi_0+\tfrac{8233}{2700}.
\end{split}
\end{equation}
The two discriminants on the right are $-121919/22500$ and $-62209457/455625$. Hence $P(\chi)\ge(1+\chi)^4/25$ uniformly, including the mode $\lambda=\kappa=0$.

\emph{Control of the Laplacian.}
By \eqref{positive}--\eqref{polycheck},
\[
 \int_\R\big\{|F|^2+\tfrac1{25}q_*^4|\zeta|^2\big\}\dd\ell_{\varrho}
 \le\mathfrak q_{\lambda,\kappa}.
\]
We still have to control $F_0+F_1$. By \eqref{completion},
\begin{equation*}
\begin{split}
 F_0+F_1&=F+G_\Delta,\qquad G_\Delta=7\zeta'+P_\Delta\zeta,\\
 P_\Delta&=-4\chi^2+\tfrac{20}3\chi-\tfrac52 .
\end{split}
\end{equation*}
We keep the mixed term in $|G_\Delta|^2$. Indeed, testing $F$ against $\overline\zeta$ and using $2\re(\overline\zeta\zeta')=(|\zeta|^2)'$ gives
\begin{equation*}
\begin{split}
 \int|\zeta'|^2
   &=-\re\int\overline\zeta F+\int(H-B'/2-L)|\zeta|^2,\\
 \int|G_\Delta|^2
   &=49\int|\zeta'|^2+\int(P_\Delta^2-7P_\Delta')|\zeta|^2\\
   &=-49\re\int\overline\zeta F+\int(\mathcal J_\Delta-49L)|\zeta|^2,
\end{split}
\end{equation*}
where $\mathcal J_\Delta=P_\Delta^2-7P_\Delta'+49(H-B'/2)$. Recall that the primes denote differentiation in $\ell_{\varrho}$. Thus $P_\Delta'=(4\chi/3)(-8\chi+20/3)$ and
\[
 16q_*^4-\mathcal J_\Delta
 =\frac{5821}4+\frac{\chi}{9}(1056\chi^2-2593\chi+2612).
\]
The quadratic has discriminant $-4309439$. Since $\chi,L\ge0$, we have $\mathcal J_\Delta-49L+2\le16q_*^4$. Using $49|\zeta F|\le400|F|^2+2|\zeta|^2$ we get
\[
 \int|G_\Delta|^2\le400\int|F|^2+16\int q_*^4|\zeta|^2
 \le400\mathfrak q_{\lambda,\kappa}.
\]
The triangle inequality now gives
\[
 \|F_0+F_1\|_{L^2(\R,d\ell_{\varrho})}\le21\mathfrak q_{\lambda,\kappa}^{1/2}.
\]
The square of this norm is the mode contribution to $\int W|\Delta V|^2\dd X$. The contribution to $\int Wm_1^4 V^2\dd X$ is $\int q_*^4|\zeta|^2\dd\ell_{\varrho}$ since $m_1=q_*/\varrho$.

Sum first over finitely many harmonics and integrate over a bounded interval of axial frequencies. As these increase to all harmonics and the whole line, the pairings of $\Delta(WV)$ with $\Delta V$ converge by Plancherel and Cauchy--Schwarz. The same applies to the pairing of $\dot W V$ with $V$. All these functions are square integrable since $V$ has compact support away from the axis. The contributions in \eqref{positive} are nonnegative. Summing and scaling back gives the two separate estimates
\[
 \int W|\Delta V|^2\dd X\le441\,\Q(V),\qquad
 \int Wm_\tau^4 V^2\dd X\le25\,\Q(V).
\]
This proves \eqref{coerc} off the axis.

\emph{Control of the gradient.}
Only an upper bound on $\Delta W$ is needed. At every scale, $\rho\pa_\rho\log W=-2(1+\chi)$, whence
\[
 \frac{\Delta W}{W}
 =\rho^{-2}\big\{4(1+\chi)^2-24(1+\chi)-8\chi/3\big\}
 \le4m_\tau^2 .
\]
Consequently
\begin{equation*}
\begin{split}
 \int W|\nabla V|^2\dd X
 &=-\int WV\Delta V\dd X+\tfrac12\int(\Delta W)V^2\dd X\\
 &\le\E(V)^{1/2}\left\{\left(\int W|\Delta V|^2\dd X\right)^{1/2}
             +2\left(\int Wm_\tau^4 V^2\dd X\right)^{1/2}\right\}\\
 &\le (21+2\cdot5)\E(V)^{1/2}\Q(V)^{1/2}.
\end{split}
\end{equation*}

\emph{Removal of the axis cutoff.}
For general $V\in\C_c^\infty(\R^{15})$ take $V_\epsilon(X)=\vartheta_0(\rho/\epsilon)V(X)$, where $\vartheta_0$ is smooth, zero on $[0,1]$ and one on $[2,\infty)$. At fixed $\tau>0$,
\[
 W+|\dot W|=O_\tau(\rho^{-2}),\qquad
 Wm_\tau^4=O_\tau(\rho^{-6})\qquad(\rho\downarrow0).
\]
On $\epsilon\le\rho\le2\epsilon$ a derivative of order $j$ of the cutoff costs at most $C_j\epsilon^{-j}$. The transverse volume is $O(\epsilon^{14})$, and the $\sigma$ support stays in a fixed compact interval. Thus the integrals over this annulus of $W|V_\epsilon\Delta^2 V_\epsilon|$, $W|\Delta V_\epsilon|^2$ and $Wm_\tau^4 V_\epsilon^2$ are $O_{\tau,V}(\epsilon^{14-2-4})$. Those of $W|\nabla V_\epsilon|^2$ and $(W+|\dot W|)V_\epsilon^2$ are $O_{\tau,V}(\epsilon^{10})$ and $O_{\tau,V}(\epsilon^{12})$, respectively. The corresponding integrals with $V$ over $\rho<2\epsilon$ tend to zero by the same radial bounds. Passing to the limit gives the two separate bounds, their sum \eqref{coerc} and \eqref{grad}.
\end{proof}

\subsection{The spatial and temporal limits used below}
Put $\mathcal H=L^\infty(\R^{14}_\eta;L^2(\R_\sigma))$, taking the $L^2$ norm first. All the estimates of Lemma~\ref{coercive}, including the two separate bounds, hold for real smooth $V$ with $\pa^\alpha V\in\mathcal H$ for $0\le|\alpha|\le4$. Indeed, for a real $\psi\in\C_c^\infty(\R^{15})$ equal to one near zero, apply the lemma to $\psi(X/M)V(X)$, $M\ge1$. By the product rule the absolute values of all the integrands are bounded by a constant times
\[
 (W+|\dot W|+Wm_\tau^4)\sum_{|\alpha|\le4}|\pa^\alpha V|^2 .
\]
The three transverse factors are integrable. In fact, using $\eta=\eta_0+\tau^{1/4}y$ in \eqref{weight} and \eqref{wdot} gives
\begin{equation*}
\begin{split}
 \int_{\R^{14}}W_\tau\dd\eta&=c_W\tau^{(14-a)/4},\\
 \int_{\R^{14}}|\dot W_\tau|\dd\eta&=c_{\dot W}\tau^{(10-a)/4},\qquad
 \int_{\R^{14}}W_\tau m_\tau^4\dd\eta=c_m\tau^{(10-a)/4}.
\end{split}
\end{equation*}
Here $c_W,c_{\dot W},c_m$ are the respective integrals at $\tau=1$, finite by the bounds at the axis and the exponential decay at infinity. Integrating first in $\sigma$ gives an integrable majorant. Dominated convergence now applies. Convergence of the cutoffs in $\mathcal H$ need not hold, as is seen by taking $V$ to be a nonzero smooth compactly supported function of $\sigma$ alone.

For the time derivative let $I$ be a compact interval, keep the center fixed, and put $\tau(s)=t_\sharp-s>0$ on $I$. By \eqref{wdot} and domination on compact positive ranges of $\tau$, $s\mapsto W_{\tau(s)}$ belongs to $\C^1(I;L^1(\R^{14}))$ with derivative $\dot W_{\tau(s)}$. Moreover, $W_\tau\to0$ in $L^1(\R^{14})$ as $\tau\downarrow0$. The bilinear map
\[
 (V_1,V_2)\longmapsto\int_\R V_1(\sigma,\cdot)V_2(\sigma,\cdot)\dd\sigma
\]
from $\mathcal H\times\mathcal H$ into $L^\infty(\R^{14})$ has norm at most one by Cauchy--Schwarz. Thus for $V\in\C^1(I;\mathcal H)$ the product rule gives
\begin{equation}\label{timediff}
 \frac d{ds}\E(V(s))=\int\dot W V(s)^2\dd X+
                    2\int W V(s)\pa_s V(s)\dd X .
\end{equation}
We verify this time hypothesis for $v=z-w$ in Section~\ref{continue} and for $V=\phi z$ in Section~\ref{nondecay}. We integrate along each path of scales before taking the supremum.

\begin{remark}\label{signweight}
We cannot omit the time derivative of the weight in \eqref{eqdef} or reverse its sign and still have \eqref{coerc}. Take a nonzero real $g\in\C_c^\infty(\R)$ and put $V_\ell(\sigma,\eta)=\ell^{-1/2}g(\sigma/\ell)$, $\ell>0$. These are precisely constant transverse extensions as for $d=1$. By the preceding spatial limit we may use them in Lemma~\ref{coercive}. With the norms of $g$ and $g''$ taken on $\R$, we have
\begin{equation*}
\begin{split}
 \Q(V_\ell)&=c_W\tau^{(14-a)/4}
 \left(\ell^{-4}|g''|_2^2+\frac{14-a}{\tau}|g|_2^2\right),\\
 \int Wm_\tau^4 V_\ell^2\dd X&=c_m\tau^{(10-a)/4}|g|_2^2 .
\end{split}
\end{equation*}
Indeed $-4\int\dot W_\tau\dd\eta=4\pa_\tau\int W_\tau\dd\eta$. At fixed $\tau$ the second line is strictly positive and independent of $\ell$. Omitting the time term makes the first line tend to zero as $\ell\to\infty$, and reversing its sign makes the limit negative. Fixing $\ell$ sufficiently large and then taking $M\to\infty$ in the preceding cutoff argument gives the same contradictions on compactly supported tests.
\end{remark}

\section{From local mass to continuation}\label{continue}
Write $B_R^d(x)$ for the open ball of radius $R$ about $x$ in $\Rd$. For a real measurable $v$ on $\R^{15}$ set
\begin{equation}\label{mass}
 \mathcal A(v)^2=\sup_{X\in\R^{15},\,0<R\le1}
        R^{-a}\int_{B_R^{15}(X)}|v(X')|^2\dd X',\qquad a=901/100 .
\end{equation}
At $\tau=R^4$ and with $\eta_0$ the transverse coordinate of $X$, the weight on this ball satisfies $W_{R^4}\ge \exp(-3/(2\sqrt[3]{14}))R^{-a}$ almost everywhere. Hence a uniform bound on the energies at these scales bounds \eqref{mass}. The same argument works with an additional axial factor bounded below on the ball by a positive constant independent of the center and radius. For functions on $\Rd$ we always take $\mathcal A$ on the constant extension of Section~\ref{weights}.

We also use a space-time integral in the original dimension. For $0<s<b$, $b-s\le1$, put
\[
 \mathfrak C_{s,b}(z)^2=
 \sup_{\substack{s<t\le b,\ x\in\Rd\\0<R\le(b-s)^{1/4}}}
 R^{2-d}\int_{\max(s,t-R^4)}^t\int_{B_R^d(x)}
                    |z(\nu,y)|^2\dd y\dd\nu .
\]
The power $2-d$ is given by the fourth order space-time scaling. Indeed the change $z(\nu,y)\mapsto R^3z(R^4\nu,Ry)$ gives precisely this factor on changing variables in the integral of the square.

\begin{lem}[Continuation by the L-KS kernel]\label{cont}
Let $\mathcal A(v)<\infty$, $u_1\in L^\infty(\R^{15})$ and $0<h\le1$. Then the convolution defining $S_{15}(h)(vu_1)$ and its first derivatives are absolutely convergent and
\begin{equation}\label{convo}
 |D S_{15}(h)(vu_1)|_\infty
 \le C h^{-\gamma}\mathcal A(v)|u_1|_\infty,\qquad
 \gamma=\tfrac14+\tfrac{15-a}{8}=\tfrac{799}{800}.
\end{equation}
For either solution in Lemma~\ref{loc} with $d\le15$, if $T_*\le T<\infty$ is its maximal time, there is an $\epsilon_{d,T}>0$ such that
\[
 \sup_{s<b<T_*}\mathfrak C_{s,b}(z)\ge\epsilon_{d,T},
 \qquad 0<s<T_*,\quad T_*-s\le1 .
\]
In particular, a finite maximal time is excluded if for some $0<s_0<T_*$
\[
 \int_{s_0}^{T_*}\mathcal A(z(\nu))^{800}\dd\nu<\infty .
\]
Consequently, a uniform bound on $\mathcal A(z)$ on a final interval of positive length suffices.
\end{lem}
\begin{proof}
\emph{The spatial estimate.}
Fix $X\in\R^{15}$ and put $R=h^{1/4}\le1$. For $j\in\mathbb Z^{15}$ set
\[
 X_j=X+\frac R{\sqrt{15}}j,\qquad
 Q_j=X_j+\frac R{\sqrt{15}}[0,1)^{15}.
\]
The cubes $Q_j$ partition $\R^{15}$ and $Q_j\subset B_R^{15}(X_j)$ since the diagonal of each cube has length $R$. By Cauchy--Schwarz and \eqref{mass},
\begin{equation*}
\begin{split}
 \int_{Q_j}|v(Y)|\dd Y
 &\le |Q_j|^{1/2}\left(\int_{Q_j}|v(Y)|^2\dd Y\right)^{1/2}\\
 &\le \left(\frac R{\sqrt{15}}\right)^{15/2}
        \left(\int_{B_R^{15}(X_j)}|v(Y)|^2\dd Y\right)^{1/2}\\
 &\le 15^{-15/4}R^{15/2}\mathcal A(v)R^{a/2}
  =15^{-15/4}\mathcal A(v)h^{(15+a)/8}.
\end{split}
\end{equation*}
For $Y\in Q_j$, $|j|/\sqrt{15}=|X-X_j|/R\le |X-Y|/R+1$. By \eqref{kernel} in dimension fifteen with $J>15$ and $D=\sqrt d\,\pa_\sigma$,
\[
 |D K_h^{(15)}(X-Y)|
 \le C h^{-16/4}(1+|X-Y|/R)^{-J}
 \le C h^{-4}(1+|j|)^{-J}.
\]
Consequently,
\begin{equation*}
\begin{split}
 &\int_{\R^{15}}|D K_h^{(15)}(X-Y)|\,|v(Y)u_1(Y)|\dd Y\\
 &\qquad\le C h^{-4}|u_1|_\infty
     \sum_{j\in\mathbb Z^{15}}(1+|j|)^{-J}\int_{Q_j}|v(Y)|\dd Y\\
 &\qquad\le C h^{-4+(15+a)/8}\mathcal A(v)|u_1|_\infty
     \sum_{j\in\mathbb Z^{15}}(1+|j|)^{-J}.
\end{split}
\end{equation*}
There are at most $C2^{15k}$ lattice points with $2^k\le1+|j|<2^{k+1}$, $k\ge0$. Thus the last sum is bounded by $C\sum_{k\ge0}2^{(15-J)k}<\infty$. For fixed $h$, $|X'-X|\le R$ and $Y\in Q_j$, we have
\[
 1+|j|\le(1+2\sqrt{15})(1+|X'-Y|/R).
\]
Thus an integrable majorant for the absolute values of the integrands for the convolution and its spatial difference quotients of step at most $R$ is
\[
 C_h|u_1|_\infty |v(Y)|\sum_{j\in\mathbb Z^{15}}(1+|j|)^{-J}\mathbf 1_{Q_j}(Y)
\]
by the preceding cube estimate and the fundamental theorem of calculus. This justifies differentiation under the integral. Taking the supremum over $X$ gives \eqref{convo} since $-4+(15+a)/8=-(1/4+(15-a)/8)=-799/800$.

To apply \eqref{convo} to \eqref{ie}, let $g\in L^\infty(\Rd)$. In the rotated coordinates of Section~\ref{weights} write $x=(\sigma,\eta')$, $X=(x,\eta'')$ and $\widetilde g(X)=g(x)$.

For $d<15$ the Fourier transform on $\Rd$ of $\int_{\R^{15-d}}K_h^{(15)}(\cdot,y'')\dd y''$ is
\[
 (2\pi)^{(15-d)/2}\widehat{K_h^{(15)}}(\xi,0)
 =(2\pi)^{-d/2}\e^{-h(|\xi|^2-2)^2/8}
 =\widehat{K_h^{(d)}}(\xi).
\]
Thus the kernel identity of Section~\ref{weights}, differentiated in $\sigma$, and Fubini's theorem give
\begin{equation*}
\begin{split}
 D S_{15}(h)\widetilde g(X)
 &=\int_{\Rd}g(y)\left[\int_{\R^{15-d}}
      \sqrt d\,\pa_\sigma K_h^{(15)}(x-y,\eta''-y'')\dd y''\right]\dd y\\
 &=\int_{\Rd}g(y)\sqrt d\,\pa_\sigma K_h^{(d)}(x-y)\dd y
 =D S_d(h)g(x).
\end{split}
\end{equation*}
Indeed the absolute integral is at most $|g|_\infty|D K_h^{(15)}|_1\le C h^{-1/4}|g|_\infty$ by \eqref{kernel}. For $d=15$ omit the inner integral. Since $|\widetilde g|_\infty=|g|_\infty$, taking $g=z(\nu)^2$ and $v=u_1=\widetilde{z(\nu)}$ in \eqref{convo} gives
\[
 |D S_d(h)[z(\nu)^2]|_\infty
 \le C h^{-\gamma}\mathcal A(z(\nu))|z(\nu)|_\infty,\qquad 0<\nu<T_* .
\]
Here $\mathcal A$ is taken on the constant extension.

\emph{Restart under a uniform local mass bound.}
Take $0<s<b<T_*$ with $b\le T$ and $b-s\le1$. Write $\mathfrak Z_{s,b}=\sup_{s\le t\le b}|z(t)|_\infty$. This is finite by Lemma~\ref{loc}. Note also that
\[
 \mathfrak C_{s,b}(z)^2\le |B_1^d(0)|(b-s)^{3/2}\mathfrak Z_{s,b}^2
\]
since $R^{2-d}R^4R^d=R^6\le(b-s)^{3/2}$. For $s\le t\le b$ we have
\[
 z(t)=S_d(t-s)z(s)-\tfrac12\int_s^t\e^{\nu/2}
            D S_d(t-\nu)[z(\nu)^2]\dd\nu .
\]
Here $\pa_{y_j}K_{t-\nu}^{(d)}(x-y)=-\pa_{x_j}K_{t-\nu}^{(d)}(x-y)$. For finite $r$ the restarted IE in $L^r$ holds also in $\BUC$ on this positive-time interval. Indeed $z$ is continuous into both spaces there, $|z^2|_r\le|z|_\infty |z|_r$ and $|D K_h^{(d)}|_1\le C_T h^{-1/4}$. Spatial testing identifies the two integrals.

If $\mathcal A(z(\nu))\le M$ on $[s,b]$, our estimate gives
\[
 |z(t)|_\infty\le C_T|z(s)|_\infty+
 C_T M\int_s^t(t-\nu)^{-\gamma}|z(\nu)|_\infty\dd\nu .
\]
Since $\int_s^t(t-\nu)^{-\gamma}\dd\nu=800(t-s)^{1/800}$, fixing a sufficiently large $C_T\ge1$ depending only on $d,T$ gives
\[
 \mathfrak Z_{s,b}\le C_T|z(s)|_\infty+C_T M (b-s)^{1/800}\mathfrak Z_{s,b}.
\]
Consequently
\[
 b-s\le\ell_0:=\min\{1,[2C_T(1+M)]^{-800}\}
 \quad\Longrightarrow\quad
 \mathfrak Z_{s,b}\le2C_T|z(s)|_\infty .
\]
If $T_*\le T$ and the same bound $M$ holds on $[s_0,T_*)$, fix $s\ge s_0$ with $0<T_*-s<\ell_0$. Letting $b\uparrow T_*$ after absorption contradicts Lemma~\ref{loc}. In Section~\ref{nondecay} we shall also estimate the linear term at a fixed positive elapsed time.

\emph{The space-time estimate.}
We now estimate the Burgers integral directly in $\Rd$. For $s<t\le b$ put $r_k^4=2^{-k}(t-s)$, $k=0,1,\ldots$, and
\[
 I_k(t)=\{\nu\in[s,t):r_k^4/2<t-\nu\le r_k^4\}.
\]
For $x\in\Rd$ write
\[
 \mathfrak J_k(t,x)=\int_{I_k(t)}\int_{\Rd}
   |D K_{t-\nu}^{(d)}(x-y)|\,|z(\nu,y)|^2\dd y\dd\nu .
\]
Integrating the $L^1$ derivative bound gives $\mathfrak J_k(t,x)\le C r_k^3\mathfrak Z_{s,b}^2$. On the other hand partition $\Rd$ into cubes of side $r_k/\sqrt d$ as above with corners $x^{[j]}=x+r_k j/\sqrt d$, $j\in\mathbb Z^d$. On the $j$-th cube and $I_k(t)$, \eqref{kernel} gives
\[
 |D K_{t-\nu}^{(d)}(x-y)|\le C r_k^{-d-1}(1+|j|)^{-J},\qquad J>d.
\]
The integral of $|z|^2$ on the cube and $I_k(t)$ is at most $r_k^{d-2}\mathfrak C_{s,b}(z)^2$, since the cube is contained in $B_{r_k}^d(x^{[j]})$, $I_k(t)\subset[\max(s,t-r_k^4),t]$ and $r_k^4\le b-s$. Summing over the cubes gives
\[
 \mathfrak J_k(t,x)\le C\min\{r_k^3\mathfrak Z_{s,b}^2,
                   r_k^{-3}\mathfrak C_{s,b}(z)^2\}.
\]
If either factor $\mathfrak Z_{s,b}$ or $\mathfrak C_{s,b}(z)$ vanishes, all the integrals vanish. Otherwise use the first bound where $r_k^3\le\mathfrak C_{s,b}(z)/\mathfrak Z_{s,b}$ and the second on the remaining indices. In the first sum start at the largest such radius and in the second at the smallest. Both geometric sums have ratio $2^{-3/4}$ and the first term of each nonempty sum is bounded by $C\mathfrak C_{s,b}(z)\mathfrak Z_{s,b}$. Hence
\[
 \sup_{s<t\le b,\,x\in\Rd}\sum_{k\ge0}\mathfrak J_k(t,x)
 \le C\mathfrak C_{s,b}(z)\mathfrak Z_{s,b}.
\]
Using the restarted IE, we obtain a constant $C_{\rm par}\ge1$ depending only on $d,T$ such that
\[
 \mathfrak Z_{s,b}\le C_{\rm par}|z(s)|_\infty+
       C_{\rm par}\mathfrak C_{s,b}(z)\mathfrak Z_{s,b}.
\]
If $T_*\le T$ and $T_*-s\le1$, a bound $\sup_{s<b<T_*}\mathfrak C_{s,b}(z)\le1/(2C_{\rm par})$ would give $\mathfrak Z_{s,b}\le2C_{\rm par}|z(s)|_\infty$ for every $b<T_*$ with $b>s$. This contradicts Lemma~\ref{loc} and proves the assertion with $\epsilon_{d,T}=1/(2C_{\rm par})$.

To connect the two estimates, for $d<15$ cover $B_R^d(x)$ by at most $C_d$ balls of radius $R/2$. The product of each with $B_{R/2}^{15-d}(0)$ lies in a ball of radius $R$ in $\R^{15}$. Dividing by the volume of the added ball gives, for every $0<R\le1$,
\[
 \int_{B_R^d(x)} |z(\nu,y)|^2\dd y
 \le C_d R^{a-(15-d)}\mathcal A(z(\nu))^2.
\]
For $d=15$ this follows from \eqref{mass}. The map $\nu\mapsto\mathcal A(z(\nu))$ is continuous at positive times since
$|\mathcal A(v_1)-\mathcal A(v_2)|\le\mathcal A(v_1-v_2)\le |B_1^{15}(0)|^{1/2}|v_1-v_2|_\infty$ for bounded functions. H\"older's inequality in time gives
\begin{equation*}
\begin{split}
 &R^{2-d}\int_{\max(s,t-R^4)}^t\int_{B_R^d(x)}|z(\nu,y)|^2\dd y\dd\nu\\
 &\quad\le C_d R^{a-13}(R^4)^{399/400}
              \left(\int_s^b\mathcal A(z(\nu))^{800}\dd\nu\right)^{1/400}.
\end{split}
\end{equation*}
Here $a-13+4(399/400)=0$. Thus $\mathfrak C_{s,b}(z)\le C_d\|\mathcal A(z)\|_{L^{800}(s,b)}$. If the asserted integral is finite, this upper bound tends to zero uniformly in $s<b<T_*$ as $s\uparrow T_*$. This proves the lemma.
\end{proof}

\begin{remark}\label{sharpconvo}
For the local mass in \eqref{mass} the power of $h$ in \eqref{convo} cannot be improved, even when the two factors are equal. Take $d=15$, $0\ne\varphi\in\C_c^\infty(\R^{15};\R)$, $\mu_0=(15-a)/2$ and $v_R(X)=R^{-\mu_0}\varphi(X/R)$ for $0<R\le1$. A change of variables gives
\[
 \mathcal A(v_R)^2=\sup_{Y\in\R^{15},\,0<r_0\le1/R}
  r_0^{-a}\int_{B_{r_0}^{15}(Y)}\varphi^2\dd X\le C_\varphi ,
\]
using boundedness for $r_0\le1$ and square integrability for $r_0>1$. With the rescaled operator of Remark~\ref{critpath},
\[
 \frac{|D S_{15}(R^4)[v_R^2]|_\infty}{|v_R|_\infty}
 =R^{-1-\mu_0}\frac{|D\mathsf S_{15,R^4}(\varphi^2)|_\infty}{|\varphi|_\infty}.
\]
By the Fourier argument in Remark~\ref{critpath} the last quotient tends to $|D\mathsf S_{15,0}(\varphi^2)|_\infty/|\varphi|_\infty>0$. Indeed, $\widehat{\varphi^2}(0)>0$ and the multiplier of $D$ is nonzero off a hyperplane. Since $1+\mu_0=4\gamma$, this proves the assertion. It concerns the convolution estimate for arbitrary functions. Solutions of the IE satisfy additional estimates, as we shall see next.
\end{remark}

\subsection{A direct proof for finite exponents}
We prove Theorem~\ref{main} independently of Theorem~\ref{bounded}. The decomposition used for the time-fractional Burgers equation in \cite{A26b} is particularly useful here because our L-KS kernel gives an exact restart at each positive time.

\begin{proof}[Proof of Theorem~\ref{main}]
Let $r=2p$. Starting with $f\in L^r$, let $z$ be the maximal solution of \eqref{ie} constructed in Lemma~\ref{loc}. We use uniqueness in $\X_b^r$ on the common intervals of existence to define $z$ up to its maximal time $T_*$. In particular this construction does not require the conclusion of Proposition~\ref{automatic}.

Fix $0<s_0<T_*$ and $s_0<T<\infty$. We shall obtain a bound on $\mathcal A(z(t))$ for $s_0\le t<T_*$, $t\le T$, independent of $t$. We allow $T$ to exceed $T_*$ if $T_*$ is finite.

\emph{The decomposition at $s_0$.}
By Lemma~\ref{loc}, $z(s_0)\in\C_0$ and all its spatial derivatives are bounded. Indeed, if the uniformly continuous function $z(s_0)$ failed to vanish at infinity, there would be disjoint balls of one fixed positive radius on which $|z(s_0)|$ is bounded away from zero, contradicting $z(s_0)\in L^r$.

We first solve \eqref{zpde} on the entire interval $[s_0,T]$ with initial function $h_0=z(s_0)-g_0$ at $s_0$, where we choose $g_0\in\C_c^\infty(\Rd)$ below. Put
\[
 \ell=T-s_0,\qquad \mathcal V=\C([s_0,T];\BUC),\qquad
 \|u\|=\sup_{s_0\le s\le T}|u(s)|_\infty .
\]
By \eqref{kernel} we can fix for this contraction the finite constant
\[
 C_{\rm fix}=\max\left\{1,\ \sup_{0<h\le T}|K_h^{(d)}|_1,\
  \tfrac23\e^{T/2}\sup_{0<h\le T}h^{1/4}|D K_h^{(d)}|_1\right\}.
\]
For $u_1,u_2\in\mathcal V$ let
\begin{equation*}
\begin{split}
 \B_{s_0}(u_1,u_2)(s)&=-\tfrac12\int_{s_0}^s\e^{\nu/2}
       D S_d(s-\nu)(u_1u_2)(\nu)\dd\nu,\\
 (\mathcal T u_1)(s)&=S_d(s-s_0)h_0+\B_{s_0}(u_1,u_1)(s).
\end{split}
\end{equation*}
Since $h_0\in\BUC$, the continuity argument in Lemma~\ref{loc} gives $\mathcal T u_1\in\mathcal V$. The linear term has norm at most $C_{\rm fix}|h_0|_\infty$. Also,
\begin{equation*}
\begin{split}
 |\B_{s_0}(u_1,u_2)(s)|_\infty
 &\le\tfrac34 C_{\rm fix}\|u_1\|\|u_2\|\int_{s_0}^s(s-\nu)^{-1/4}\dd\nu\\
 &=C_{\rm fix}(s-s_0)^{3/4}\|u_1\|\|u_2\| .
\end{split}
\end{equation*}

On the closed ball of radius $R_w=2C_{\rm fix}|h_0|_\infty$ about zero in $\mathcal V$ it suffices that
\[
 2C_{\rm fix}\ell^{3/4}R_w=4C_{\rm fix}^2(T-s_0)^{3/4}|h_0|_\infty<1 .
\]
To have a contraction constant at most $1/2$, take a smooth function $\psi_0$ of compact support, $0\le\psi_0\le1$, equal to one on $B_1^d(0)$. Put $g_0(x)=\psi_0(x/R_{\rm cut})z(s_0,x)$. Since $z(s_0)\in\C_0$, we can fix $R_{\rm cut}$ sufficiently large that
\[
 |h_0|_\infty=|z(s_0)-g_0|_\infty
 \le\frac{1}{8C_{\rm fix}^2(T-s_0)^{3/4}} .
\]
Then $C_{\rm fix}\ell^{3/4}R_w\le1/4$. For $\|u_1\|,\|u_2\|\le R_w$,
\begin{equation*}
\begin{split}
 \|\mathcal T u_1\|&\le C_{\rm fix}|h_0|_\infty+C_{\rm fix}\ell^{3/4}R_w^2
             \le\tfrac12 R_w+\tfrac14 R_w=\tfrac34 R_w,\\
 \|\mathcal T u_1-\mathcal T u_2\|
 &=\|\B_{s_0}(u_1-u_2,u_1+u_2)\|\\
 &\le 2C_{\rm fix}\ell^{3/4}R_w\|u_1-u_2\|
 \le\tfrac12\|u_1-u_2\| .
\end{split}
\end{equation*}
Thus $\mathcal T$ maps the closed ball into itself and is a strict contraction there. By the contraction mapping theorem its unique fixed point $w$ in this ball satisfies $w(s_0)=h_0$ and $\|w\|\le 2C_{\rm fix}|h_0|_\infty$. Only the remainder $h_0$ is taken small. We impose no smallness condition on $f$ or $z(s_0)$.

\emph{Regularity on the closed interval $[s_0,T]$.}
Keep $g_0,h_0$ and $w$ fixed throughout the proof. We show by induction on $k$ that
\[
 \pa^\alpha w\in\C([s_0,T];\BUC),\qquad
 \pa^\alpha w(s_0)=\pa^\alpha h_0,\qquad |\alpha|\le k .
\]
All spatial derivatives of $h_0$ belong to $\BUC$ since each of them and its gradient are bounded. The case $k=0$ follows from the contraction argument. Suppose the assertion holds through order $k-1$, $k\ge1$. For $|\alpha|=k$ write $\pa^\alpha=\pa_{x_j}\pa^{\alpha'}$, $|\alpha'|=k-1$. By the induction hypothesis and the product rule,
\[
 F^{(w)}_{\alpha'}(s)=\e^{s/2}\pa^{\alpha'}(w(s)^2)
 =\e^{s/2}\sum_{\mu\le\alpha'}\binom{\alpha'}{\mu}
     \pa^\mu w(s)\,\pa^{\alpha'-\mu}w(s)
\]
belongs to $\mathcal V$ since multiplication is continuous in $\BUC$. In particular $\|F^{(w)}_{\alpha'}\|<\infty$.

In the IE for $w$ put $h=s-\nu$. We put the $k-1$ derivatives $\pa^{\alpha'}$ on $w^2$ and leave $\pa_{x_j}D$ on our L-KS kernel. Thus
\begin{equation*}
\begin{split}
 \pa^\alpha w(s)&=S_d(s-s_0)\pa^\alpha h_0-\mathcal R_\alpha(s),\\
 \mathcal R_\alpha(s)&=\tfrac12\int_0^{s-s_0}
      (\pa_{x_j}D K_h^{(d)})*F^{(w)}_{\alpha'}(s-h)\dd h .
\end{split}
\end{equation*}
To justify this differentiation, first write the convolution with $w^2$ evaluated at $x-y$. The induction hypothesis and $|D K_h^{(d)}|_1\le C_T h^{-1/4}$ justify the first $k-1$ differentiations under the integral. For the last one write the kernel at $x-y$. For each $h>0$ the difference quotients of $D K_h^{(d)}$ in $x_j$ converge in $L^1$ to $\pa_{x_j}D K_h^{(d)}$ by the fundamental theorem of calculus and translation continuity in $L^1$. Their $L^1$ norms are bounded by $|\pa_{x_j}D K_h^{(d)}|_1\le C_T h^{-1/2}$ by \eqref{kernel}, where $C_T$ is independent of $h$ and the difference quotient step. Hence dominated convergence applies in the uniform norm with the integrable bound $C_T h^{-1/2}\|F^{(w)}_{\alpha'}\|$.

Each $\mathcal R_\alpha(s)$ belongs to $\BUC$ since convolution with an $L^1$ kernel preserves $\BUC$ and the integral converges in the uniform norm. For $s_0\le s<t\le T$ we have
\begin{equation*}
\begin{split}
 |\mathcal R_\alpha(t)-\mathcal R_\alpha(s)|_\infty
 &\le C_T\int_0^{s-s_0} h^{-1/2}
        |F^{(w)}_{\alpha'}(t-h)-F^{(w)}_{\alpha'}(s-h)|_\infty\dd h\\
 &\quad+C_T\|F^{(w)}_{\alpha'}\|\int_{s-s_0}^{t-s_0}h^{-1/2}\dd h .
\end{split}
\end{equation*}
The first integral tends to zero as $t-s\downarrow0$ by the uniform continuity of $F^{(w)}_{\alpha'}$ from $[s_0,T]$ into $\BUC$. The second integral equals $2(\sqrt{t-s_0}-\sqrt{s-s_0})\le2(t-s)^{1/2}$. In particular, since $\mathcal R_\alpha(s_0)=0$,
\[
 |\pa^\alpha w(t)-\pa^\alpha h_0|_\infty
 \le |S_d(t-s_0)\pa^\alpha h_0-\pa^\alpha h_0|_\infty
     +C_T\|F^{(w)}_{\alpha'}\|(t-s_0)^{1/2}\longrightarrow0
\]
as $t\downarrow s_0$ by strong continuity of $S_d$ on $\BUC$. This proves the induction on the closed interval $[s_0,T]$. Taking $k=1$ and summing the identities over $j$ before taking the norm gives $S_d(s-s_0)Dh_0$ in the linear term and $D^2 S_d$ in the integral. Thus, by \eqref{young},
\[
 |Dw(s)|_\infty\le C_T |Dh_0|_\infty+
 C_T\int_{s_0}^s(s-\nu)^{-1/2}|w(\nu)|_\infty^2\dd\nu .
\]

For the energy estimate we can even dispense with $|Dh_0|_\infty$ in this last bound. Leaving $D$ on the linear kernel, using $|D^2 K_h^{(d)}|_1\le C_T h^{-1/2}$ and integrating in $s$, we get
\begin{equation*}
\begin{split}
 |Dw(s)|_\infty&\le C_T\big\{(s-s_0)^{-1/4}|h_0|_\infty
                          +(s-s_0)^{1/2} R_w^2\big\},\qquad s_0<s\le T,\\
 \int_{s_0}^T\e^{s/2}|Dw(s)|_\infty\dd s
 &\le C_T\big\{\tfrac43\ell^{3/4}|h_0|_\infty
                    +\tfrac23\ell^{3/2}R_w^2\big\}.
\end{split}
\end{equation*}
Here $D^2=D\circ D$. We have no smallness requirement on the derivatives of $h_0$.

Testing the IE for $w$ against a smooth compactly supported spatial function gives \eqref{zpde} for $w$ in distributions. Indeed we can move the spatial derivatives to the test function and differentiate $S_d(h)$ there, using its generator $-(\Delta_d+2)^2/8$. By the induction the right side of this PDE belongs to $\mathcal V$. Its time integral from $s_0$ agrees with $w(s)-h_0$ by spatial testing and continuity at $s_0$. Thus $w\in\C^1([s_0,T];\BUC)$, with one-sided derivatives at the endpoints.

\emph{The equation for $v$ and the weighted integrals.}
Put $v=z-w$ wherever both solutions exist. Subtracting the two PDEs and using $z^2-w^2=v^2+2wv$ gives
\begin{equation}\label{diff}
 v_t=-\tfrac18(\Delta_d+2)^2v
      -\tfrac12\e^{t/2}D(v^2)-\e^{t/2}D(wv),\qquad v(s_0)=g_0 .
\end{equation}
Fix $s_0<t<T_*$, $t\le T$, and put $I=[s_0,t]$. We first work in the original dimension. Since $z^2-w^2=(z+w)v$, subtracting the IE for $w$ from the IE for $z$ restarted at $s_0$ gives
\[
 v(s)=S_d(s-s_0)g_0-\tfrac12\int_{s_0}^s\e^{\nu/2}
       D S_d(s-\nu)[(z(\nu)+w(\nu))v(\nu)]\dd\nu .
\]
Regard $z+w$ as a given coefficient on $I$. Take an integer $j>4+(d-1)/2$. By Lemma~\ref{loc} and the induction above, $z+w\in\C(I;W^{j,\infty})$. For $g\in H^j$ the product rule and \eqref{kernel} give
\begin{equation*}
\begin{split}
 \|(z+w)g\|_{H^j}&\le C_{d,j}\|z+w\|_{W^{j,\infty}}\|g\|_{H^j},\\
 \|D S_d(h)g\|_{H^j}&\le C_T h^{-1/4}\|g\|_{H^j},\qquad 0<h\le T .
\end{split}
\end{equation*}
The second inequality follows by commuting the derivatives with convolution. Choose $\ell_1>0$ with
\[
 C_{T,j}\ell_1^{3/4}\sup_{s\in I}\|z(s)+w(s)\|_{W^{j,\infty}}\le\tfrac12 ,
\]
taking $C_{T,j}$ large enough for both the $H^j$ and the uniform norm estimates. On every subinterval of $I$ of length at most $\ell_1$ the restarted linear integral operator has norm at most $1/2$ in the continuous $H^j$-valued space. The kernel singularity is integrable and continuity follows by cutting off a short terminal interval. Since $g_0\in H^j$, successive contractions give a solution $v^{[j]}\in\C(I;H^j)$.

Now $j>d/2$, so $v^{[j]}\in\C(I;\BUC)$ by Sobolev embedding. On the first subinterval the supremum of $|v^{[j]}-v|_\infty$ is at most half itself. Restarting at each successive endpoint gives $v^{[j]}=v$ throughout $I$. This proves $v\in\C(I;H^j)$ without assuming any global $L^2$ integrability of $z$ or $w$. Since $(z+w)v\in\C(I;H^j)$, the right side of \eqref{diff} is continuous into $H^{j-4}$. Integrating \eqref{diff} in that space and identifying the increments by spatial testing gives $v\in\C^1(I;H^{j-4})$.

For $d>1$, Fourier inversion in $\eta'$ with values in $L^2_\sigma$ and Cauchy--Schwarz give
\[
 \|\widetilde g\|_{\mathcal H}\le (2\pi)^{-(d-1)/2}
 \left(\int_{\R^{d-1}}(1+|\xi'|^2)^{-(j-4)}\dd\xi'\right)^{1/2}
 \|g\|_{H^{j-4}} .
\]
Here the $H^{j-4}$ norm is the $L^2$ norm of $(1+|\xi|^2)^{(j-4)/2}\widehat g(\xi)$. Indeed, for the partial Fourier transform in $\eta'$ take the $L^2_\sigma$ norm before integrating in $\xi'$, insert $(1+|\xi'|^2)^{\pm(j-4)/2}$ and use Plancherel in $\sigma$. The integral is finite since $2(j-4)>d-1$. Apply this bound to $\pa^\alpha v$, $|\alpha|\le4$, and to $v_s$. After constant extension we obtain
\[
 \pa^\alpha v\in\C(I;\mathcal H)\quad (|\alpha|\le4),\qquad
 v\in\C^1(I;\mathcal H).
\]
For $d=1$ the $L^2_\sigma$ bounds alone suffice. The length $\ell_1$ may depend on $t$. We use the Sobolev bounds only to justify the operations on $I$. None of their sizes enters the estimate below.

\emph{The uniform estimate up to the maximal time.}
Fix $0<R\le1$, a transverse center $\eta_0$ and the path $\tau(s)=t+R^4-s$ on $I$. In the extended coordinates $DW=0$. For almost every $\eta$, $v$ and $v_\sigma$ are in $L^2(\R_\sigma)$. Since $v,w,w_\sigma$ are bounded, $v^3,wv^2\in L^1(\R_\sigma)$ and
\[
 \pa_\sigma(v^3)=3v^2v_\sigma,\qquad
 \pa_\sigma(wv^2)=w_\sigma v^2+2wvv_\sigma
\]
are integrable in $\sigma$ by Cauchy--Schwarz. Their $L^1$ norms are uniformly bounded for almost every $\eta$ by the $\mathcal H$ bounds. Thus the axial integrations by parts and Fubini's theorem give
\[
 \int WvD(v^2)\dd X=\tfrac23\int WD(v^3)\dd X=0,\qquad
 \int WvD(wv)\dd X=\tfrac12\int W(Dw)v^2\dd X .
\]
In the second identity we used $2vD(wv)=D(wv^2)+(Dw)v^2$. Pairing \eqref{diff} with $2Wv$ and using \eqref{timediff} and \eqref{eqdef} now gives
\begin{equation}\label{venergy}
 \frac d{ds}\E(v)+\tfrac14\Q(v)
 =-\int Wv\Delta v\dd X-\E(v)-\e^{s/2}\int W(Dw)v^2\dd X .
\end{equation}
By the separate Laplacian estimate in the proof of Lemma~\ref{coercive} and Cauchy--Schwarz,
\[
 \left|\int Wv\Delta v\dd X\right|
 \le21\,\E(v)^{1/2}\Q(v)^{1/2}\le\tfrac18\Q(v)+882\,\E(v).
\]
Consequently, along the fixed path of scales,
\[
 \frac d{ds}\E(v)+\tfrac18\Q(v)
 \le\big(881+\e^{s/2}|Dw(s)|_\infty\big)\E(v).
\]
A direct application of Gronwall's inequality suffices for \eqref{mass}. Keeping the term $\Q(v)/8$ gives a stronger estimate. Indeed, by \eqref{weight},
\[
 m_\tau^4=\frac{(1+\chi)^4}{14\chi^3\tau}\ge\frac{128}{189\tau}
\]
since $(1+\chi)^4/\chi^3$ has its minimum at $\chi=3$. The separate bound $\int Wm_\tau^4 v^2\dd X\le25\,\Q(v)$ in the proof of Lemma~\ref{coercive} gives
\[
 \tfrac18\Q(v)\ge\frac{16}{4725\,\tau}\E(v)\ge\frac1{400\,\tau}\E(v).
\]
As $\tau'(s)=-1$, the derivative of $\tau(s)^{-1/400}$ is $\tau(s)^{-1/400}/(400\,\tau(s))$. Applying Gronwall's inequality to $\tau(s)^{-1/400}\E(v(s))$, with
\[
 \Lambda_{s_0,T}^{(w)}=881(T-s_0)+\int_{s_0}^T\e^{\nu/2}|Dw(\nu)|_\infty\dd\nu ,
\]
we obtain
\begin{equation*}
\begin{split}
 \E(v(t))&\le\e^{\Lambda_{s_0,T}^{(w)}}
      \left(\frac{R^4}{t+R^4-s_0}\right)^{1/400}\E(v(s_0))\\
 &\le c_W\e^{\Lambda_{s_0,T}^{(w)}}\|\widetilde g_0\|_{\mathcal H}^2
       R^{1/100}(t+R^4-s_0)^{(14-a)/4-1/400}\\
 &\le C R^{1/100}.
\end{split}
\end{equation*}
Here we used $v(s_0)=g_0$, $\int_{\R^{14}}W_\tau\dd\eta=c_W\tau^{(14-a)/4}$ and $(14-a)/4-1/400>0$. The same bound holds at $t=s_0$. The constant depends on $d,s_0,T$ and the fixed decomposition at $s_0$. It is independent of the center, $R$ and the right endpoint $t$. In particular the exponent $\Lambda_{s_0,T}^{(w)}$ uses only $w$ on its independently prescribed interval.

At the terminal time $\tau(t)=R^4$. The lower bound on $W_{R^4}$ used after \eqref{mass} holds almost everywhere on the transverse cylinder $|\eta-\eta_0|<R$. Thus
\[
 \int_{|\eta-\eta_0|<R}\int_{\R}|v(t,\sigma,\eta)|^2\dd\sigma\dd\eta
 \le C R^{a+1/100}=C R^{9+1/50}.
\]
Since $w$ is bounded and a fifteen-dimensional ball has volume $|B_1^{15}(0)|R^{15}$, we get, uniformly for $s_0\le t<T_*$, $t\le T$,
\[
 \sup_{X\in\R^{15}}\int_{B_R^{15}(X)}|z(t,Y)|^2\dd Y
 \le C(R^{9+1/50}+R^{15})\le C R^{9+1/50},\qquad 0<R\le1 .
\]
This bounds $\mathcal A(z(t))$ since $a=9+1/100$. In the original variables the covering and division by the added volume in Lemma~\ref{cont} give
\[
 \sup_{x_0\in\Rd}\int_{B_R^d(x_0)}|U(t,x)|^2\dd x
       \le C R^{d-6+1/50},\qquad 0<R\le1 ,
\]
using $U(t)=\e^{t/2}z(t)$ and $t\le T$. Both estimates were obtained before proving global existence.

If $T_*<\infty$, choose $T>T_*$. The bound on $\mathcal A(z(t))$ alone suffices in Lemma~\ref{cont}. We can also see directly what happens to the space-time integral. Since $|z|\le|U|$, for $s_0\le s<b<T_*$, $T_*-s\le1$, the last estimate gives
\[
 \mathfrak C_{s,b}(z)^2\le C\sup_{0<R\le(b-s)^{1/4}}
 R^{2-d}R^4R^{d-6+1/50}=C(b-s)^{1/200}.
\]
Thus $\sup_{s<b<T_*}\mathfrak C_{s,b}(z)\le C(T_*-s)^{1/400}\to0$ as $s\uparrow T_*$, contradicting Lemma~\ref{cont}. This proves global existence.

\emph{Uniqueness, dependence and regularity.}
Fix $0<b<\infty$. For $d<3r$ Lemma~\ref{loc} gives uniqueness in $\C([0,b];L^r)$. For $d=3r$ Proposition~\ref{automatic} puts every competing solution of the summed Bochner IE in $\X_b^r$, and the same lemma gives uniqueness there. For dependence at a fixed $f$, the initial contraction gives a common interval and a Lipschitz bound near $f$. If necessary take a positive time inside that interval and use the finite subdivision argument of Lemma~\ref{loc} up to $b$. The reference trajectory is bounded into $L^r\cap L^{2r}$ on this last compact interval. This gives local Lipschitz dependence in $\X_b^r$. Multiplication by $\e^{t/2}$ has norm at most $\e^{b/2}$ there. Finally, the positive-time smoothness and $t^{d/(8p)}|U(t)|_\infty\to0$ follow from Lemma~\ref{loc} since $d/(8p)=2\theta$. This completes the proof.
\end{proof}

\begin{remark}\label{axialexample}
In the preceding proof it is important that we integrated $v^2$ along the whole Burgers direction. The corresponding integral for $z^2$ can be infinite at every positive time. For example take $d=1$, $p=2$ and $f(x)=(1+x^2)^{-1/4}$. Then $f\in L^4\cap\BUC$, $f\notin L^2$ and $f'\in L^2$. Since the integral of $K_t^{(1)}$ is $\e^{-t/2}$,
\[
 |S_1(t)f-\e^{-t/2}f|_2
 \le |f'|_2\int_\R |y|\,|K_t^{(1)}(y)|\dd y<\infty ,
\]
by $|f(\cdot-y)-f|_2\le|y|\,|f'|_2$. The Burgers integral in \eqref{ie} belongs to $L^2$ since
\[
 \int_0^t\e^{s/2}|D S_1(t-s)[z(s)^2]|_2\dd s
 \le C_t\sup_{0\le s\le t}|z(s)|_4^2\int_0^t(t-s)^{-1/4}\dd s<\infty .
\]
Identifying the integrals by spatial testing gives $U(t)-f\in L^2$, so neither $U(t)$ nor $z(t)$ belongs to $L^2$.
\end{remark}

\section{Bounded initial functions without spatial decay}\label{nondecay}
For bounded initial functions we localize also in the Burgers direction. This introduces a cubic term. We shall see that the axial localization of length $N$ costs a factor $N$ in the energy and gives us a factor $1/N$ in front of the cubic term. Only the square root of the energy enters the coefficient that we have to make small.

\emph{The axial weight and the initial function.}
Let $0<T<\infty$, $F_\infty=|f|_\infty$ and let $z$ be the solution of \eqref{ie} given by Lemma~\ref{loc} with maximal time $T_*$. In this section we work with $0\le t\le T$, $t<T_*$, taking $z(0)=f$. We use the coordinates and constant extension of Section~\ref{weights}. Fix $\sigma_0\in\R$, $\eta_0\in\R^{14}$ and $N\ge1$. Put
\begin{equation}\label{axial}
 \phi(\sigma)=\exp\left(-\sqrt{1+((\sigma-\sigma_0)/N)^2}\right),
 \qquad V=\phi z,\qquad W_{\tau,N}=W_\tau\phi^2 .
\end{equation}
The derivatives of orders one through four of $u\mapsto\sqrt{1+u^2}$ are bounded. Thus $|\pa_\sigma^j\phi|\le c_{\phi,j} N^{-j}\phi$, $1\le j\le4$, with $c_{\phi,1}=1$. Set
\begin{equation}\label{Y}
 \mathcal Y_N(t)=\sup_{\sigma_0,\eta_0,\ 0<\tau\le1+T-t}
            \int W_\tau(\eta)\phi(\sigma)^2 |z(t,X)|^2\dd X .
\end{equation}
The scales include $R^4$ for $0<R\le1$. If $\tau$ is allowed at $t$, then $\tau+t-s$ is allowed at $0\le s\le t$. With $c_\phi=\int_\R\exp(-2\sqrt{1+u^2})\dd u$, we have
\begin{equation}\label{Ybasic}
 \mathcal A(z(t))^2\le C\mathcal Y_N(t),\qquad
 \mathcal Y_N(t)\le c_\phi c_W N(1+T-t)^{(14-a)/4}|z(t)|_\infty^2 .
\end{equation}
For the first inequality center both weights at the coordinates of the center of the ball in \eqref{mass}. Use $\phi\ge\e^{-\sqrt2}$ within distance one of $\sigma_0$ and the lower bound on $W_{R^4}$ following \eqref{mass}. For the second use $\int\phi^2\dd\sigma=c_\phi N$ and $\int W_\tau\dd\eta=c_W\tau^{(14-a)/4}$.

\emph{Continuity of $\mathcal Y_N$, including at zero.}
Parametrize $\tau=\alpha_0(1+T-t)$, $0\le\alpha_0\le1$, setting $W_0=0$ in $L^1(\R^{14})$. For fixed $N$ the continuity of $W_\tau$ in $L^1$ is uniform over this compact range and is preserved by translation. On compact positive-time intervals the uniform norm continuity of $z$ and \eqref{Ybasic} thus give continuity of the integrals uniformly in the two centers and $\alpha_0$. We may take the supremum.

At zero we have no uniform norm convergence for a general $f\in L^\infty$. Here the $L^2$ contraction of our L-KS kernel is useful. Write $\Theta=\phi\sqrt{W_\tau}$, allowing $0\le\tau\le1+T$, and use the $L^2(\R^{15})$ norm in the next calculation. With centers zero the family of $\Theta$'s is compact in $L^2$ since $|\sqrt u-\sqrt v|^2\le|u-v|$ for $u,v\ge0$. Translating both centers does not change the norm of a translation difference. Hence
\[
 \lim_{Y\to0}\sup_\Theta\|\Theta(\cdot-Y)-\Theta\|_2=0
\]
by a finite covering of the compact family. By the kernel identity of Section~\ref{weights}, Minkowski's inequality and \eqref{kernel},
\begin{equation*}
\begin{split}
 &\sup_\Theta\|\Theta S_{15}(t)f-S_{15}(t)(\Theta f)\|_2\\
 &\quad\le F_\infty\int_{\R^{15}} |K_t^{(15)}(Y)|
              \sup_\Theta\|\Theta(\cdot)-\Theta(\cdot-Y)\|_2\dd Y
        \longrightarrow0 .
\end{split}
\end{equation*}
Indeed, split at $|Y|=\epsilon$ and use the uniformly bounded $L^1$ norms and the vanishing absolute tails of the kernels. The Burgers integral in \eqref{ie} has uniform norm $O(t^{3/4})$ on the initial local interval. Since $\sup_\Theta\|\Theta\|_2<\infty$, we obtain
\[
 \sup_\Theta\|\Theta z(t)-S_{15}(t)(\Theta f)\|_2\longrightarrow0 .
\]
Plancherel gives $\|S_{15}(t)(\Theta f)\|_2\le\|\Theta f\|_2$. Every scale at $t$ is allowed at zero. Consequently $\limsup_{t\downarrow0}\mathcal Y_N(t)\le\mathcal Y_N(0)$. Conversely, for fixed centers and any $\tau(t)\to\tau(0)>0$ in the allowed range, $\Theta(t)f\to\Theta(0)f$ in $L^2$. Strong continuity on $L^2$ now gives $\Theta(t)z(t)\to\Theta(0)f$ in $L^2$. Taking $\tau(t)=\alpha_0(1+T-t)$ and then taking the supremum at zero proves the reverse lower limit inequality. This also proves convergence of the energy on each fixed path of scales used below.

\begin{lem}[Localized flux]\label{flux}
Let $0<t<T_*$, $t\le T$. For all the centers and scales in \eqref{Y} and $N\ge1$,
\begin{equation}\label{cub}
\begin{split}
 \int W_{\tau,N} |z|^3\dd X
 &\le C\mathcal A(z(t))\,\E(V)^{201/800}
                     \big(\E(V)+\Q(V)\big)^{599/800}\\
 &\le C\sqrt{\mathcal Y_N(t)}\big(\E(V)+\Q(V)\big).
\end{split}
\end{equation}
The constants are independent of $T,N$, the centers and the scale.
\end{lem}
\begin{proof}
Since $\|\phi g\|_{\mathcal H}\le(c_\phi N)^{1/2}|g|_\infty$, the product rule, the derivative bounds on $\phi$ and Lemma~\ref{loc} give $\pa^\alpha V\in\mathcal H$ for $|\alpha|\le4$. Thus Lemma~\ref{coercive} applies by Section~\ref{weights}.

\emph{Local comparison of the weights.}
Off the axis $\rho=0$ put $R_*(X)=\tfrac1{100}\min(1,m_\tau(\eta)^{-1})$. On $B_{R_*(X)}^{15}(X)$ the relative change of $\rho$ is at most $1/[100(1+\chi)]$. Since $\chi$ is proportional to $\rho^{4/3}$ at fixed $\tau$, the ratio of $m_\tau$ to its central value is at most $(1.01)^{4/3}/0.99<2$. Use $|\nabla_\eta\log W|=2m_\tau$ and $|\pa_\sigma\log\phi|\le1/N$ along the line segment from $X$ to $Y$ in the ball to get
\[
 |\log W_{\tau,N}(Y)-\log W_{\tau,N}(X)|
 \le (4m_\tau(\eta)+2/N)R_*(X)\le 6/100 .
\]

Let $\M_*$ denote the centered maximal operator on $\R^{15}$ with radii at $X$ restricted to $(0,R_*(X)]$ and $\M$ the unrestricted one, both with averages of absolute values. Set $\M_*g=0$ on the null axis. By continuity of ball averages we can take positive rational radii below $R_*(X)$, giving measurability. For $\int W_{\tau,N} |g|^2\dd X<\infty$ the comparison gives
\[
 W_{\tau,N}(X)^{1/2}\M_*g(X)\le\e^{3/100}\M(W_{\tau,N}^{1/2}g)(X),
 \qquad
 \int W_{\tau,N}|\M_*g|^2\dd X\le C\int W_{\tau,N}|g|^2\dd X
\]
by the ordinary $L^2$ Hardy--Littlewood inequality \cite{Stein} applied to $W_{\tau,N}^{1/2}g$. The pointwise comparison holds off the axis.

\emph{A local interpolation inequality.}
Write $A_{\rm loc}(t)=\mathcal A(z(t))$, $\mu_0=(15-a)/2=599/200$ as in Remark~\ref{sharpconvo}, $q_{\rm loc}=2+4/\mu_0$ and $G_*(X)=\M_*(\Delta z)(X)$. For $0<R\le R_*(X)$ we have
\begin{equation}\label{point}
 |z(t,X)|\le |B_1^{15}(0)|^{-1/2} A_{\rm loc}(t) R^{-\mu_0}
                         +\tfrac1{34} R^2 G_*(X) .
\end{equation}
Indeed, let $\mathsf m_X(r)$ and $\mathsf b_X(r)$ be the spherical and ball means of $z(t,\cdot)$ about $X$. The divergence theorem gives
\[
 \mathsf m_X'(r)=\frac r{15}\,
 \frac{1}{|B_r^{15}(X)|}\int_{B_r^{15}(X)}\Delta z(t,Y)\dd Y .
\]
Integration from zero gives $|\mathsf m_X(r)-z(t,X)|\le r^2 G_*(X)/30$. Averaging with density $15r^{14}/R^{15}$ on $(0,R)$ gives $|\mathsf b_X(R)-z(t,X)|\le R^2 G_*(X)/34$. Cauchy--Schwarz and \eqref{mass} bound $|\mathsf b_X(R)|$ by the first term of \eqref{point}.

If $A_{\rm loc}(t)=0$ then $z(t)=0$. Otherwise take
\[
 R=\min\{R_*(X),(A_{\rm loc}(t)/G_*(X))^{1/(\mu_0+2)}\},
\]
taking $R=R_*(X)$ when $G_*(X)=0$. When $R=R_*(X)$ we have $R_*^2G_*\le A_{\rm loc}(t) R_*^{-\mu_0}$, so $|z|^{4/\mu_0}\le C A_{\rm loc}(t)^{4/\mu_0}R_*^{-4}$. In the other case $|z|\le C A_{\rm loc}(t)^{2/(\mu_0+2)}G_*^{\mu_0/(\mu_0+2)}$. Multiply the first bound by $|z|^2$ and raise the second to $q_{\rm loc}$ to get
\[
 |z|^{q_{\rm loc}}\le C A_{\rm loc}(t)^{4/\mu_0}
                \big(R_*^{-4}|z|^2+G_*^2\big).
\]
Since $R_*^{-4}\le 100^4(1+m_\tau^4)$, the integral of $W_{\tau,N} R_*^{-4}|z|^2$ is bounded by $C(\E(V)+\Q(V))$. As $\Delta z$ is bounded and $W_{\tau,N}$ integrable, we may apply the maximal estimate to $\Delta z$. Use
\[
 |\phi z_\sigma|\le |V_\sigma|+N^{-1}|V|,\qquad
 |\phi\Delta z|\le |\Delta V|+2N^{-1}|\phi z_\sigma|
                                    +c_{\phi,2}N^{-2}|V| .
\]
By \eqref{coerc}, \eqref{grad} and $N\ge1$ this gives
\[
 \int W_{\tau,N} G_*^2\dd X\le C\int W_{\tau,N}|\Delta z|^2\dd X
       \le C\big(\E(V)+\Q(V)\big).
\]
Putting the estimates together gives
\[
 \int W_{\tau,N} |z|^{q_{\rm loc}}\dd X\le C A_{\rm loc}(t)^{q_{\rm loc}-2}
                                      \big(\E(V)+\Q(V)\big).
\]
Now $3=2(1-\mu_0/4)+q_{\rm loc}\mu_0/4$ and $\mu_0/4=599/800$. H\"older's inequality with measure $W_{\tau,N}\dd X$ followed by \eqref{Ybasic} proves \eqref{cub}.
\end{proof}

\begin{remark}\label{fluxsharp}
The power $q_{\rm loc}$ in the last integral estimate is the largest possible for general smooth functions in dimension fifteen. Take $N=\tau=1$ and fix $X_0$ off the axis. Let $g_R(X)=\psi((X-X_0)/R)$, where $0\ne\psi\in\C_c^\infty(\R^{15};\R)$. For small $R$, $W_{\tau,N}$ is bounded above and below by positive constants on the support. Thus $\int W_{\tau,N}|g_R|^q\dd X\ge c_q R^{15}$ for fixed $q>2$. By scaling, $\mathcal A(g_R)\le C R^{\mu_0}$, using the volume bound on balls of radius at most $R$ and the total mass on larger balls. Also $\E(\phi g_R)+\Q(\phi g_R)\le C R^{11}$ by \eqref{eqdef}, since the derivatives cost at most $R^{-4}$ and $W,\dot W$ are bounded there. Consequently the same estimate with $q$ in place of $q_{\rm loc}$ requires $11+\mu_0(q-2)\le15$. This assertion concerns the interpolation inequality.
\end{remark}

\begin{proof}[Proof of Theorem~\ref{bounded}]
When $F_\infty=0$ the zero solution and Lemma~\ref{loc} give the assertions. Suppose $F_\infty>0$. We first prove global existence independently of the quantitative improvement below.

\emph{The localized equation.}
Fix $0<t<T_*$, $t\le T$, both centers and $0<\tau_t\le1+T-t$. Take $\tau(s)=\tau_t+t-s$ for $0\le s\le t$. On every $[\epsilon,t]$, $0<\epsilon<t$, Lemma~\ref{loc} gives continuity in the uniform norm of $z$, its spatial derivatives and $z_s$. The estimate for $\phi g$ at the beginning of the proof of Lemma~\ref{flux} now gives $V\in\C^1([\epsilon,t];\mathcal H)$ and $\pa^\alpha V\in\C([\epsilon,t];\mathcal H)$ for $|\alpha|\le4$. Write
\[
 E(s)=\E(V(s)),\qquad Q(s)=\Q(V(s)),\qquad
 \mathcal C_\phi=\phi\Delta^2z-\Delta^2 V
\]
along this path. By \eqref{zpde}, \eqref{eqdef} and \eqref{timediff},
\begin{equation}\label{axiden}
\begin{split}
 \frac{dE}{ds}+\tfrac14 Q
 &= -\int W V\phi\Delta z\dd X-E-\tfrac14\int W V\mathcal C_\phi\dd X\\
 &\quad+\tfrac23\e^{s/2}\int W D(\phi^2)z^3\dd X .
\end{split}
\end{equation}
In fact the fourth order term involving $\Delta^2 V$ together with $\int\dot W V^2\dd X$ gives $-Q/4$. The terms $-\int WV\phi\Delta z\dd X-E$ come from $4\Delta+4$ in $(\Delta+2)^2$. For the Burgers term use $zD(z^2)=\tfrac23D(z^3)$, $DW=0$ and $D=\sqrt d\,\pa_\sigma$. The integrations in $\sigma$ here and below have zero boundary terms since $z$ and its derivatives are bounded on $[\epsilon,t]$ and $\phi$ and its derivatives decay exponentially. The transverse factor $W$ is integrable. Since $|D(\phi^2)|\le2\sqrt d\,\phi^2/N$, the absolute value of the last term of \eqref{axiden} is at most
\[
 \frac{4\sqrt d\,\e^{T/2}}{3N}\int W_{\tau,N} |z|^3\dd X
 \le C_2\,\frac{\e^{T/2}}{N}\sqrt{\mathcal Y_N(s)}(E+Q)
\]
by Lemma~\ref{flux}. We fix $C_2\ge1$ depending only on $d$.

\emph{The linear terms.}
Write $\|g\|_W^2=\int W|g|^2\dd X$. The product estimates in Lemma~\ref{flux} and \eqref{grad} give
\begin{equation*}
\begin{split}
 \|V_\sigma\|_W&\le\sqrt{31}\,E^{1/4}Q^{1/4},\\
 \|\phi z_\sigma\|_W&\le\|V_\sigma\|_W+N^{-1}\sqrt E,\\
 \|\phi\Delta z\|_W&\le21\sqrt Q+2N^{-1}\|\phi z_\sigma\|_W
                                 +c_{\phi,2}N^{-2}\sqrt E .
\end{split}
\end{equation*}
The factor $21$ follows from the proof of Lemma~\ref{coercive}. Expanding the commutator gives
\[
 \mathcal C_\phi=-4\phi_\sigma\pa_\sigma\Delta z-2\phi_{\sigma\sigma}\Delta z
 -4\phi_{\sigma\sigma} z_{\sigma\sigma}-4\phi_{\sigma\sigma\sigma}z_\sigma
 -\phi_{\sigma\sigma\sigma\sigma}z .
\]
Since $W$ is independent of $\sigma$, integrating once in $\sigma$ in the first and third terms gives
\begin{equation*}
\begin{split}
 \int WV\mathcal C_\phi\dd X
 ={}&\int W(4V_\sigma\phi_\sigma+2V\phi_{\sigma\sigma})\Delta z\dd X\\
    &+\int W(4V_\sigma\phi_{\sigma\sigma}z_\sigma
                      -V\phi_{\sigma\sigma\sigma\sigma}z)\dd X .
\end{split}
\end{equation*}
In particular the two terms containing $V\phi_{\sigma\sigma\sigma}z_\sigma$ cancel. Cauchy--Schwarz gives
\begin{equation*}
\begin{split}
 \left|\int WV\mathcal C_\phi\dd X\right|
 &\le \big(4N^{-1}\|V_\sigma\|_W+2c_{\phi,2}N^{-2}\sqrt E\big)
                                      \|\phi\Delta z\|_W\\
 &\quad+4c_{\phi,2}N^{-2}\|V_\sigma\|_W\|\phi z_\sigma\|_W
                                  +c_{\phi,4}N^{-4}E .
\end{split}
\end{equation*}
Also $|\int WV\phi\Delta z\dd X|\le\sqrt E\|\phi\Delta z\|_W$. Using $N\ge1$ the sum is bounded by
\[
 C\big(E+E^{1/2}Q^{1/2}+E^{1/4}Q^{3/4}+E^{3/4}Q^{1/4}\big).
\]
For the mixed terms use
$C E^{1-\alpha}Q^\alpha\le Q/192+C_\alpha E$ with $\alpha=1/2,3/4,1/4$, respectively. Thus for a fixed $C_1\ge1$ depending only on $d$,
\begin{equation}\label{close}
 \frac{dE}{ds}+\tfrac{15}{64}Q
 \le C_1 E+C_2\,\frac{\e^{T/2}}N\sqrt{\mathcal Y_N(s)}(E+Q).
\end{equation}
Here $1/4-3/192=15/64$.

\emph{Choice of the axial length and global existence.}
By \eqref{Ybasic}, $\mathcal Y_N(0)\le C_{\rm in}N$ where $C_{\rm in}=c_\phi c_W(1+T)^{(14-a)/4}F_\infty^2$. Fix
\[
 B_0=2C_{\rm in}\exp((C_1+1)T),\qquad
 N=\max\{1,4096\, C_2^2\e^T B_0\}.
\]
As long as $\mathcal Y_N(s)\le B_0N$ we have
\[
 C_2\e^{T/2}\frac{\sqrt{\mathcal Y_N(s)}}N
 \le C_2\e^{T/2}\sqrt{B_0/N}\le\tfrac1{64}.
\]
Hence by \eqref{close},
\begin{equation}\label{pathcontrol}
 \frac{dE}{ds}+\tfrac7{32}Q\le(C_1+1)E .
\end{equation}
If a first time $t$ of equality $\mathcal Y_N(t)=B_0N$ occurred before $T_*$ and at most $T$, it would be positive by continuity and our initial bound. For each fixed terminal choice of the centers and $\tau_t$ the entire path $\tau(s)=\tau_t+t-s$ is allowed. Since $Q\ge0$, integration on $[\epsilon,t]$ and then passage to the limit $\epsilon\downarrow0$ by the energy convergence at zero give
\[
 E(t)\le\e^{(C_1+1)t}E(0)
       \le\e^{(C_1+1)T}\mathcal Y_N(0)\le B_0N/2 .
\]
Taking the supremum only now gives $\mathcal Y_N(t)\le B_0N/2$, a contradiction. Consequently $\mathcal Y_N(s)<B_0N$ for $s\le T$, $s<T_*$. For each $t\le T$, $t<T_*$, we can now integrate \eqref{pathcontrol} along every such path up to $t$ and take the supremum to get $\mathcal Y_N(t)\le B_0N/2$. By \eqref{Ybasic}, $\mathcal A(z(t))$ is bounded there. If $T_*\le T$, Lemma~\ref{cont} gives a contradiction. Since $T$ is arbitrary this proves global existence.

\emph{A second completion of the square.}
We next obtain the dependence on $T$ and $F_\infty$ stated in the theorem. The estimate we need in addition to Lemma~\ref{coercive} is
\begin{equation}\label{strongscale}
 \Q(V)\ge\frac{2}{25\tau}\E(V).
\end{equation}
We give the details since a small gain in the local mass exponent makes a substantial difference in the resulting uniform norm estimate.

Use the scaling and the notation of the proof of Lemma~\ref{coercive}. First take $\tau=1$ and a smooth compactly supported $V$ vanishing near the axis. In \eqref{completion} replace $B,H,F$ by
\begin{equation*}
\begin{split}
 B_\sharp&=\tfrac{32}{15}\chi-\tfrac72,\qquad
 H_\sharp=3q_*^2-37+(B_\sharp^2-B_\sharp')/2
             =\tfrac{1187}{225}\chi^2-\tfrac{26}9\chi-\tfrac{223}8,\\
 F_\sharp&=\zeta''+B_\sharp\zeta'+(H_\sharp-L)\zeta .
\end{split}
\end{equation*}
As before, $B_\sharp^2-B_\sharp'-2(H_\sharp-L)=74+2L-6q_*^2$. Subtracting the integrated square from \eqref{form1} gives
\begin{equation*}
\begin{split}
 \mathfrak q_{\lambda,\kappa}
 &=\int_\R\big\{|F_\sharp|^2+
 (P_\sharp+A_{1,\sharp}\lambda+A_{2,\sharp}Z)|\zeta|^2\big\}\dd\ell_{\varrho},\\
 P_\sharp&=\mathcal J|_{L=0}-H_\sharp^2-H_\sharp''+(B_\sharp H_\sharp)',\\
 A_{1,\sharp}&=2(35-q_*^2+H_\sharp)-B_\sharp'
       =\tfrac{1924}{225}\chi^2-\tfrac{568}{45}\chi+\tfrac{49}4,\\
 A_{2,\sharp}&=A_{1,\sharp}+4-2B_\sharp
       =\tfrac{1924}{225}\chi^2-\tfrac{152}9\chi+\tfrac{93}4 .
\end{split}
\end{equation*}
The discriminants are $-105172/405$ and $-1032788/2025$. With $\chi_1=\chi-3$ direct substitution using $\chi'=4\chi/3$ gives
\begin{equation*}
\begin{split}
 P_\sharp-\tfrac{28}{25}\chi^3
 &=\tfrac{59156}{50625}\chi_1^4-\tfrac{581051}{101250}\chi_1^3
       +\tfrac{2485511}{202500}\chi_1^2-\tfrac{387269}{101250}\chi_1
       +\tfrac{3721733}{1080000}\\
 &\ge\chi_1^2(|\chi_1|-3)^2+3\chi_1^2-4|\chi_1|+3>0 .
\end{split}
\end{equation*}
Indeed, the coefficients of the even powers, including the constant, exceed $1,12,3$ in descending order, and the absolute values of the other two are less than $6,4$. The mode contribution to $\E(V)$ is $\int_\R14\chi^3|\zeta|^2\dd\ell_{\varrho}$. This proves \eqref{strongscale} at unit scale by summation and Plancherel. Scaling back gives the factor $\tau^{-1}$. The axis cutoff and the spatial limiting argument of Section~\ref{weights} apply to the same forms $\E$ and $\Q$, proving \eqref{strongscale} for our $V$.

\emph{The gain in the local mass.}
By \eqref{pathcontrol} and \eqref{strongscale}, $7Q/32\ge7E/(400\tau)$. Since $\tau'(s)=-1$, multiplication by $\tau(s)^{-7/400}$ gives
\[
 \frac d{ds}\big\{\tau(s)^{-7/400}E(s)\big\}
 \le(C_1+1)\tau(s)^{-7/400}E(s).
\]
Integrating first from $\epsilon$ to $t$ and then letting $\epsilon\downarrow0$ gives
\begin{equation*}
\begin{split}
 E(t)&\le\e^{(C_1+1)t}
          \left(\frac{\tau_t}{\tau_t+t}\right)^{7/400}E(0)\\
 &\le c_\phi c_W N F_\infty^2\e^{(C_1+1)T}
        \tau_t^{7/400}(\tau_t+t)^{(14-a)/4-7/400}.
\end{split}
\end{equation*}
The last exponent is positive. Take $\tau_t=R^4$, $0<R\le1$, and center both weights as in \eqref{Ybasic}. The power in the ball integral is now $a+7/100=9+2/25$. Since $N\le C_d\e^{c_dT}(1+F_\infty^2)$ and $U(t)=\e^{t/2}z(t)$, we can fix $M_{\rm loc}=C_d\e^{c_dT}F_\infty(1+F_\infty)$ such that
\begin{equation}\label{boundedmass}
 \sup_{0\le t\le T}\sup_{X\in\R^{15}}
 \int_{B_R^{15}(X)}|U(t,Y)|^2\dd Y
 \le M_{\rm loc}^2 R^{9+2/25},\qquad 0<R\le1 .
\end{equation}
Here and below $C_d,c_d$ may increase and depend only on $d$. We used $1+T\le\e^T$. In the original dimension the covering in Lemma~\ref{cont} gives $C_d M_{\rm loc}^2R^{d-6+2/25}$ on $B_R^d(x)$, uniformly on $[0,T]$.

\emph{The L-KS kernel at a fixed elapsed time.}
For $0<h\le1$ the cube calculation in Lemma~\ref{cont}, now with $9+2/25$ in place of $a$, gives, uniformly for $0\le\nu\le T$,
\begin{equation}\label{boundedsmooth}
\begin{split}
 |S_d(h)U(\nu)|_\infty&\le C_d M_{\rm loc} h^{-37/50},\\
 |D S_d(h)[U(\nu)^2]|_\infty&\le C_d M_{\rm loc} h^{-99/100}|U(\nu)|_\infty .
\end{split}
\end{equation}
Indeed the integral of $|U(\nu)|$ on each cube is bounded by $C M_{\rm loc} h^{(15+9+2/25)/8}$ by \eqref{boundedmass}. The two kernel factors in dimension fifteen are $h^{-15/4}$ and $h^{-16/4}$ times the summable lattice weights. The marginal identity gives \eqref{boundedsmooth} in the original dimension.

Let $0<b\le T$ and put $\mathfrak U_b=\sup_{0\le\nu\le b}|U(\nu)|_\infty$. For $0<t\le b$ and a fixed $0<\ell\le1$ take $s=\max(0,t-\ell)$. By the autonomous IE for $U$ following \eqref{ie},
\[
 U(t)=\e^{(t-s)/2}S_d(t-s)U(s)
       -\tfrac12\int_s^t\e^{(t-\nu)/2}D S_d(t-\nu)[U(\nu)^2]\dd\nu .
\]
If $t\le\ell$, the linear term is bounded by $C_d F_\infty$ by the $L^1$ kernel bound. Otherwise $t-s=\ell$ and it is bounded by $C_d M_{\rm loc}\ell^{-37/50}$. In the integral use $\e^{(t-\nu)/2}\le\e^{1/2}$ and $\int_0^\ell h^{-99/100}\dd h=100\ell^{1/100}$. Hence for a fixed $C_3\ge1$ depending only on $d$,
\[
 \mathfrak U_b\le C_3(F_\infty+M_{\rm loc}\ell^{-37/50})
                    + C_3 M_{\rm loc}\ell^{1/100}\mathfrak U_b .
\]
Take $\ell=[2C_3(1+M_{\rm loc})]^{-100}$. Absorbing the last term and using $100\cdot37/50=74$ gives
\[
 \mathfrak U_b\le C_d\big\{F_\infty+M_{\rm loc}(1+M_{\rm loc})^{74}\big\}
 \le C_d\e^{c_dT} F_\infty(1+F_\infty)^{149}.
\]
Here $1+M_{\rm loc}\le C_d\e^{c_dT}(1+F_\infty)^2$. Only finiteness of $\mathfrak U_b$ on a compact interval is used in the absorption, so this also proves continuation directly.

\emph{Uniqueness, smoothness and initial convergence.}
For two competing solutions we can truncate their measurable representatives at their common uniform bound without changing the spatial class at any time. The iterated integrals are unchanged by the $L^1$ kernel bounds. Lemma~\ref{loc} gives uniqueness on every finite interval in this class and smoothness at positive times. At zero the Burgers integral tends to zero in the uniform norm. For the linear term, testing against any $L^1$ function and using symmetry of the kernel and strong continuity on $L^1$ gives the weak-star limit $f$. Strong continuity on $\BUC$ applies when $f$ has such a representative. Conversely a uniform norm limit in $L^\infty$ of $\BUC$ functions has a $\BUC$ representative since the inclusion is isometric and $\BUC$ is complete. This completes the proof.
\end{proof}

\begin{remark}\label{boundtests}
Take $f(x)=\mathbf 1_{\{x_1>0\}}$. Every continuous bounded function has $L^\infty$ distance at least $1/2$ from $f$, by continuity across $x_1=0$. Thus the weak-star convergence in Theorem~\ref{bounded} cannot in general be replaced by convergence in the uniform norm.

For $d\ge2$ take $\xi_0$ perpendicular to $\mathbf e_d$ with $|\xi_0|^2=2$. For $f(x)=\cos(\xi_0\cdot x)$ the solution is $U(t,x)=\e^{t/2}\cos(\xi_0\cdot x)$. Indeed $D(U^2)=0$ and the multiplier of $S_d(t)$ equals one at $\pm\xi_0$. Thus even for smooth bounded initial functions exponential growth can occur. We make no assertion of optimality of the constants or of the power of the initial norm in Theorem~\ref{bounded}.
\end{remark}

Theorem~\ref{bounded} gives a second proof of global existence in Theorem~\ref{main}. For the solution of Lemma~\ref{loc} with $f\in L^{2p}$ take $0<s<T_*$ and restart the autonomous IE for $U$ with initial function $U(s)\in\BUC$. In terms of \eqref{ie} the new unknown at elapsed time $h$ is $\e^{-h/2}U(s+h)=\e^{s/2}z(s+h)$. Bounded uniqueness gives agreement on each compact common interval from $s$. If $T_*<\infty$, Theorem~\ref{bounded} gives a uniform bound up to $T_*$, contradicting Lemma~\ref{loc}. The other assertions follow as in Section~\ref{continue}. The fourteen transverse coordinates give a sufficient dimension range. No conclusion concerning blowup in higher dimensions follows from this argument.

\section{Nondecay and growth of the global KSB solutions}\label{growthproof}
We return to the original space $\Rd$. First we use only the distributional PDE, the $L^2$ continuity of $U$ and $f\in L^1\cap L^2$. We verify the $L^2$ continuity for the solutions of Theorems~\ref{main} and~\ref{bounded} at the end of the proof.

\begin{proof}[Proof of Theorem~\ref{growth}]
\emph{The Fourier transform and the axial integral.}
Write $\mathcal N(t)=|U(t)|_2^2$, $\mathsf J(T)=\int_0^T\mathcal N(s)\dd s$ and $c_{\rm F}=(2\pi)^{-d/2}$. Since
\[
 |U(t)^2-U(s)^2|_1\le\big(|U(t)|_2+|U(s)|_2\big)|U(t)-U(s)|_2,
\]
we have $U^2\in\C(\Rp;L^1)$ and $|\widehat{U(s)^2}(\xi)|\le c_{\rm F}\mathcal N(s)$. In the space-time integrals we take a jointly measurable representative, available by strong measurability in $L^2$. We first prove, for each $t\ge0$ in $L^2$ on every bounded frequency ball,
\begin{equation}\label{fourierIE}
 \e^{-t\Psi_d(\xi)}\widehat U(t,\xi)
 =\widehat f(\xi)-\frac{\ii}{2}(\mathbf e_d\cdot\xi)
       \int_0^t\e^{-s\Psi_d(\xi)}\widehat{U(s)^2}(\xi)\dd s .
\end{equation}
Spatial Schwartz tests are allowed by smooth cutoffs since $U$ and $U^2$ are locally bounded in time into $L^2$ and $L^1$, respectively. On a bounded frequency ball $\Psi_d\widehat U-\ii(\mathbf e_d\cdot\xi)\widehat{U^2}/2$ is continuous in time into $L^2$ and is the distributional time derivative of $\widehat U$ there. Spatial testing and integration give the corresponding $L^2$ increments. The integrating factor is bounded on this ball on finite time intervals. Using the $L^2$ trace at zero gives \eqref{fourierIE}. We have made no multiplication of a general tempered distribution by the exponentially increasing factor at spatial infinity in frequency space.

Now form
\[
 \e^{t/2} S_d(t)f-\tfrac12\int_0^t
      \e^{(t-s)/2}D S_d(t-s)[U(s)^2]\dd s
\]
in $L^1$. This is continuous into $L^1$ on every $[0,T]$. Indeed $|D K_h^{(d)}|_1\le C_T h^{-1/4}$, so the last $\epsilon$ units cost at most $C_T\epsilon^{3/4}\sup_{0\le s\le T}\mathcal N(s)$. On the remaining interval use $L^1$ continuity of the derivative kernel. At zero use strong continuity of $S_d$ on $L^1$. Its Fourier transform agrees on every bounded ball with $\widehat U(t)$ by \eqref{fourierIE}. Injectivity on tempered distributions gives the asserted $L^1$ continuity of $U$. The two sides of \eqref{fourierIE} are now continuous in $\xi$, so the identity holds for every $t,\xi$.

In particular the Burgers term vanishes on $\mathbf e_d^\perp$. Taking $\xi=0$ gives conservation of the integral of $U$. In the original rotated coordinates put
\[
 (\mathsf P_{\rm ax}g)(\eta')=\int_\R g(\sigma,\eta')\dd\sigma ,
                         \qquad g\in L^1(\Rd).
\]
The unitary Fourier transform in $\eta'$ is $\sqrt{2\pi}\,\widehat g(0,\xi')$ in these coordinates. Thus our L-KS kernel in one dimension less gives the exact identity
\[
 \mathsf P_{\rm ax}U(t)=\e^{t/2}S_{d-1}(t)\mathsf P_{\rm ax}f
                         \qquad\hbox{in }L^1(\R^{d-1}).
\]
In \textup{(i)} this gives $|U(t)|_1\ge c_{\rm F}^{-1}\e^{t\Psi_*}|\widehat f(\xi_*)|$. For the $L^2$ norm we need a set of positive $d$-dimensional volume.

\emph{Frequencies nearly perpendicular to the Burgers direction.}
Assume \textup{(i)}. For $\lambda_*>0$ put
\[
 \mathcal I_{\lambda_*}(t)=1+\int_0^t\e^{-\lambda_*s}\mathcal N(s)\dd s .
\]
We prove that for $\lambda_*=\Psi_*$ and $\varkappa_*=1/2$,
\begin{equation}\label{slab}
 \mathcal I_{\lambda_*}(t)\mathcal N(t)\ge
 c_1\,\frac{\e^{2\lambda_*t}}{(1+t)^{\varkappa_*}},\qquad t\ge0 .
\end{equation}
If $|\xi_*|\ne\sqrt2$, we also prove \eqref{slab} for some $\lambda_*>\Psi_*$ and $\varkappa_*=0$.

By continuity choose a neighborhood of $\xi_*$ on which $|\widehat f|\ge b_*>0$. Use the first two coordinates
\[
 q_1=\mathbf e_d\cdot\xi,\qquad q_2=|\xi|^2-|\xi_*|^2 .
\]
Complete them by the components of $\xi-\xi_*$ along an orthonormal basis of the common orthogonal complement of $\mathbf e_d$ and $\xi_*$. The absolute Jacobian at $\xi_*$ is $2\sqrt d\,|\xi_*|>0$. The inverse function theorem gives a closed box $[-\delta_*,\delta_*]^d$ about zero in these coordinates on which the local inverse has values in the chosen neighborhood and absolute Jacobian bounded below by $j_*>0$. At $d=2$ there are no further coordinates.

Choose $\epsilon_*\in\{-1,1\}$ with $\epsilon_*(|\xi_*|^2-2)\le0$. We first use the interval $0\le\epsilon_*q_2\le\delta_*/\sqrt{1+t}$. On it
\[
 \Psi_d(\xi)-\Psi_*=-\tfrac18\big[2(|\xi_*|^2-2)q_2+q_2^2\big]
                   \ge-\frac{\delta_*^2}{8(1+t)} .
\]
For the second assertion take $0<2b_0<\min(\delta_*,\bigl||\xi_*|^2-2\bigr|)$ and use instead the fixed interval $b_0\le\epsilon_*q_2\le2b_0$. The displayed difference is then at least $b_0\bigl||\xi_*|^2-2\bigr|/8$. Take $\lambda_*=\Psi_*+b_0\bigl||\xi_*|^2-2\bigr|/8$.

In either case let $\mathcal S_t$ be the image under the local inverse of the part of the box satisfying the chosen restriction on $q_2$ and $|q_1|\le\delta_1/\mathcal I_{\lambda_*}(t)$, $0<\delta_1\le\delta_*$. The remaining coordinates run over their full intervals. With $c_2=2j_*(2\delta_*)^{d-2}$ times $\delta_*$ or $b_0$, respectively, we have
\[
 |\mathcal S_t|\ge\frac{c_2\delta_1}{\mathcal I_{\lambda_*}(t)(1+t)^{\varkappa_*}},
 \qquad
 \Psi_d(\xi)\ge\lambda_*-\frac{\delta_*^2}{8(1+t)}
                       \quad(\xi\in\mathcal S_t).
\]
For $0\le s\le t$ this gives $\e^{-s\Psi_d(\xi)}\le\e^{\delta_*^2/8}\e^{-s\lambda_*}$. Thus on $\mathcal S_t$ the absolute value of the nonlinear term in \eqref{fourierIE} is at most
\[
 \frac{c_{\rm F}\delta_1\e^{\delta_*^2/8}}2
          \frac{\mathcal I_{\lambda_*}(t)-1}{\mathcal I_{\lambda_*}(t)} .
\]
Fix $\delta_1=\min\{\delta_*,b_*c_{\rm F}^{-1}\e^{-\delta_*^2/8}\}$. Then
$|\widehat U(t,\xi)|\ge(b_*/2)\e^{t\lambda_*-\delta_*^2/8}$ on $\mathcal S_t$. Plancherel's identity proves \eqref{slab} with $c_1=c_2\delta_1 b_*^2\e^{-\delta_*^2/4}/4$.

\emph{The time integral.}
From \eqref{slab},
\[
 \frac d{dt}\mathcal I_{\lambda_*}(t)^2
 =2\mathcal I_{\lambda_*}(t)\e^{-t\lambda_*}\mathcal N(t)
 \ge 2c_1\,\frac{\e^{t\lambda_*}}{(1+t)^{\varkappa_*}} .
\]
Integration on $[t-1,t]$, $t\ge1$, gives
$\e^{-t\lambda_*/2}\mathcal I_{\lambda_*}(t)\ge c_3(1+t)^{-\varkappa_*/2}$
with $c_3=(2c_1\e^{-\lambda_*})^{1/2}$. By Tonelli's theorem,
\begin{equation}\label{tonelli}
\begin{split}
 c_3\int_1^T(1+t)^{-\varkappa_*/2}\dd t
 &\le\int_0^T\e^{-t\lambda_*/2}\mathcal I_{\lambda_*}(t)\dd t\\
 &\le\frac2{\lambda_*}\left(1+
       \int_0^T\e^{-3s\lambda_*/2}\mathcal N(s)\dd s\right).
\end{split}
\end{equation}
Indeed the inner integral from $s$ to $T$ is at most $2\e^{-s\lambda_*/2}/\lambda_*$. Thus the weighted integral of $\mathcal N$ is at least $cT^{1-\varkappa_*/2}$ for large $T$. Since $\mathcal N(0)>0$ and $\mathcal N$ is continuous, decreasing $c$ gives the bound for $T\ge1$. This proves the stated divergence, including equality in the weight. The norm is positive by \eqref{slab}. If the upper exponential rate were less than $3\lambda_*/4$, then $|U(t)|_2\le\e^{(3\lambda_*/4-\epsilon)t}$ for all large $t$ and some $\epsilon>0$, contrary to \eqref{tonelli}. This proves \textup{(i)}, including strictness away from the sphere.

\emph{A necessary cancellation at the low frequencies.}
We now prove \textup{(ii)}. In either alternative $\sigma f\in L^1$. In the strip, $|\sigma f|_1\le R_0|f|_1$. Suppose that
\begin{equation}\label{slow}
 \mathsf J(T)=O(T^{d/2})\qquad(T\to\infty).
\end{equation}
We shall show that
\begin{equation}\label{necessary}
 \mathsf J(\infty)<\infty,\qquad
 \int_{\Rd}\sigma f(x)\dd x=-\tfrac{\sqrt d}{2}\mathsf J(\infty).
\end{equation}
The finiteness assertion requires care near $\xi=0$. On $0<|\xi|<2$ put
\[
 \mathsf A(\xi)=\int_0^\infty\e^{-s\Psi_d(\xi)}
                         \widehat{U(s)^2}(\xi)\dd s .
\]
By \eqref{slow}, $\int_0^\infty\e^{-cs}\mathcal N(s)\dd s<\infty$ for every $c>0$, as is seen by summing over unit intervals. Take $t_n\in[n,2n]$ with $\mathcal N(t_n)\le\mathsf J(2n)/n$. On any closed annulus $r_1\le|\xi|\le r_2$, $0<r_1<r_2<2$, let $c>0$ be the minimum of $\Psi_d$ there. By Plancherel's identity, the $L^2$ norm on this annulus of the left side of \eqref{fourierIE} at $t_n$ is at most $\e^{-cn}(\mathsf J(2n)/n)^{1/2}\to0$. The error on replacing $t_n$ by infinity in the time integral on the right is at most $c_{\rm F}\int_n^\infty\e^{-cs}\mathcal N(s)\dd s$, uniformly on the annulus. Thus $\mathsf A$ is continuous there and, by \eqref{fourierIE} and continuity,
\begin{equation}\label{cancellow}
 \widehat f(\xi)=\tfrac{\ii}2(\mathbf e_d\cdot\xi)\mathsf A(\xi),
                       \qquad 0<|\xi|<2 .
\end{equation}
Thus $\widehat f$ vanishes on $\mathbf e_d^\perp$ in this ball, including at zero by continuity and $d\ge2$. For $\xi^\perp=\xi-(\mathbf e_d\cdot\xi)\mathbf e_d/d$ we have $x\cdot(\xi-\xi^\perp)=\sigma(\mathbf e_d\cdot\xi)/\sqrt d$. Thus for $|\xi|<1/2$,
\[
 |\widehat f(\xi)-\widehat f(\xi^\perp)|
 \le c_{\rm F}\,\frac{|\mathbf e_d\cdot\xi|}{\sqrt d}\,|\sigma f|_1 .
\]
Dividing off the hyperplane and then using continuity at its nonzero points gives
$|\mathsf A(\xi)|\le 2c_{\rm F}|\sigma f|_1/\sqrt d$ throughout $0<|\xi|<1/2$. We have yet to justify passing to frequency zero in the time integral defining $\mathsf A$.

\emph{Brownian time and the sign of the low frequency integral.}
Choose a real even nonnegative $\Phi\in\C_c^\infty(B_{1/2}^d(0))$ of integral one with $\widehat\Phi\ge0$. For example, convolve a nonnegative smooth function of integral one supported in $B_{1/4}^d(0)$ with its reflection. Put $\Phi_\epsilon(\xi)=\epsilon^{-d}\Phi(\xi/\epsilon)$, $0<\epsilon\le1$. For $s,h\ge0$ write
\begin{equation*}
\begin{split}
 \mathsf k_{\epsilon,s,h}(x)
 &=c_{\rm F}\int_{\Rd}\e^{-\ii x\cdot\xi}\Phi_\epsilon(\xi)
                 \e^{-s\Psi_d(\xi)-h|\xi|^2}\dd\xi,\\
 \mathfrak b_\epsilon(s)
 &=\int_{\Rd}\Phi_\epsilon(\xi)\e^{-s\Psi_d(\xi)}
                    \widehat{U(s)^2}(\xi)\dd\xi
   =\int_{\Rd}\mathsf k_{\epsilon,s,0}(x)U(s,x)^2\dd x .
\end{split}
\end{equation*}
These integrals are real by symmetry. The last equality follows by Fubini at fixed $s$. With the inner BM $B_1$ of Section~\ref{ibt} let $\mathfrak T_s=s+B_1(s)$. Since $B_1(s)$ has variance $s$,
\begin{equation}\label{realclock}
\begin{split}
 \mathbb E\left[\e^{-\mathfrak T_s|\xi|^2/2}\right]
 &=\e^{-s|\xi|^2/2}\mathbb E\left[\e^{-B_1(s)|\xi|^2/2}\right]\\
 &=\e^{-s|\xi|^2/2+s|\xi|^4/8}=\e^{-s\Psi_d(\xi)} .
\end{split}
\end{equation}
Here we average at a signed Brownian time with drift. In Section~\ref{ibt} the BTBM time is $|B_1(s)|$ and our L-KS kernel is obtained by averaging the angled Schr\"odinger propagator. In \eqref{realclock} we need the reciprocal of the linear multiplier for $U$ and use it only after localization in frequency.

Let us write $\mathsf k_{\epsilon,s,h}$ explicitly in terms of the complex-valued outer process of Section~\ref{ibt}. Since $\Phi_\epsilon$ has compact support, its Fourier transform has the entire extension
\[
 \widehat{\Phi_\epsilon}(y)=c_{\rm F}\int_{\Rd}
       \e^{-\ii\xi\cdot y}\Phi_\epsilon(\xi)\dd\xi,\qquad y\in\mathbb C^d .
\]
Indeed, on each compact subset of $\mathbb C^d$ we may differentiate under the integral to all orders. For $s,h\ge0$ we claim that
\[
 \mathsf k_{\epsilon,s,h}(x)
   =\mathbb E\left[\widehat{\Phi_\epsilon}
           \big(\mathsf Z^x(\mathfrak T_s+2h)\big)\right].
\]
In particular, at $h=0$ the outer process is evaluated at the inner signed Brownian time with drift $\mathfrak T_s$ itself.

To justify the interchange of the expectation and the Fourier integral, put $t_{s,h}=\mathfrak T_s+2h$. On the support of $\Phi_\epsilon$ we have $|\xi|^2/2\le1/8$. By the absolute moment identity of Section~\ref{ibt}, conditional on $\mathfrak T_s$,
\begin{equation*}
\begin{split}
 \mathbb E_{\mathsf X}\left|\e^{-\ii\xi\cdot\mathsf Z^x(t_{s,h})}\right|
 &=\e^{(t_{s,h})_-|\xi|^2/2}\\
 &\le\mathbf1_{\{\mathfrak T_s\ge0\}}
       +\mathbf1_{\{\mathfrak T_s<0\}}\e^{-\mathfrak T_s}.
\end{split}
\end{equation*}
This includes $\mathfrak T_s<0\le t_{s,h}$. Since $\int\Phi_\epsilon=1$ and $\mathbb E[\e^{-\mathfrak T_s}]=\e^{-s/2}$, the integral of the expected absolute value, including $c_{\rm F}$, is at most $c_{\rm F}(1+\e^{-s/2})$. Thus Fubini's theorem applies. Taking the two expectations in succession gives
\begin{equation*}
\begin{split}
 \mathbb E\left[\widehat{\Phi_\epsilon}\big(\mathsf Z^x(t_{s,h})\big)\right]
 &=c_{\rm F}\int_{\Rd}\e^{-\ii x\cdot\xi}\Phi_\epsilon(\xi)
             \e^{-h|\xi|^2}\mathbb E\left[\e^{-\mathfrak T_s|\xi|^2/2}\right]\dd\xi\\
 &=\mathsf k_{\epsilon,s,h}(x)
\end{split}
\end{equation*}
by \eqref{realclock}. Only the test function $\widehat{\Phi_\epsilon}$ is evaluated at a complex argument. We require no analytic extension of $f$ or $U$.

After averaging over $\mathsf X^0$ we have, by \eqref{realclock},
\begin{equation*}
\begin{split}
 &c_{\rm F}\int_{\Rd}\Phi_\epsilon(\xi)
 \mathbb E\left|\mathbb E_{\mathsf X}\left[
     \e^{-\ii\xi\cdot\mathsf Z^x(t_{s,h})}\right]\right|\dd\xi\\
 &\qquad=c_{\rm F}\int_{\Rd}\Phi_\epsilon(\xi)
                 \e^{-s\Psi_d(\xi)-h|\xi|^2}\dd\xi\le c_{\rm F},
\end{split}
\end{equation*}
since $\Psi_d\ge0$ on the support of $\Phi_\epsilon$. Here we take the absolute value \emph{after} averaging over the outer BM. When $\mathfrak T_s\ge0$ the inner Fourier integral equals $\mathsf P_{\mathfrak T_s+2h}\widehat{\Phi_\epsilon}(x)$, where $\mathsf P_t=\e^{t\Delta_d/2}$ as in Section~\ref{ibt}. It is nonnegative. When $\mathfrak T_s<0$ we keep the integral in frequency. Since $|\xi|^2/2\le1/8$ on the support,
\[
 \mathbb E\left[\mathbf1_{\{\mathfrak T_s<0\}}
         \e^{-\mathfrak T_s|\xi|^2/2-h|\xi|^2}\right]
 \le\mathbb E\left[\e^{-\mathfrak T_s}\right]=\e^{-s/2}.
\]
Let $\mathsf E_s=\{|B_1(s)|\le s/2\}$ and set
\[
 \mathsf q_{\epsilon,s}(x)=
 \int_{\mathsf E_s}\mathsf P_{\mathfrak T_s}\widehat{\Phi_\epsilon}(x)\dd\mathbb P .
\]
Thus $s/2\le\mathfrak T_s\le3s/2$ on $\mathsf E_s$. Since $\int\Phi_\epsilon=1$,
\begin{equation}\label{nearpositive}
 0\le\mathsf q_{\epsilon,s}(x)\le\mathsf k_{\epsilon,s,0}(x)+c_{\rm F}\e^{-s/2},
 \qquad \mathfrak b_\epsilon(s)\ge-c_{\rm F}\e^{-s/2}\mathcal N(s) .
\end{equation}
We also need an upper bound for $h\ge0$. On $\mathsf E_s^c\cap\{\mathfrak T_s\ge0\}$ the heat average is bounded by $|\widehat{\Phi_\epsilon}|_\infty\le c_{\rm F}$. Since $\mathbb P(\mathsf E_s^c)\le2\e^{-s/8}$, the two estimates give
\begin{equation}\label{clockupper}
 |\mathsf k_{\epsilon,s,h}(x)|\le
 \int_{\mathsf E_s}\mathsf P_{\mathfrak T_s+2h}\widehat{\Phi_\epsilon}(x)\dd\mathbb P
      +3c_{\rm F}\e^{-s/8}.
\end{equation}

\emph{Removal of the low frequency cutoff.}
Our aim is to integrate $\mathfrak b_\epsilon$ in $s$ with an upper bound independent of $\epsilon$. Direct absolute integration down to frequency zero is not justified by \eqref{slow}. For ${\mathfrak h}\ge1$ first insert $1-\e^{-{\mathfrak h}|\xi|^2}$ and put
\[
 \mathsf D_\epsilon({\mathfrak h})=\int_{\Rd}\Phi_\epsilon(\xi)
              (1-\e^{-{\mathfrak h}|\xi|^2})\mathsf A(\xi)\dd\xi ,
\]
where $\mathsf A$ is used only on the punctured support. The preceding bound on $\mathsf A$ gives $|\mathsf D_\epsilon({\mathfrak h})|\le2c_{\rm F}|\sigma f|_1/\sqrt d$.

Let us detail the two Gaussian estimates used in removing the cutoff. On the support of $\Phi_\epsilon$ we have $|\xi|\le\epsilon/2\le1/2$, whence
\[
 \Psi_d(\xi)=|\xi|^2\left(\frac12-\frac{|\xi|^2}{8}\right)
                 \ge\frac{15}{32}|\xi|^2.
\]
Thus, for $s\ge0$,
\[
 \int_{\Rd}\Phi_\epsilon(\xi)\e^{-s\Psi_d(\xi)-\mathfrak h|\xi|^2}\dd\xi
 \le|\Phi_\epsilon|_\infty\int_{\Rd}\e^{-\mathfrak h|\xi|^2}\dd\xi
 =|\Phi_\epsilon|_\infty\pi^{d/2}\mathfrak h^{-d/2}.
\]
For the second estimate use $0\le1-\e^{-\mathfrak h|\xi|^2}\le\mathfrak h|\xi|^2$ and put $y=\sqrt s\,\xi$. For $s>0$ we get
\begin{equation*}
\begin{split}
 \mathsf I_\epsilon(s,\mathfrak h)
 &:=\int_{\Rd}\Phi_\epsilon(\xi)\e^{-s\Psi_d(\xi)}
                  (1-\e^{-\mathfrak h|\xi|^2})\dd\xi\\
 &\le|\Phi_\epsilon|_\infty\mathfrak h
       \int_{\Rd}|\xi|^2\e^{-15s|\xi|^2/32}\dd\xi\\
 &=|\Phi_\epsilon|_\infty\mathfrak h\,s^{-1-d/2}
       \int_{\Rd}|y|^2\e^{-15|y|^2/32}\dd y
 \le C_\epsilon\mathfrak h\,s^{-1-d/2}.
\end{split}
\end{equation*}
Here and below $C_\epsilon$ is independent of $s$ and $\mathfrak h$. To see why we need the factor $\mathfrak h$, take $\Phi$ to be the convolution above, so that $\Phi_\epsilon(0)>0$, and put $\mathfrak h=s$. The same change of variables gives
\begin{equation*}
\begin{split}
 \lim_{s\to\infty}s^{d/2}\mathsf I_\epsilon(s,s)
 &=\Phi_\epsilon(0)\int_{\Rd}\e^{-|y|^2/2}(1-\e^{-|y|^2})\dd y>0 .
\end{split}
\end{equation*}
Indeed, $s\Psi_d(y/\sqrt s)=|y|^2/2-|y|^4/(8s)$ and the transformed integrand is dominated by $|\Phi_\epsilon|_\infty\e^{-15|y|^2/32}$. A bound $C_\epsilon s^{-1-d/2}$ uniform in $\mathfrak h$ would give zero in the last limit.

By continuity we may take $\mathsf J(T)\le CT^{d/2}$ for all $T\ge1$ in \eqref{slow}. Thus, for $s_{\rm tail}\ge1$,
\begin{equation*}
\begin{split}
 \int_{s_{\rm tail}}^\infty s^{-1-d/2}\mathcal N(s)\dd s
 &\le\sum_{j=0}^\infty(2^js_{\rm tail})^{-1-d/2}
                         \mathsf J(2^{j+1}s_{\rm tail})\\
 &\le\frac{C2^{d/2}}{s_{\rm tail}}\sum_{j=0}^\infty 2^{-j}
 \le\frac{C'}{s_{\rm tail}} .
\end{split}
\end{equation*}
Since $|\widehat{U(s)^2}|\le c_{\rm F}\mathcal N(s)$, the second Gaussian estimate and this last bound with $s_{\rm tail}=1$ give absolute integrability on $[1,\infty)$ for each fixed $\mathfrak h$. On $[0,1]$ use $\mathsf I_\epsilon(s,\mathfrak h)\le1$ and $\mathsf J(1)<\infty$. Thus Fubini's theorem applies with the inserted factor. Splitting at $\mathfrak h$ yields
\begin{equation}\label{cutdifference}
\begin{split}
 \mathsf D_\epsilon({\mathfrak h})-\int_0^{\mathfrak h}\mathfrak b_\epsilon(s)\dd s
 &=-\int_0^{\mathfrak h}\!\int_{\Rd}\mathsf k_{\epsilon,s,{\mathfrak h}}(x)U(s,x)^2\dd x\dd s\\
 &\quad+\int_{\mathfrak h}^\infty\!\int_{\Rd}
     (\mathsf k_{\epsilon,s,0}-\mathsf k_{\epsilon,s,{\mathfrak h}})(x)U(s,x)^2\dd x\dd s .
\end{split}
\end{equation}
On $s\ge {\mathfrak h}$ we keep the two kernels together in estimating their difference. By the two Gaussian estimates the sum of the absolute values of the two integrals on the right is at most
\[
 C_\epsilon\left\{{\mathfrak h}^{-d/2}\mathsf J({\mathfrak h})
              +{\mathfrak h}\int_{\mathfrak h}^\infty s^{-1-d/2}\mathcal N(s)\dd s\right\}
 \le C'_\epsilon .
\]
Indeed, $\mathfrak h^{-d/2}\mathsf J(\mathfrak h)\le C$ by \eqref{slow}, and taking $s_{\rm tail}=\mathfrak h$ in the dyadic estimate gives
\[
 \mathfrak h\int_{\mathfrak h}^\infty s^{-1-d/2}\mathcal N(s)\dd s
 \le\mathfrak h\,\frac{C}{\mathfrak h}=C .
\]
Thus, for each fixed $\epsilon$, the bound on $\mathsf D_\epsilon(\mathfrak h)$ and \eqref{cutdifference} give an upper bound on $\int_0^{\mathfrak h}\mathfrak b_\epsilon(s)\dd s$ independent of $\mathfrak h$. By \eqref{nearpositive} the negative part of $\mathfrak b_\epsilon$ is bounded by $c_{\rm F}\e^{-s/2}\mathcal N(s)$, integrable by \eqref{slow}. Adding its integral over $[0,\mathfrak h]$ gives the same uniform boundedness for the integrals of the positive part. Hence $\mathfrak b_\epsilon\in L^1(\Rp)$. By the first inequality in \eqref{nearpositive},
\[
 \int_0^\infty\!\int_{\Rd}\mathsf q_{\epsilon,s}(x)U(s,x)^2\dd x\dd s
 \le\int_0^\infty\big(\mathfrak b_\epsilon(s)
                  +c_{\rm F}\e^{-s/2}\mathcal N(s)\big)\dd s<\infty .
\]

\emph{Two applications of H\"older's inequality at Brownian time.}
We next show that the right side of \eqref{cutdifference} tends to zero for each fixed $\epsilon$. Let $L_0>1$ and $\mathfrak h\ge L_0$. For $s\le\mathfrak h/L_0$ use the first Gaussian estimate, and for $s\ge L_0\mathfrak h$ use the second one with $s_{\rm tail}=L_0\mathfrak h$ in the dyadic estimate. The respective absolute values are bounded by
\begin{equation*}
\begin{split}
 C_\epsilon\mathfrak h^{-d/2}\mathsf J(\mathfrak h/L_0)
 &\le C'_\epsilon\mathfrak h^{-d/2}(\mathfrak h/L_0)^{d/2}
  =C'_\epsilon L_0^{-d/2},\\
 C_\epsilon\mathfrak h\int_{L_0\mathfrak h}^\infty
         s^{-1-d/2}\mathcal N(s)\dd s
 &\le C'_\epsilon\frac{\mathfrak h}{L_0\mathfrak h}
  =C'_\epsilon L_0^{-1}.
\end{split}
\end{equation*}
Here $C'_\epsilon$ is independent of both $\mathfrak h$ and $L_0$.
For $s\in I_{\mathfrak h,L_0}=[\mathfrak h/L_0,L_0\mathfrak h]$ and $h\in\{0,\mathfrak h\}$ put ${\alpha_{\rm ht}}=(1+4L_0)^{-1}$. On $\mathsf E_s$, $\mathfrak T_s\ge s/2$ and $h\le L_0s$, so ${\alpha_{\rm ht}}\le\rho_h:=\mathfrak T_s/(\mathfrak T_s+2h)\le1$. Hence
\begin{equation}\label{heatcomparison}
\begin{split}
 \frac{K^{\mathrm{BM}^d}_{\mathfrak T_s+2h;x,y}}{(K^{\mathrm{BM}^d}_{\mathfrak T_s;x,y})^{\alpha_{\rm ht}}}
 &=(2\pi \mathfrak T_s)^{-d(1-{\alpha_{\rm ht}})/2}\rho_h^{d/2}
       \exp\left\{-\frac{(\rho_h-{\alpha_{\rm ht}})|x-y|^2}{2\mathfrak T_s}\right\}\\
 &\le(\pi s)^{-d(1-{\alpha_{\rm ht}})/2}.
\end{split}
\end{equation}
Use H\"older with exponents $1/{\alpha_{\rm ht}}$, $1/(1-{\alpha_{\rm ht}})$ on $\mathsf E_s\times\Rd$ for $\widehat{\Phi_\epsilon}(y)\dd\mathbb P\dd y$, a positive measure of mass at most $|\widehat{\Phi_\epsilon}|_1<\infty$. By \eqref{clockupper} and \eqref{heatcomparison},
\[
 |\mathsf k_{\epsilon,s,h}(x)|\le C_{\epsilon,L_0}
       s^{-d(1-{\alpha_{\rm ht}})/2}\mathsf q_{\epsilon,s}(x)^{\alpha_{\rm ht}}
       +3c_{\rm F}\e^{-s/8}.
\]
Apply H\"older's inequality once more, this time with respect to $U(s,x)^2\dd x\dd s$, to get
\begin{equation*}
\begin{split}
 &\int_{I_{{\mathfrak h},L_0}}\!\!\int_{\Rd}s^{-d(1-{\alpha_{\rm ht}})/2}
         \mathsf q_{\epsilon,s}(x)^{\alpha_{\rm ht}} U(s,x)^2\dd x\dd s\\
 &\quad\le
 \left(\int_{I_{{\mathfrak h},L_0}}\!\!\int_{\Rd}\mathsf q_{\epsilon,s}(x)
             U(s,x)^2\dd x\dd s\right)^{\alpha_{\rm ht}}
 \left(({\mathfrak h}/L_0)^{-d/2}\mathsf J(L_0{\mathfrak h})\right)^{1-{\alpha_{\rm ht}}}.
\end{split}
\end{equation*}
Let us make explicit the order of the limits. Fix $\epsilon$ and $L_0$ and first let $\mathfrak h\to\infty$. Since $\mathfrak h/L_0\to\infty$ and $\alpha_{\rm ht}>0$ is fixed, the first factor tends to zero by the integrability of $\mathsf q_{\epsilon,s}(x)U(s,x)^2$ just proved. For the second factor, \eqref{slow} gives
\[
 (\mathfrak h/L_0)^{-d/2}\mathsf J(L_0\mathfrak h)
 \le C(\mathfrak h/L_0)^{-d/2}(L_0\mathfrak h)^{d/2}=CL_0^d .
\]
Also $\int_{\mathfrak h/L_0}^\infty\e^{-s/8}\mathcal N(s)\dd s\to0$. Thus both middle portions tend to zero. We need no uniformity in $L_0$ here. By the estimates on the two remaining portions,
\[
 \limsup_{\mathfrak h\to\infty}
 \left|\mathsf D_\epsilon(\mathfrak h)-
       \int_0^{\mathfrak h}\mathfrak b_\epsilon(s)\dd s\right|
 \le C'_\epsilon\left(L_0^{-d/2}+L_0^{-1}\right).
\]
Now let $L_0\to\infty$, still keeping $\epsilon$ fixed. Since $\mathfrak b_\epsilon\in L^1(\Rp)$, we get
\[
 \left|\int_0^\infty\mathfrak b_\epsilon(s)\dd s\right|
   =\lim_{\mathfrak h\to\infty}|\mathsf D_\epsilon(\mathfrak h)|
   \le 2c_{\rm F}|\sigma f|_1/\sqrt d .
\]
The last bound is independent of $\epsilon$. Only now do we let $\epsilon\downarrow0$. At each $s$, $\mathfrak b_\epsilon(s)\to c_{\rm F}\mathcal N(s)$ by continuity at frequency zero. By \eqref{nearpositive} we may apply Fatou's lemma to the nonnegative functions $\mathfrak b_\epsilon(s)+c_{\rm F}\e^{-s/2}\mathcal N(s)$. Subtracting the finite integral of the common second term gives
\[
 c_{\rm F}\mathsf J(\infty)
 \le\liminf_{\epsilon\downarrow0}\int_0^\infty\mathfrak b_\epsilon(s)\dd s
 \le 2c_{\rm F}|\sigma f|_1/\sqrt d .
\]
Thus $\mathsf J(\infty)\le 2|\sigma f|_1/\sqrt d<\infty$.

\emph{The first moment and the strip.}
Put $\mathbf v_d=\mathbf e_d/\sqrt d$, so that $\sigma=\mathbf v_d\cdot x$. We now have $\mathsf A(\xi)\to c_{\rm F}\mathsf J(\infty)$ at zero by dominated convergence with majorant $c_{\rm F}\mathcal N(s)$ for $0<|\xi|<1/2$. Divide \eqref{cancellow} at $\xi=\varpi\mathbf v_d$ by $\varpi$ and let $\varpi\downarrow0$. Since $\widehat f(0)=0$ and $|(\e^{-\ii\varpi\sigma}-1)/\varpi|\le|\sigma|$, dominated convergence on the initial function side gives
\[
 -\ii c_{\rm F}\int_{\Rd}\sigma f(x)\dd x
   =\tfrac{\ii\sqrt d}{2}c_{\rm F}\mathsf J(\infty) .
\]
This proves \eqref{necessary}. Since $f\ne0$ and $U$ is continuous into $L^2$, the right side of the moment identity in \eqref{necessary} is strictly negative. This excludes the second alternative of \textup{(ii)} under \eqref{slow}.

Suppose next that $f$ vanishes for $|\sigma|>R_0$. We use \eqref{cancellow} on the same line to obtain all the odd axial moments without assuming any spatial moments of $U$. At $\xi=\varpi\mathbf v_d$, $0<\varpi\le1$, the imaginary part of the left side in \eqref{cancellow} is $-c_{\rm F}\int_{\Rd}\sin(\varpi\sigma)f(x)\dd x$. That of the right side is $(\sqrt d\,\varpi/2)\re\mathsf A(\varpi\mathbf v_d)$. Thus with $u=\varpi^2$, $0<u\le1$, we get
\begin{equation}\label{axmom}
\begin{split}
 &\int_0^\infty\!\int_{\Rd}
        \e^{-su/2+su^2/8}\cos(\sqrt u\,\sigma)\,U(s,x)^2\dd x\dd s\\
 &\qquad=-\frac2{\sqrt d}\int_{\Rd}
           \frac{\sin(\sqrt u\,\sigma)}{\sqrt u}f(x)\dd x
         =\sum_{k=0}^\infty(-1)^k d_k u^k,\qquad
 d_k=-\frac{2\int_{\Rd}\sigma^{2k+1}f(x)\dd x}{\sqrt d\,(2k+1)!}.
\end{split}
\end{equation}
The sum of the absolute values of the terms of the sine series after division by $\sqrt u$ is at most $\sinh R_0$ on the strip. This justifies termwise integration against $f$. For the integrand on the left put
\[
 p_k(s,\sigma)=
 \sum_{j+\ell+2m=k}
 \frac{\sigma^{2j}(s/2)^\ell(s/8)^m}{(2j)!\,\ell!\,m!},
 \qquad j,\ell,m\ge0 .
\]
For each integer $k\ge1$ we claim
\begin{equation}\label{alternating}
 0\le(-1)^k\left[\e^{-su/2+su^2/8}\cos(\sqrt u\,\sigma)
              -\sum_{j=0}^{k-1}(-1)^jp_j(s,\sigma)u^j\right]
           \le p_k(s,\sigma)u^k .
\end{equation}
Here is a verification of both signs, including for arbitrarily large $|\sigma|$. Let $\mathsf R_k[g](u)$ denote $g(u)$ minus its Taylor polynomial of degree $k-1$ at zero. Put
\[
 a_s(u)=\e^{-su/2+su^2/8},\qquad b_\sigma(u)=\cos(\sqrt u\,\sigma).
\]
The coefficient of $u^k$ in $a_s b_\sigma$ is $(-1)^kp_k$ since $j+\ell+2m=k$. For $0\le u\le1$,
\[
 a_s(u-v)=a_s(u)\exp\{s(1/2-u/4)v+sv^2/8\}
\]
has nonnegative coefficients in $v$. Thus $(-1)^j a_s^{(j)}(u)\ge0$ for every $j$, and Taylor's formula with integral remainder gives $(-1)^k\mathsf R_k[a_s](u)\ge0$.

Write $\mathsf C_k(y)=\cos y-\sum_{j=0}^{k-1}(-1)^jy^{2j}/(2j)!$. We have $\mathsf C_1(y)\le0$ and, for $k\ge2$, $\mathsf C_k''=-\mathsf C_{k-1}$, $\mathsf C_k(0)=\mathsf C_k'(0)=0$. Integrating twice on $[0,|y|]$ and using evenness proves $(-1)^k \mathsf C_k(y)\ge0$ for all $y\in\R$. Hence $(-1)^k\mathsf R_k[b_\sigma](u)\ge0$. Now
\[
 \mathsf R_k[a_sb_\sigma](u)=a_s(u)\mathsf R_k[b_\sigma](u)
    +\sum_{j=0}^{k-1}\frac{(-1)^j\sigma^{2j}u^j}{(2j)!}\mathsf R_{k-j}[a_s](u).
\]
Multiplication by $(-1)^k$ makes every term nonnegative. The same conclusion at $k+1$ gives the upper bound in \eqref{alternating}, since
\[
 (-1)^k \mathsf R_k[a_sb_\sigma](u)+(-1)^{k+1}\mathsf R_{k+1}[a_sb_\sigma](u)
      =p_k(s,\sigma)u^k .
\]

\emph{Obtaining the moments before using them.}
Let $\dd\mu_U=U(s,x)^2\dd x\dd s$ on $\Rp\times\Rd$. We claim that
\[
 \int_{\Rp\times\Rd}p_k(s,\sigma)\dd\mu_U=d_k,\qquad k=0,1,\ldots .
\]
For $k=0$ this is \eqref{necessary}. Suppose the identities hold up to $k-1$. For each fixed $0<u\le1$, $a_s(u)b_\sigma(u)$ is bounded by one in absolute value and each of the first $k$ terms of its expansion is integrable by the induction hypothesis. Thus by \eqref{axmom},
\begin{equation*}
\begin{split}
 \int_{\Rp\times\Rd}\frac{(-1)^k \mathsf R_k[a_sb_\sigma](u)}{u^k}\dd\mu_U
 &=\frac{(-1)^k}{u^k}
      \left(\sum_{j=0}^\infty(-1)^jd_j u^j-\sum_{j=0}^{k-1}(-1)^jd_j u^j\right)\\
 &\longrightarrow d_k\qquad (u\downarrow0).
\end{split}
\end{equation*}
The integrand on the left is nonnegative and tends pointwise to $p_k$. Fatou's lemma gives $\int p_k\dd\mu_U\le d_k<\infty$. With this integrability established, the upper bound in \eqref{alternating} permits dominated convergence and gives equality. In particular, the term $j=m=0$ in $p_k$ gives
\[
 \int_0^\infty\frac{(s/2)^k}{k!}\mathcal N(s)\dd s
 \le d_k\le \frac{2R_0^{2k+1}|f|_1}{\sqrt d\,(2k+1)!}.
\]
Since $\mathcal N(0)>0$ and $\mathcal N$ is continuous, choose $0<s_1<s_2$ with $\int_{s_1}^{s_2}\mathcal N(s)\dd s>0$. For every $k$,
\[
 0<\int_{s_1}^{s_2}\mathcal N(s)\dd s
 \le \frac{2R_0|f|_1}{\sqrt d}
          \left(\frac{2R_0^2}{s_1}\right)^k\frac{k!}{(2k+1)!}.
\]
The ratio of consecutive upper bounds is $R_0^2/[s_1(2k+3)]\to0$, a contradiction. Thus \eqref{slow} fails under either alternative in \textup{(ii)}, proving the first assertion. A finite second upper limit would imply $\mathcal N(t)=O(t^{d/2-1})$ at infinity and hence \eqref{slow}. In particular at $d=2$ boundedness of $|U(t)|_2$ would give $\mathsf J(T)=O(T)$. This proves \textup{(ii)}.

\begin{remark}\label{cutofflimits}
The following three counterexamples illustrate the role of Brownian time in the proof of Theorem~\ref{growth}\textup{(ii)} and the importance of the order of the limits. They concern the estimates alone. We make no assertion that they arise from solutions of \eqref{ks}.

\smallskip\noindent\textup{(i)}
The tail bound following \eqref{cutdifference} need not tend to zero under \eqref{slow} alone. Indeed, take $n_*(s)=s^{d/2-1}$ for $s>0$ and extend it by continuity at zero. Then
\begin{equation*}
\begin{split}
 \int_0^T n_*(s)\dd s&=\frac2d T^{d/2},\\
 \mathfrak h\int_{\mathfrak h}^\infty s^{-1-d/2}n_*(s)\dd s
 &=\mathfrak h\int_{\mathfrak h}^\infty\frac{\dd s}{s^2}=1 .
\end{split}
\end{equation*}
Estimating the two kernels separately by $C_\epsilon s^{-d/2}$ would even give the divergent integral $\int_{\mathfrak h}^\infty\dd s/s$. We kept their difference in \eqref{cutdifference} and used Brownian time on $I_{\mathfrak h,L_0}$.

\smallskip\noindent\textup{(ii)}
In our second application of H\"older's inequality following \eqref{heatcomparison} we first let $\mathfrak h\to\infty$ with $L_0$ fixed. To see the importance of this, take the integrable function $\mathbf1_{[1,\infty)}(s)s^{-2}$ and put $L_0=\log\mathfrak h$ for large $\mathfrak h$. Although its integral over $I_{\mathfrak h,L_0}$ tends to zero, we have
\[
 \left(\int_{\mathfrak h/L_0}^{L_0\mathfrak h}\frac{\dd s}{s^2}\right)^{1/(1+4L_0)}
 =\left(\frac{L_0-L_0^{-1}}{\mathfrak h}\right)^{1/(1+4L_0)}
 \longrightarrow \e^{-1/4}.
\]
Indeed, the logarithm of the middle expression is
$[\log(L_0-L_0^{-1})-L_0]/(1+4L_0)$.

\smallskip\noindent\textup{(iii)}
The boundedness of $\mathsf A$ on $0<|\xi|<1/2$ alone does not allow us to interchange the limits in $\mathfrak h$ and $\epsilon$. Since $|\xi|\le\epsilon/2$ on the support of $\Phi_\epsilon$,
\[
 |\mathsf D_\epsilon(\mathfrak h)|
 \le\frac{2c_{\rm F}|\sigma f|_1}{\sqrt d}\min\{1,\mathfrak h\epsilon^2/4\}.
\]
Thus $\mathsf D_\epsilon(\mathfrak h)\to0$ as $\epsilon\downarrow0$ for each fixed $\mathfrak h$. Replacing $\mathsf A$ by $1$ in the definition of $\mathsf D_\epsilon$ and changing variables, we get
\[
 \mathsf D_\epsilon^{(1)}(\mathfrak h)
 =\int_{\Rd}\Phi(\xi)(1-\e^{-\mathfrak h\epsilon^2|\xi|^2})\dd\xi .
\]
By dominated convergence and $\int_{\Rd}\Phi(\xi)\dd\xi=1$,
\begin{equation*}
\begin{split}
 \lim_{\epsilon\downarrow0}\lim_{\mathfrak h\to\infty}
       \mathsf D_\epsilon^{(1)}(\mathfrak h)&=1,\\
 \lim_{\mathfrak h\to\infty}\lim_{\epsilon\downarrow0}
       \mathsf D_\epsilon^{(1)}(\mathfrak h)&=0 .
\end{split}
\end{equation*}
\end{remark}

\emph{Continuity into $L^2$ for the two global solutions.}
For $2\le d\le15$, $f\in L^1$ in addition to the hypotheses of either theorem gives $f\in L^2$ by interpolation. For $d>6$ we cannot use Theorem~\ref{main} with $p=1$.

Fix $0<T<\infty$ and keep one factor of $z^2$ fixed at the given solution $z=\e^{-t/2}U$. Consider the linear IE
\begin{equation}\label{freeze}
 w_2(t)=S_d(t)f-\tfrac12\int_0^t\e^{s/2}D S_d(t-s)[z(s)w_2(s)]\dd s .
\end{equation}
In Theorem~\ref{main} let $r=2p$. For $j=2,r$ the norm of the integral in $L^j$ at $0<t\le h\le T$, including its coefficient, is bounded by
\begin{equation*}
\begin{split}
 C_T\sup_{0\le s\le t}|w_2(s)|_j\sup_{0<s\le t}\big(s^{3/4}|z(s)|_\infty\big)
 \int_0^t(t-s)^{-1/4}s^{-3/4}\dd s .
\end{split}
\end{equation*}
Indeed use \eqref{young} and $|z(s)w_2(s)|_j\le |z(s)|_\infty|w_2(s)|_j$. The integral is $\mathrm{Beta}(3/4,1/4)=\pi\sqrt2$, independent of $t$. The second supremum tends to zero as $t\downarrow0$ since $d/(4r)\le3/4$ and Lemma~\ref{loc} gives $s^{d/(4r)}|z(s)|_\infty\to0$. This proves continuity at zero even at $d=3r$. For positive times split off a short terminal interval as in Lemma~\ref{loc}. The integrals in the two spaces agree by spatial testing, and the sum of the two norm bounds gives Bochner integrability in the intersection. For small $h$ solve \eqref{freeze} by contraction in $\C([0,h];L^2\cap L^r)$ with the sum norm in space. Uniqueness for \eqref{freeze} in $\C([0,h];L^r)$ gives $w_2=z$.

In Theorem~\ref{bounded} use continuous $L^2$ paths on $[0,h]$ that are bounded and continuous into $\BUC$ on $(0,h]$, with the sum of the two supremum norms. This space is complete by spatial testing on positive times. The linear term belongs to it, and the integral operator has norm at most $C_T h^{3/4}\sup_{0<s\le T}|z(s)|_\infty$ in each norm. Contraction followed by uniqueness in the uniform norm identifies $w_2$ with $z$. We impose no uniform trace at zero. In both cases the coefficient is bounded on $[h,T]$. Restarting and subdividing gives $U\in\C([0,T];L^2)$.

\emph{Growth at the sphere $|\xi|=\sqrt2$.}
On compact positive-time intervals the spatial differentiation argument of Lemma~\ref{loc} applies in $L^2$. At each order put the differentiated factor in $L^2$ and the other factor in $L^\infty$ in each term of the product rule. In gaining one more derivative the kernel with two derivatives costs only $C_T(t-s)^{-1/2}$. Restarting a little earlier at each of four successive orders gives continuity into $H^4$ there. Equation~\eqref{zpde} now gives continuous differentiability into $L^2$. Since $z$ is bounded and $z,\nabla z\in L^2$, we have $z^3\in W^{1,1}(\Rd)$ and $\int_{\Rd}D(z^3)\dd x=0$ by spatial cutoffs. Pairing \eqref{zpde} with $2z$ gives
\begin{equation*}
\begin{split}
 \frac d{dt}|z(t)|_2^2
 &=-\tfrac14|(\Delta_d+2)z(t)|_2^2
    -\tfrac23\e^{t/2}\int_{\Rd} D(z(t)^3)\dd x\\
 &=-\tfrac14|(\Delta_d+2)z(t)|_2^2 .
\end{split}
\end{equation*}
Integrating from a positive time to $t$ and letting the lower limit decrease to zero proves \eqref{ordinary} by continuity and monotone convergence. In particular $\mathcal N(t)\le\e^t|f|_2^2$.

If $|\xi_*|=\sqrt2$ in \textup{(i)}, then $\Psi_*=1/2$. Hence
\[
 \mathcal I_{1/2}(t)\le 1+|f|_2^2\int_0^t\e^{s/2}\dd s
                   \le(1+2|f|_2^2)\e^{t/2}.
\]
The lower bound follows from \eqref{slab} by taking square roots. In fact
\begin{equation}\label{shelllimit}
 \lim_{t\to\infty}(1+t)^{1/4}\e^{-t/4}|U(t)|_2=\infty .
\end{equation}
Indeed, $|z(t)|_2^2$ decreases to a limit. A positive limit gives \eqref{shelllimit} immediately. For a zero limit, splitting the integral at $t/2$ gives
\[
 \e^{-t/2}\mathcal I_{1/2}(t)=\e^{-t/2}
       +\int_0^t\e^{-(t-s)/2}|z(s)|_2^2\dd s\longrightarrow0 .
\]
Now use \eqref{slab} again.

\emph{All exponential moments in the Burgers direction.}
Let us first go back to the general distributional solution of Theorem~\ref{growth}. Suppose $f\ne0$, \eqref{slow} holds and
\begin{equation}\label{axialcondition}
 \int_{\Rd}\e^{\lambda_{\rm ax}|\sigma|}|f(x)|\dd x<\infty
                   \qquad\hbox{for every }\lambda_{\rm ax}>0 .
\end{equation}
We impose no further decay condition in the transverse directions. We have $\sigma f\in L^1$, and the proof through \eqref{necessary} applies. Up to the factorial estimate, the only other use of the strip was to justify the series on the right of \eqref{axmom}. For $0<u\le1$ the sum of the absolute values of the terms of the sine series divided by $\sqrt u$ is
$\sinh(\sqrt u\,|\sigma|)/\sqrt u\le\sinh|\sigma|$.
Thus \eqref{axialcondition}, \eqref{alternating} and the same induction give $\int p_k\dd\mu_U=d_k$ for every $k$.

For $\lambda_{\rm ax}>0$ multiply the $k$th identity by $\lambda_{\rm ax}^{2k}$ and sum over $k\ge0$. On the solution side every term is nonnegative. By Tonelli's theorem and the formula for $p_k$,
\begin{equation}\label{momentgen}
\begin{split}
 &\int_0^\infty\!\int_{\Rd}
       \e^{s(\lambda_{\rm ax}^2/2+\lambda_{\rm ax}^4/8)}
          \cosh(\lambda_{\rm ax}\sigma)U(s,x)^2\dd x\dd s\\
 &\qquad=\sum_{k=0}^\infty d_k\lambda_{\rm ax}^{2k}
   =-\frac2{\sqrt d\,\lambda_{\rm ax}}\int_{\Rd}\sinh(\lambda_{\rm ax}\sigma)f(x)\dd x .
\end{split}
\end{equation}
Indeed, the three sums indexed by $j,\ell,m$ give respectively $\cosh(\lambda_{\rm ax}\sigma)$, $\e^{s\lambda_{\rm ax}^2/2}$ and $\e^{s\lambda_{\rm ax}^4/8}$. The datum side converges absolutely by \eqref{axialcondition}. In particular \eqref{momentgen} follows without any assumption of exponential moments of $U^2$.
Since $\cosh(\lambda_{\rm ax}\sigma)\ge1$ and $\lambda_{\rm ax}$ is arbitrary, we obtain
\begin{equation}\label{alltime}
 \int_0^\infty \e^{b s}\mathcal N(s)\dd s<\infty
                          \qquad\hbox{for every }b>0 .
\end{equation}

We now use the solutions of Theorems~\ref{main} and~\ref{bounded}, $2\le d\le15$. We show that \eqref{alltime} is impossible for either solution. First, $|U(t)|_\infty\le C\e^{ct}$ for $t\ge1$, with $C,c>0$ independent of $t$. Indeed, in Theorem~\ref{main} restart the original PDE at time one with the bounded initial function $U(1)$ and use the uniqueness and bound in Theorem~\ref{bounded} on every finite interval.

For $t\ge2$ put $h=h(t)=\e^{-(4c+2)t}$. Restart the IE for $U$ at $t-h$ and differentiate in the Burgers direction. By \eqref{young} with time horizon one,
\begin{equation*}
\begin{split}
 |DU(t)|_\infty
 &\le \e^{h/2}|D S_d(h)U(t-h)|_\infty
       +\tfrac12\int_0^h\e^{r/2}|D^2 S_d(r)[U(t-r)^2]|_\infty\dd r\\
 &\le C h^{-1/4-d/8}\mathcal N(t-h)^{1/2}
          +C\e^{2ct}\int_0^h r^{-1/2}\dd r\\
 &\le C h^{-1/4-d/8}\mathcal N(t-h)^{1/2}+C\e^{-t}.
\end{split}
\end{equation*}
The integrable two-derivative bound justifies the differentiation. Put $b_D=(4c+2)(1/2+d/4)$. Since $s=t-h(t)$ has derivative at least one and $t\le s+1$, we have
\[
 \int_2^\infty h(t)^{-1/2-d/4}\mathcal N(t-h(t))\dd t
       \le\e^{b_D}\int_1^\infty\e^{b_D s}\mathcal N(s)\dd s<\infty .
\]
Consequently, by positive-time smoothness and the boundedness of the spatial derivatives on compact positive-time intervals,
\begin{equation}\label{axder}
 \int_{t_0}^\infty |DU(t)|_\infty^2\dd t<\infty,\qquad t_0>0 .
\end{equation}

To see the consequence of \eqref{axder}, write $\mathsf L_d=\mathsf H_d^2/2=(\Delta_d+2)^2/8$ as in \eqref{hamiltonian}, a nonnegative self-adjoint operator in $L^2$ with domain $H^4$. By \eqref{zpde} and the same integration of $D(z^3)$ as above,
\[
 \pa_t z=-\mathsf L_d z-zDU,\qquad \ip{z}{zDU}=0 .
\]
Here the inner product is in real $L^2$. Choose $t_0>0$ sufficiently small that $|z(t_0)|_2>0$. Starting at $t_0$ and as long as $|z(t)|_2>0$, put
\[
 \mathfrak q_z(t)=\frac{\ip{\mathsf L_d z(t)}{z(t)}}{|z(t)|_2^2}.
\]
By the $H^4$ continuity and $L^2$ differentiability proved above, the derivative of the numerator is $2\ip{\mathsf L_d z}{\pa_t z}$. Indeed, its increment is
$\ip{\mathsf L_d(z(t+h)+z(t))}{z(t+h)-z(t)}$ by self-adjointness. Hence
\begin{equation}\label{axquotient}
\begin{split}
 \frac d{dt}\log |z|_2^2&=-2\mathfrak q_z,\\
 |z|_2^2\mathfrak q_z'
   &=-2|(\mathsf L_d-\mathfrak q_z)z|_2^2
           -2\ip{(\mathsf L_d-\mathfrak q_z)z}{zDU}\\
   &\le\tfrac12 |DU|_\infty^2|z|_2^2 .
\end{split}
\end{equation}
In the inequality we completed the square. It follows that
\[
 \mathfrak q_z(t)\le M_D:=\mathfrak q_z(t_0)+\tfrac12
             \int_{t_0}^\infty |DU(s)|_\infty^2\dd s<\infty,\qquad
 |z(t)|_2^2\ge |z(t_0)|_2^2\e^{-2M_D(t-t_0)} .
\]
By continuity the lower bound excludes a finite first zero, so it holds for every $t\ge t_0$. Since $\mathcal N(t)=\e^t|z(t)|_2^2$, this contradicts \eqref{alltime} with $b=2M_D+1$. Thus \eqref{slow} fails and both conclusions of \textup{(ii)} follow as before.
\end{proof}

\begin{remark}\label{rates}
For the solutions of Theorems~\ref{main} and~\ref{bounded} in Theorem~\ref{growth}\textup{(i)}, put
\[
 g_-=\liminf_{t\to\infty}t^{-1}\log|U(t)|_2,\qquad
 g_+=\limsup_{t\to\infty}t^{-1}\log|U(t)|_2 .
\]
Then $g_-\le g_+\le1/2$ and $g_-+g_+\ge3\Psi_*/2$. Indeed $2g_+\ge3\Psi_*/2>\Psi_*$. For any $\epsilon>0$ the definition of $g_+$ gives $\mathcal I_{\Psi_*}(t)\le C_\epsilon\e^{(2g_++2\epsilon-\Psi_*)t}$. Substitution into \eqref{slab} and passage to the limit give the assertion.

In particular if $f$ has compact support and $\mathsf P_{\rm ax}f\ne0$, then $g_-\ge1/4$ and $g_+\ge3/8$. To see this, take a line through the origin in $\mathbf e_d^\perp$ on which $\widehat f$ does not vanish identically. Its restriction to this line is analytic and hence is nonzero at points arbitrarily close to the sphere of maximal growth. Let $\Psi_*\uparrow1/2$ in the inequalities for $g_-$ and $g_+$.
\end{remark}

\begin{remark}\label{axialtail}
For the solutions of Theorems~\ref{main} and~\ref{bounded} in Theorem~\ref{growth}, condition \eqref{axialcondition} holds in particular if
\[
 \int_{\Rd}\e^{a_{\rm ax}|\sigma|^{q_{\rm ax}}}|f(x)|\dd x<\infty
        \qquad\hbox{for some }a_{\rm ax}>0\hbox{ and }q_{\rm ax}>1 .
\]
For the general distributional solution in Theorem~\ref{growth} we can replace the strip in \textup{(ii)} by this last condition with $q_{\rm ax}>4/3$. Indeed, suppose \eqref{slow} holds and use \eqref{momentgen}.
Choose $0<s_1<s_2$ as in the proof. Since $\cosh(\lambda_{\rm ax}\sigma)\ge1$ and
$\lambda_{\rm ax}|\sigma|\le a_{\rm ax}|\sigma|^{q_{\rm ax}}+C\lambda_{\rm ax}^{q_{\rm ax}/(q_{\rm ax}-1)}$, we obtain
\[
 \e^{s_1\lambda_{\rm ax}^4/8}\int_{s_1}^{s_2}\mathcal N(s)\dd s
 \le \frac{2\e^{C\lambda_{\rm ax}^{q_{\rm ax}/(q_{\rm ax}-1)}}}{\sqrt d\,\lambda_{\rm ax}}
             \int_{\Rd}\e^{a_{\rm ax}|\sigma|^{q_{\rm ax}}}|f(x)|\dd x .
\]
Now $q_{\rm ax}/(q_{\rm ax}-1)<4$, giving a contradiction as $\lambda_{\rm ax}\to\infty$.

At $q_{\rm ax}=4/3$ we have
\[
 \sup_{r\ge0}\{\lambda_{\rm ax}r-a_{\rm ax}r^{4/3}\}
          =27\lambda_{\rm ax}^4/(256a_{\rm ax}^3).
\]
Thus under \eqref{slow} the same comparison forces $\int_{s_1}^{s_2}\mathcal N(s)\dd s=0$ whenever $s_2>s_1>27/(32a_{\rm ax}^3)$. By continuity $U(t)=0$ for all $t\ge27/(32a_{\rm ax}^3)$. For the general distributional solution we have made no assumption of backward uniqueness. For our two global solutions with $f\ne0$ the argument in \eqref{alltime}--\eqref{axquotient} excludes this possibility.
\end{remark}
\begin{remark}\label{onetail}
In fact, for the solutions of Theorems~\ref{main} and~\ref{bounded} with $2\le d\le15$, $f\in L^1$ and $f\ne0$, we can weaken \eqref{axialcondition} further. Write $v_\pm=\max\{\pm v,0\}$. Both conclusions of \textup{(ii)} hold if
\begin{equation}\label{negativepart}
 \sigma f\in L^1,\qquad
 \e^{\lambda_{\rm ax}|\sigma|}(\sigma f)_-\in L^1
                    \quad\hbox{for every }\lambda_{\rm ax}>0 .
\end{equation}

Indeed, take any distributional solution as in Theorem~\ref{growth} with $d\ge2$, $f\ne0$ and \eqref{negativepart}. Suppose \eqref{slow} holds. Put $\dd\nu_\pm=2(\sigma f)_\pm\dd x/\sqrt d$ and
\[
 j_\sigma(u)=\int_0^1\cos(v\sqrt u\,\sigma)\dd v,\qquad
 \mathfrak c_k(\sigma)=\frac{\sigma^{2k}}{(2k+1)!}.
\]
Use just the first equality of \eqref{axmom}, justified by $\sigma f\in L^1$ and the finiteness of $\mathsf J(\infty)$ proved above. It gives, for $0<u\le1$,
\[
 \int a_s(u)b_\sigma(u)\dd\mu_U+\int j_\sigma(u)\dd\nu_+
                                      =\int j_\sigma(u)\dd\nu_- .
\]
Averaging the cosine remainder gives $0\le(-1)^k\mathsf R_k[j_\sigma](u)\le \mathfrak c_k(\sigma)u^k$ for $k\ge1$. We claim that
\[
 \int p_k\dd\mu_U+\int \mathfrak c_k\dd\nu_+=\int \mathfrak c_k\dd\nu_-,\qquad k\ge0 .
\]
For $k=0$ this is \eqref{necessary}. Given the identities through $k-1$, subtract those terms and multiply by $(-1)^k/u^k$. By \eqref{negativepart} and dominated convergence the right side tends to $\int \mathfrak c_k\dd\nu_-<\infty$. On the left both remainders with their signs are nonnegative. Fatou's lemma gives finiteness of both integrals at order $k$, and then the two remainder bounds give equality by dominated convergence.

Multiply by $\lambda_{\rm ax}^{2k}$ and sum. Put $J_\sigma(\lambda_{\rm ax})=\sum_{k\ge0}\mathfrak c_k(\sigma)\lambda_{\rm ax}^{2k}=\sinh(\lambda_{\rm ax}\sigma)/(\lambda_{\rm ax}\sigma)$, with value one at $\sigma=0$. By Tonelli's theorem,
\begin{equation*}
\begin{split}
 \int_0^\infty \e^{s(\lambda_{\rm ax}^2/2+\lambda_{\rm ax}^4/8)}\mathcal N(s)\dd s
  +\int J_\sigma(\lambda_{\rm ax})\dd\nu_+
 &\le\int J_\sigma(\lambda_{\rm ax})\dd\nu_-\\
 &\le\int\e^{\lambda_{\rm ax}|\sigma|}\dd\nu_-<\infty .
\end{split}
\end{equation*}
The first term gives \eqref{alltime}, already excluded for our two global solutions. Also, integration of $J_\sigma$ against $\nu_++\nu_-$ gives
\[
 \frac2{\sqrt d\,\lambda_{\rm ax}}\int_{\Rd}\sinh(\lambda_{\rm ax}|\sigma|)|f(x)|\dd x<\infty .
\]
Since $\e^r\le1+2\sinh r$ for $r\ge0$ and $f\in L^1$, this forces \eqref{axialcondition}. Consequently, when \eqref{negativepart} holds and \eqref{axialcondition} fails, both conclusions of \textup{(ii)} hold even for the general distributional solution of Theorem~\ref{growth} in every $d\ge2$.

For example, take $m>d/2$, $\psi(x)=c_{\rm ex}\e^{-|x|^2}-(1+|x|^2)^{-m}$ and $f=D\psi$. Choose $c_{\rm ex}$ so large that $\int_{\Rd}\psi\dd x>0$. Then $f\in L^1\cap L^\infty$, $\widehat f=0$ on $\mathbf e_d^\perp$, and integration by parts gives $\int_{\Rd}\sigma f\dd x=-\sqrt d\int_{\Rd}\psi\dd x<0$. The boundary error with a cutoff at radius $R$ is $O(R^{d-2m})$. We have
\[
 \sigma f(x)=2\sqrt d\,\sigma^2\big[m(1+|x|^2)^{-m-1}-c_{\rm ex}\e^{-|x|^2}\big].
\]
Thus $\sigma f\in L^1$ and $(\sigma f)_-$ has compact support. On $|\sigma|\ge|x|/2$ the absolute value of $f$ is bounded below by a positive multiple of $|x|^{-2m-1}$ for large $|x|$. Hence \eqref{negativepart} holds and \eqref{axialcondition} fails.
\end{remark}

\newpage
\section{Glossary of frequently used acronyms, notations and function spaces}\label{key}
\begingroup\linespread{0.875}\small\setlength{\leftmargini}{1.8em}\setlength{\leftmarginii}{1.1em}
\begin{enumerate}
\item[\textup{I.}] \textsc{Acronyms}
\begin{itemize}
\item BM, BTP, BTBM and IBTBAP denote Brownian motion, Brownian-time process, Brownian-time Brownian motion and imaginary-Brownian-time-Brownian-angle process.
\item SP and ASP denote the free and $\R$-time-angled Schr\"odinger propagators in \eqref{angled}.
\item KS, KSB and L-KS stand for Kuramoto--Sivashinsky, Kuramoto--Sivashinsky--Burgers and linearized Kuramoto--Sivashinsky, respectively.
\item IE and SIE stand for integral equation and stochastic integral equation.
\item PDE and PIDE stand for partial differential equation and partial integro-differential equation. SPDE and SPIDE denote their stochastic counterparts.
\end{itemize}
\item[\textup{II.}] \textsc{Notations}
\begin{itemize}
\item $\Rp=[0,\infty)$, $x=(x_1,\ldots,x_d)\in\Rd$, $\Delta_d=\sum_{j=1}^d\pa_{x_j}^2$ and $D=\sum_{j=1}^d\pa_{x_j}$. In \eqref{ks} and \eqref{zpde}, $U(0)=z(0)=f$ and $z(t,x)=\e^{-t/2}U(t,x)$.
\item On $(\Omega,\mathscr F,\mathbb P)$, $\mathscr F$ is the $\sigma$-field, $\omega\in\Omega$ an outcome and $\mathbb E$ expectation. In \eqref{btbmdensity} $B_1$ and $\mathsf X^x$ are the inner and outer BMs. We denote space-time white noise by $\mathscr W$.
\item $\mathsf V_g(s)=\e^{-\ii s\mathsf H_d}g$, $\mathsf H_d=-\Delta_d/2-1$. The IBTBAP expectation in \eqref{brownianaverage} averages $\mathsf V_g$ over $B_1(t)$. In \eqref{inverseclock}, $\mathfrak L_\beta$ is the inverse of the stable subordinator $\mathfrak S_\beta$.
\item The L-KS kernel $K^{(d)}_{t;x,y}=K_t^{(d)}(x-y)$ has parameters $(1,1)$. We write $S_d(t)g=K_t^{(d)}*g$. The multiplier of $S_d(t)$ is $\exp\{-t(|\xi|^2-2)^2/8\}$.
\item $S_\beta^{\nu_0}(t)$ has kernel $K_\beta^{\nu_0}(t;x,y)$ for Caputo order $\beta$ and diffusivity $\nu_0$. In Section~\ref{bt}, $\Pi_{\mathrm{sol}}$ is the Helmholtz--Leray projection, $I_t^\alpha$ the Riemann--Liouville integral and $ {}^{\mathrm C}\pa_t^\beta$ the Caputo derivative.
\item $\mathbf e_d=(1,\ldots,1)$, $D=\mathbf e_d\cdot\nabla$, and $\Psi_d(\xi)=|\xi|^2(4-|\xi|^2)/8$ is the linear growth rate for $U$. In Theorem~\ref{growth}, $\Psi_*=\Psi_d(\xi_*)$. In Section~\ref{growthproof}, $\mathcal N(t)=|U(t)|_2^2$, $\mathsf J(T)=\int_0^T\mathcal N(s)\dd s$ and $\mathcal I_{\lambda_*}(t)=1+\int_0^t\e^{-s\lambda_*}\mathcal N(s)\dd s$.
\item $\mathsf Z^x(t)$, $t\in\R$, is our $\mathbb C^d$-valued outer process and $\mathfrak T_s=s+B_1(s)$ its inner signed Brownian time with drift. In $\mathbb E_{\mathsf X}$ we average over $\mathsf X^0$ holding $B_1$ fixed. In Section~\ref{growthproof}, $\mathsf E_s=\{|B_1(s)|\le s/2\}$. In \eqref{alternating} the $p_k$ are the unsigned Taylor coefficients. In the moment proof $\dd\mu_U=U(s,x)^2\dd x\dd s$.
\item $\sigma=d^{-1/2}\sum_{j=1}^d x_j$, $D=\sqrt d\,\pa_\sigma$. In Sections~\ref{weights}--\ref{nondecay}, $X=(\sigma,\eta)\in\R^{15}$, $\eta=(\eta',\eta'')\in\R^{d-1}\times\R^{15-d}$ and $\Delta=\Delta_{15}$. Omit any zero-dimensional factor.
\item $W_\tau$ and $m_\tau$ are given in \eqref{weight}. Along $\tau=t_\sharp-t$, $\dot W_\tau=-\pa_\tau W_\tau$. The weighted forms $\E$ and $\Q$ are given in \eqref{eqdef}. We suppress the center $\eta_0$ and the scale $\tau$.
\item $\mathcal A(v)^2$ is the supremum of the scaled local $L^2$ masses in \eqref{mass}. In \eqref{convo}, $a=901/100$ and $\gamma=799/800$. In Section~\ref{continue}, $\mathfrak C_{s,b}(z)^2$ is the supremum of the scaled space-time masses and $\mathfrak Z_{s,b}=\sup_{s\le t\le b}|z(t)|_\infty$.
\item In Lemma~\ref{coercive}, $\kappa$ is dual to the scaled $\sigma$, $\lambda$ is an eigenvalue of $-\Delta_{\mathbb S^{13}}$, $\ell_{\varrho}=\log\varrho$, $q_*=1+\chi$, $Z=\kappa^2\varrho^2$ and $L=\lambda+Z$. Primes there are $\ell_{\varrho}$ derivatives.
\item In Section~\ref{nondecay}, $V=\phi z$, $W_{\tau,N}=W_\tau\phi^2$, $\Theta=\sqrt{W_{\tau,N}}$ and $\mathcal Y_N$ is given by \eqref{Y}. Also $F_\infty=|f|_\infty$, $\mu_0=(15-a)/2$ and $q_{\rm loc}=2+4/\mu_0$.
\item $\M$ and $\M_*$ denote the centered Hardy--Littlewood maximal operators in $\R^{15}$ with all radii and with radii at most $R_*(X)$, respectively.
\item In Proposition~\ref{automatic}, $z^{[u]}$ is the solution constructed from $z(u)$ at $u$. We use $\mathfrak M$ for the uncentered time maximal operator, $[w]_I=\|w\|_{L^{8r}(I;L^r)}$ and $\mathfrak n_I(w)=\sup_{t\in I}\int_{\inf I}^t|\mathcal G_w(t,s)|_r\dd s$.
\end{itemize}
\item[\textup{III.}] \textsc{Function spaces}
\begin{itemize}
\item $L^r=L^r(\Rd;\R)$ has norm $|\cdot|_r$, with $|\cdot|_\infty$ the essential supremum norm.
\item $\C_0$ and $\BUC$ consist, respectively, of continuous functions vanishing at infinity and bounded uniformly continuous functions, with the uniform norm.
\item For a Banach space $\mathsf B$, continuity in $\C(I;\mathsf B)$ and differentiation in $\C^1(I;\mathsf B)$ are in norm.
\item For $r=2p$, $1\le p<\infty$, $\mathcal L_r=L^r\cap L^{2r}$ with the sum norm. In \eqref{class}, $\theta=d/(8r)$, $M_b(v)=\sup_{0<t\le b}t^\theta|v(t)|_{2r}$. At $d=6p$, $\theta=3/8$ and $2r=4p$.
\begin{equation*}
\begin{split}
 \X_b^r&=\{v\in\C([0,b];L^r)\cap\C((0,b];L^{2r}):\lim_{t\downarrow0}t^\theta |v(t)|_{2r}=0\},\\
 \|v\|_{\X_b^r}&=\sup_{0\le t\le b}|v(t)|_r+M_b(v).
\end{split}
\end{equation*}

\item $H^j=W^{j,2}(\Rd)$, $W^{1,1}(\R_\sigma)$ and $W^{j,\infty}$ are Sobolev spaces. Functions in $\C_c^\infty$ are smooth with compact support.
\item $\mathcal H=L^\infty(\R^{14}_\eta;L^2(\R_\sigma))$ with $\|V\|_{\mathcal H}=\operatorname*{ess\,sup}_{\eta\in\R^{14}}|V(\cdot,\eta)|_{L^2(\R_\sigma)}$.
\end{itemize}
\end{enumerate}
\endgroup

\newpage
\begingroup
\renewcommand{\addcontentsline}[3]{}
\section*{AI Use Declaration}

The Brownian-time approach, the overall mathematical
strategy, the main ideas, and the style of presentation
are the author's. The author used OpenAI's ChatGPT to
assist in developing and checking the mathematical
arguments and in preparing this manuscript. The author
assumes full responsibility for the mathematical results,
proofs, references, and contents of this paper.
\par
\endgroup

\linespread{1.12}\selectfont

\end{document}